\documentclass[12pt,reqno]{amsart}%
\usepackage{amssymb}
\usepackage{amsmath}
\usepackage{amsthm}
\usepackage{mathrsfs}
\usepackage{mathtools}
\usepackage{graphicx}
\usepackage[dvipsnames]{xcolor}
\usepackage[alphabetic]{amsrefs}
\usepackage[colorlinks, citecolor=blue]{hyperref}
\usepackage{verbatim,geometry}
\usepackage{tikz-cd}
\usepackage{enumitem}
\usepackage[capitalise,noabbrev,nameinlink]{cleveref}

\hypersetup{
    citecolor=calpolypomonagreen,
    colorlinks=true,
    linkcolor=Sepia,
    filecolor=magenta,      
    urlcolor=Blue,
    pdftitle={Positivity of the CM Line Bundle on Weighted K-Moduli Spaces},
    pdfpagemode=FullScreen,
    }

\definecolor{Burgundy}{RGB}{144,0,32}
\definecolor{GreenH}{rgb}{0.0, 0.5, 0.0}
\definecolor{calpolypomonagreen}{rgb}{0.12, 0.3, 0.17}
\definecolor{utahcrimson}{rgb}{0.83, 0.0, 0.25}
\definecolor{umber}{rgb}{0.39, 0.32, 0.28}
\definecolor{regalia}{rgb}{0.32, 0.18, 0.5}

\usepackage{aliascnt}

\newtheorem{theorem}{Theorem}[section]
\newcommand{\sharedthm}[2]{%
  \newaliascnt{#1}{theorem}%
  \newtheorem{#1}[#1]{#2}%
  \aliascntresetthe{#1}%
  \counterwithin*{#1}{section}%
  \crefname{#1}{#2}{#2s}}
\sharedthm{lemma}{Lemma}
\sharedthm{proposition}{Proposition}
\sharedthm{corollary}{Corollary}

\theoremstyle{definition}
\sharedthm{definition}{Definition}
\sharedthm{remark}{Remark}
\sharedthm{example}{Example}
\sharedthm{notation}{Notation}
\sharedthm{assumption}{Assumption}

\crefname{notation}{Notation}{Notations}
\crefname{assumption}{Assumption}{Assumptions}
\crefformat{equation}{#2(#1)#3}
\Crefformat{equation}{#2(#1)#3}
\crefformat{enumi}{#2(#1)#3}
\Crefformat{enumi}{#2(#1)#3}

\newcommand{\introthmname}{}
\newtheorem{introthminn}{\introthmname}

  \newcommand{\introdefname}{}
  \newtheorem*{introdefinn}{\introdefname}

\newcommand{\ord}{\operatorname{ord}}
\newcommand{\lct}{\operatorname{lct}}
\newcommand{\frb}{\mathfrak{b}}

\newcommand{\A}{\mathbf{A}}

\newcommand{\calX}{\mathcal{X}}
\newcommand{\calL}{\mathcal{L}}
\renewcommand{\O}{\mathcal{O}}
\newcommand{\R}{\mathbf{R}}
\renewcommand{\P}{\mathbf{P}}

\newcommand{\N}{\mathbf{N}}
\newcommand{\Q}{\mathbf{Q}}

\newcommand{\Z}{\mathbf{Z}}

\newcommand{\Spec}{\operatorname{Spec}}

\renewcommand{\calL}{\mathcal{L}}
\newcommand{\cF}{\mathcal{F}}

\newcommand{\cE}{\mathcal{E}}

\newcommand{\calR}{\mathcal{R}}
\newcommand{\calM}{\mathcal{M}}

\newcommand{\F}{\mathbf{F}}
\newcommand{\T}{\mathbf{T}}
\newcommand{\G}{\mathbf{G}}

\newcommand{\lre}{\longrightarrow}

\newcommand{\Proj}{\operatorname{Proj}}
\newcommand{\bfk}{\mathbf{k}}
\newcommand{\bfD}{\mathbf{D}}
\newcommand{\bfJ}{\mathbf{J}}
\newcommand{\actson}{\curvearrowright}

\newcommand{\gKstack}{\calM^{g, \mathsf{}P}_{n, V, N}}
\newcommand{\gKspace}{M^{g, \mathsf{}P}_{n, V, N}}

\newcommand{\Div}{\operatorname{Div}}

\newcommand{\Pic}{\operatorname{Pic}}
\newcommand{\E}{\mathbf{E}}
\newcommand{\Rank}{\operatorname{Rank}}
\newcommand{\Topg}[2]{(#1)^{#2}_g}
\newcommand{\Volg}{\operatorname{vol}^g}
\newcommand{\Vol}{\operatorname{vol}}
\newcommand{\vol}{\operatorname{vol}}

\renewcommand{\Im}{\operatorname{Im}}

\title{Positivity of the CM Line Bundle on Weighted K-Moduli Spaces}
\author{Daniel Apsley}
 \address{Department of Mathematics, University of Utah, Salt Lake City, UT, 84012, USA.}
 \email{apsley@math.utah.edu}
\date{}

\begin{document}

\maketitle
\begin{abstract}
    {\noindent Weighted K-stability is an algebraic condition introduced to detect the existence of weighted soliton metrics, which generalize K\"ahler-Einstein metrics and K\"ahler-Ricci solitons. This notion can also be used to construct compact moduli spaces of Fano varieties. In this article, we define a weighted analogue of the CM line bundle on the moduli space of weighted K-polystable Fano varieties and prove that it is ample, to conclude that these moduli spaces are projective. In general, this polarization is an irrational $\R$-line bundle, and it is constructed by approximating the weight function by polynomials via the Stone-Weierstrass theorem. As applications, we show that the K-moduli spaces of Fano varieties admitting K\"ahler-Ricci soliton metrics and of log Fano cone singularities are projective schemes.}
\end{abstract}

\tableofcontents

\section{Introduction}

K-stability, introduced in \cite{tian97, donaldson02} to detect the existence of K\"ahler-Einstein metrics on Fano manifolds, has since led to a complete moduli theory for Fano varieties. By the work of \cite{jiangboundedness, bx19, lwx19 ,xu20,abhlx20,blx19, bhllx21, lxz21}, the moduli stack parameterizing K-semistable Fano varieties $\calM_{n, V}^{K}$ is of finite type and admits a proper good moduli space $$\calM_{n, V}^K \longrightarrow M^K_{n, V}$$ parameterizing K-polystable varieties. The \textit{Chow-Mumford (CM) line bundle}, introduced in \cite{FS90, tian94, paul08}, is a naturally defined line bundle on the base of any family of polarized varieties, and in particular on the K-moduli stack $\calM^K_{n, V}$. It was proven in \cite{codogni2020positivitycmlinebundle,lxz21, XZ20a} that this line bundle descends to an ample line bundle on the good moduli space $M^K_{n, V}$, thereby showing that this proper algebraic space is in fact a projective scheme. 

Weighted K-stability is an algebraic condition on log Fano pairs $(X, \Delta)$ equipped with an algebraic torus action which, over $\mathbf{C}$, characterizes the existence of $g$-weighted soliton metrics, as shown in \cite{han2020yautiandonaldsonconjecturegeneralizedkahlerricci}. In this setting, the weight is a continuous function $g: \mathsf{}P \to \R_{> 0}$ on the moment polytope $\mathsf{}P \subset \R^d$ associated to a fixed torus action $\T \actson (X,\Delta)$. Various interesting canonical metrics, together with their corresponding notions of K-stability, arise from appropriate choices of $\T$ and $g$. For example, if $\T = \{1\}$ and $g \equiv 1$, then a $g$-weighted soliton metric is simply a K\"ahler-Einstein metric and $g$-weighted K-stability is equivalent to ordinary K-stability. More generally, if $\T$ is nontrivial and $\xi$ lies in the Lie algebra of $\T$, then an $e^{ \langle \xi, - \rangle }$-weighted soliton metric is the same as a K\"ahler-Ricci soliton metric for $(X, \xi)$. Therefore, $e^{ \langle \xi, - \rangle }$-weighted stability predicts the existence of K\"ahler-Ricci soliton metrics. Moreover, the K-stability of a log Fano cone singularity $(Y, \xi)$ is equivalent to the weighted K-stability of appropriate $\G_m$-quotients of $Y$. The weighted polystability of this quotient thus implies the existence of a Ricci-flat K\"ahler cone metric on $(Y, \xi)$. (cf. \cite[pp. 4-5]{li2021notesweightedkahlerriccisolitons})

In contrast to ordinary K-stability, every log Fano pair admits a two-step degeneration to a $g$-weighted K-polystable pair, by \cite[Theorem 1.1]{Blum_2023}, for an appropriately chosen torus action and weight function. This notion, therefore, can be applied to a broader class of log Fano pairs than ordinary K-stability. Indeed, by the openness of K-semistability \cite{blx19}, a K-unstable variety cannot degenerate to a K-semistable one.

As in the unweighted setting, however, the forthcoming work \cite{blxz25} will construct proper moduli spaces of weighted K-polystable varieties. In particular, they will show that for a fixed compact rational polytope $P$ and a positive function $g: P \to \R_{> 0}$, there exists a finite type algebraic stack $\gKstack$ parameterizing $g$-weighted K-semistable log Fano pairs $(X, \Delta)$ of dimension $n$ with a $\T$-action, moment polytope $P$, volume $V$, and marking $N$. Moreover, this stack admits a proper good moduli space. It remains to prove that this proper algebraic space is a projective scheme. Ideally, one expects it to be polarized by a suitable generalization of the CM line bundle.

A key difficulty in extending the CM line bundle to the weighted setting is that any such generalization must be an $\R$-line bundle rather than a $\Q$-line bundle. Indeed, it need not even be an $\R$-multiple of a $\Q$-line bundle in general. This presents a fundamental obstacle: the classical definition of the CM line via a Knudsen-Mumford expansion produces only $\Q$-line bundles, and thus does not directly apply. 

In the K\"ahler-Ricci soliton setting $g = e^{ \langle \xi, - \rangle }$, Inoue constructed a weighted CM class for families over smooth bases \cite[Theorem B]{inoue2020equivariant}. In a private note \cite{inouenotes}, he showed that this class is nef in families with a semistable fiber, and asked whether it descends to the good moduli space. In this paper, we answer Inoue's question affirmatively at the level of numerical classes, using a different construction of the weighted CM class, defined directly on the moduli stack. We then prove that the resulting class on the good moduli space is ample.

\begin{theorem}[\cref{thm:main_ample}]
    There exists an ample $\R$-line bundle $\Lambda^g_{\text{CM}}$ on the good moduli space $\gKspace$ which agrees with the usual CM line bundle $\Lambda_{\text{CM}}$ when $g \equiv 1$. In particular, the good moduli space $\gKspace$ is a projective scheme.  
\end{theorem}

When $\T = \{1\}$ and $g \equiv 1$, this recovers the projectivity of the classical K-moduli space proved in \cite{XZ20a}. 

\subsection*{Construction of the Weighted CM Line Bundle} Following the approach used to define the $g$-weighted energy functional in \cite[Proposition 2.2]{han2020yautiandonaldsonconjecturegeneralizedkahlerricci}, we first define the CM line bundle when $g$ is a monomial function on the weight space of the torus $\T$. The construction outlined below is carried out in detail in \cref{sec:monomial_construction_section}.

 Let $d$ be the rank of $\T$ and fix a basis $z_1, \dots, z_d$ of the coweight lattice of $\T$. Suppose $g(z) = z_1^{k_1} \cdots z_d^{k_d}$ is a monomial. If $(X, L)$ is a polarized variety with a $\T$-action, so that $L$ is equipped with a $\T$-linearization, we construct an algebraic quotient associated to $g$: $$(X^{[\bfk]}, L^{[\bfk]}) := (X, L) \times (\A^{k_1 + 1} \setminus \{0\}) \times \cdots \times (\A^{k_d + 1} \setminus \{0\})/\T.$$ 

\noindent Given a family $f: (X, L) \to B$ with a fiberwise $\T$-action, this construction produces a family of quotients $f^{[\bfk]}: (X^{[\bfk]}, L^{[\bfk]}) \to B.$ By a theorem of Knudsen and Mumford \cite{Knudsen_Mumford_1976}, there exist invertible sheaves $\lambda_i(L^{[\bfk]})$ on $B$ so that 
$$\det Rf_*^{[\bfk]}((L^{[\bfk]})^{\otimes m }) \cong \bigotimes_{i = 0}^{n + k_1 + \cdots +k_d + 1} \lambda_i(L^{[\bfk]})^{\otimes {m \choose i} }$$ for all $m \geq 0$. Using this expansion, we define the \textit{$g$-weighted CM line bundle on $B$} to be $$\lambda^g_{\text{CM}, B} := -\frac{k_1! \cdots k_d! (n + 1)!}{ (n + k_1 + \cdots + k_d + 1)!} \lambda_{n + k_1 + \cdots + k_d + 1}(L^{[\bfk]})$$ when $g(z) = z^{\bfk}$ is a monomial. If $g = \sum_{\bfk} c_{\bfk} z^{\bfk}$ is a polynomial with real coefficients, we define the $g$-weighted CM line bundle to be $$\lambda^g_{\text{CM}, B} := \sum_{\bfk} c_{\bfk} \lambda^{z^{\bfk}}_{\text{CM}, B} = -\sum_{\bfk} \frac{c_{\bfk}k_1! \cdots k_d! (n + 1)!}{ (n + k_1 + \cdots + k_d + 1)!} \lambda_{n + k_1 + \cdots + k_d + 1}(L^{[\bfk]}).$$ Even in the polynomial case, the resulting CM line bundle is typically irrational.

In many important cases, notably the K\"ahler-Ricci soliton case, the weight function $g$ is not polynomial. By the Stone-Weierstrass theorem, there exists a sequence of polynomials $g_j$ converging to $g$ uniformly on the moment polytope. For a family of Fano $\T$-varieties over a base $B$, we are therefore led to define $$\lambda_{\text{CM}, B}^g = \lim_{j \to \infty} \lambda^{g_j}_{\text{CM}, B}.$$

\noindent To make sense of this limit compatibly on all bases, or equivalently on the moduli stack, we introduce the N\'eron-Severi group of a stack in \cref{sec:NS_Section}. 

If $\mathcal{M}$ is a finite type algebraic stack over an algebraically closed field $k$, we say two line bundles $L$ and $L'$ on $\mathcal{M}$ are \textit{numerically equivalent} if $\deg_C f^*L = \deg_C f^*L'$ for all morphisms $f: C \to \mathcal{M}$ from a smooth projective curve $C$. The quotient of the Picard group of $\calM$ by numerical equivalence is \textit{the N\'eron-Severi group} $N^1(\mathcal{M})$. (\cref{def:num_trivial_NS_def})

With this definition in place, we construct the weighted CM class as an element $$\lambda^g_{\text{CM}} \in N^1(\gKstack)_\R$$ on the stack $\gKstack$ of weighted K-semistable pairs. That is, we prove in \cref{prop:CM_well_def} that the assignment $$C \mapsto \lim_{j \to \infty} \deg_C \lambda_{\text{CM}}^{g_j}$$ extends linearly to a well-defined functional $N_1(\gKstack)_\R \to \R$. To show that this functional comes from an $\R$-line bundle on the stack, we use the following general result to obtain an isomorphism $N_1(\gKstack)_\R^\vee \cong N^1(\gKstack)_\R$. 

\begin{theorem}[\cref{thm:stack_quot_thm_of_base}]
    If $k$ is an algebraically closed field and $\calM$ is a quasi-separated algebraic stack of finite type over $k$, then the N\'eron-Severi space $N^1(\calM)_\Q$ is a finite-dimensional $\Q$-vector space. 
 \end{theorem}

\subsubsection*{Comparison with Inoue's Construction} The construction of \cite{inoue2020equivariant} exhibits the weighted CM class of a family of polarized $\T$-varieties over a smooth base as a cohomology class on that base. When the polarization is the relative anticanonical bundle, Inoue shows in the private note \cite{inouenotes} that this class is nef in families with a semistable fiber. As in \cref{cor:pol_g_deg} and \cref{def:CM_class_defn} below (and \cite[Proposition 4.6]{XZ20a} in the unweighted case), the key step is to relate its degree on curves to the Harder-Narasimhan filtration. For families of $\Q$-Fano varieties over a smooth projective curve, the degree of our class is a positive multiple of the degree of Inoue's, so we view our CM class as an extension of his construction to more general bases $B$ and weight functions $g$.

\subsection*{Positivity of the Weighted CM Line Bundle} \cref{thm:CM_descent} shows that the CM class constructed above descends to an element $\Lambda_{\text{CM}}^g \in N^1(\gKspace)_\R$ on the good moduli space. As in the unweighted setting, this is deduced from a relationship (\cref{lem:CM_deg_TC}) between the CM degree along one-parameter subgroups and the weighted Donaldson-Futaki invariants of product test configurations. 

Finally, by adapting the ideas of \cite{XZ20a} to the weighted setting, we apply Koll\'ar's ampleness lemma to prove that the class $\Lambda_{\text{CM}}^g $ on the good moduli space is ample. A key input here is a suitable theory of weighted reduced uniform stability, further developed in \cref{sec:wtd_unif_stab}. 

\subsection*{Consequences of the Main Theorem} By specializing $g$, we obtain a number of interesting corollaries. When $g = e^{\langle \xi, \cdot \rangle}$ for $\xi$ in the Lie algebra of $\T$, the existence of a K\"ahler-Ricci soliton metric with respect to $\xi$ is equivalent to $g$-weighted K-polystability by \cite{han2020yautiandonaldsonconjecturegeneralizedkahlerricci, Blum_2023}. Hence, we obtain the following.

\begin{corollary}
        Fix a positive integer $n$, a positive real number $V$, a torus $\T$, a vector $\xi$ in the Lie algebra of $\T$, and a convex polytope $P \subset M(\T)_\R$. The K-moduli space of $n$-dimensional Fano $\T$-varieties of volume $V$ admitting K\"ahler-Ricci soliton metrics with respect to $\xi$ (studied, for example, in \cite{inoue20,Blum_2023}) is a projective scheme. 
\end{corollary}

Moreover, \cite{blxz25} will also show that the K-moduli space of log Fano cone singularities of dimension $n$, local volume $V$, and marking $N$ admits a finite morphism to a finite disjoint union of K-moduli spaces of $g$-weighted K-polystable log Fano pairs of dimension $n - 1$, where the torus, moment polytope, and weight function $g$ depend on the component. Since a proper algebraic space admitting a finite morphism to a projective scheme is a projective scheme, we obtain the following.

\begin{corollary}
    Fix positive integers $n$ and $N$ and a positive real number $V$. The K-moduli space of log Fano cone singularities of dimension $n$, normalized volume $V$, and marking $N$ is a projective scheme.
\end{corollary}

 \subsection*{Acknowledgements} The author would like to express his gratitude to his advisor, Harold Blum, for suggesting this problem, for his invaluable guidance and support throughout the development of this paper, and for reading this manuscript carefully and offering countless helpful suggestions. The author would also like to thank Eiji Inoue for sharing his work on the nefness of the weighted CM line bundle, and Rahul Ajit, Aaron Bertram, Kristin DeVleming, and Giovanni Inchiostro for helpful discussions. This work recieved support from NSF RTG Grant DMS-1840190 and NSF Grant DMS-2200690. 

 \subsection*{AI Statement} This project started in 2024; everything outside the appendix was developed without AI. The cohomological descent argument in \cref{sec:NS_Section}, including the spectral sequences used in the proofs of \cref{lem:as_thm_of_base} and \cref{lem:stacky_thm_of_base}, was suggested by Claude Opus 5.5 (Anthropic) as an alternative to the proof of \cref{thm:stack_quot_thm_of_base} in earlier drafts. Claude was also used to audit earlier drafts of this paper for gaps and to polish some of the language. All the arguments in this text were written and checked by the author, who takes full responsibility for their correctness. 

\section{Preliminaries}
\label{sec:prelim_section}

\subsection*{Notations and Conventions} A \textit{variety} is a separated, integral, finite type scheme over an algebraically closed field $k$ of characteristic zero. A \textit{pair} $(X, \Delta)$ consists of a normal projective variety and a $\Q$-divisor $\Delta \geq 0$ so that $K_X + \Delta$ is $\Q$-Cartier. A pair $(X, \Delta)$ is \textit{log Fano} if it is klt and $-(K_X + \Delta)$ is ample. An algebraic torus action $\T = \G_m^d$ on $(X, \Delta)$ is an algebraic group action of $\T$ on $X$ so that $\Delta$ is $\T$-invariant. The \textit{weight lattice} of $\T$ is $M(\T) = \operatorname{Hom}(\T, \G_m) \cong \Z^d$ and the \textit{coweight lattice} $N(\T) = M(\T)^\vee$ of $\T$ is its dual. For $\mathbf{F} = \Q,\R$ and an abelian group $A$, we denote $A_\mathbf{F} = A \otimes_\Z \mathbf{F}$. A morphism of schemes $f: X \to B$ is said to \textit{admit a fiberwise $\T$-action} if $X$ is a scheme with a $\T$-action and $f$ is $\T$-equivariant, where the action on $B$ is trivial. If $\T$ acts on a $k$-vector space $V$ and $\alpha \in M(\T)$, we write $$V_\alpha = \{v \in V \;|\; t \cdot v = \alpha(t)v \text{ for all } t \in \T\}$$ for the corresponding weight space.

\subsection{Moment Polytopes and Weight Functions} Fix a normal projective, geometrically reduced, $n$-dimensional scheme $X$ over $k$ with a $\T$-action and an ample $\T$-linearized $\mathbf{Q}$-line bundle $L$ on $X$, along with a positive integer $r$ so that $rL$ is a line bundle. Denote by $$R(X, L) = \bigoplus_{m \in r\N} R_m = \bigoplus_{m \in r\N} H^0(X, mL)$$ the associated homogeneous coordinate ring. Since $L$ is $\T$-linearized, each $R_m$ admits a $\T$-action, which induces a weight decomposition $R_m = \bigoplus_{\alpha \in M(\T)} R_{m, \alpha}$. 

\begin{definition}
    \label{def:moment_dolytope_and_torusDH}
    With the above setup, the \textit{moment polytope} $\mathsf{}P \subset M(\T)_\R$ of the linearized action of $\T$ on $(X, L)$ is the convex closure of $$\bigcup_{m \in r\Z_{> 0}} \operatorname{Convex Hull}\left(\frac{1}{m} \{\alpha \in M(\T)\;|\; R_{m, \alpha} \neq 0\}\right) = \bigcup_{m \in r\Z_{> 0}} \mathsf{}P_m \subset M(\T)_\R.$$ A \textit{weight function} for $(X,L)$ is a continuous function $g: \mathsf{}P \to \R_{> 0}$. For each $m \in r\Z_{> 0}$, we define a measure $\mu_{m, \T}$ on $\mathsf{}P$ by $$\mu_{m, \T} = \frac{1}{m^n} \sum_{\alpha \in M(\T)} \dim R_{m, \alpha} \delta_{\alpha/m}$$ and the \textit{$\T$-invariant Duistermaat-Heckman measure} $\mu_\T$ on $\mathsf{}P(\T)$ is the weak limit $\mu_\T = \lim_{m \to \infty} \mu_{m, \T}$ over $m \in r\Z_{> 0}$, which exists by \cite[Theorem 2.31]{XuBook}.
\end{definition}

\begin{remark} By \cite[Lemma 2.33]{XuBook} $\mathsf{}P = \mathsf{}P_m$ for some $m$, so $\mathsf{}P$ is a compact convex rational polytope in $M(\T)_\R \cong \R^d$. 
\end{remark}

\begin{remark} \label{rem:flat_family_polytope} If $f: X \to S$ is a flat projective morphism with geometrically reduced fibers, a fiberwise $\T$-action, and an $f$-ample $\T$-linearized $\Q$-line bundle $L$, then for any $\alpha \in M(\T)$ and sufficiently large $r$ making $L^{\otimes r}$ a line bundle, the numbers $\dim H^0(X_s, L_s^{\otimes r})_{\alpha}$ are locally constant in $s \in S$. In fact, $f_*L^{\otimes r}$ admits a weight decomposition $f_*L^{\otimes r} = \bigoplus_{\alpha \in M(\T)} (f_*L^{\otimes r})_\alpha$ and $$\dim H^0(X_s, L_s^{\otimes r})_{\alpha} = \Rank((f_*L^{\otimes r})_\alpha)$$ since $H^i(X_s, L_s^{\otimes r}) = 0$ for $i > 0$, by \cite[Theorem III.12.11]{Har77}. As such, the moment polytopes of $\T \actson (X_s, L_s)$ and associated Duistermaat-Heckman measures are also locally constant in $s$.
\end{remark}

\subsection{Filtrations and Duistermaat-Heckman Measures} Throughout, we fix a polarized, integral scheme $(X, L)$ with a linearized $\T$-action with the same assumptions as above.

\begin{definition}
    A \textit{graded linear system $V_{\bullet}$ of $L$} is a collection of subspaces $V_m \subseteq R_m$, for $m \in r\N$, so that $V_m \cdot V_{m'} \subseteq V_{m + m'}$ for all $m, m' \in r\N$. A graded linear system $V_{\bullet}$ is \textit{$\T$-invariant} if $\T \cdot V_m \subseteq V_m$ for all $m \in r\N$. This induces weight decompositions $V_m = \bigoplus_{\alpha \in M(\T)} V_{m, \alpha}$, from which we define the \textit{$g$-weighted volume of $V_{\bullet}$} to be $$\Volg(V_{\bullet}) = \limsup_{m \to \infty} \frac{n!}{m^n} \sum_{\alpha \in M(\T)} g(\alpha/m) \dim V_{m, \alpha}.$$
\end{definition}
\begin{definition}
    The graded linear series given by $V_m = R_m$ for $m \in r\N$ defines the \textit{complete graded linear series of $L$}. Its $g$-weighted volume is called the \textit{$g$-weighted volume of $L$}, and is denoted by $\Volg(L)$.
\end{definition}
\begin{lemma}
    \label{lem:gvol_as_integral} The $g$-weighted volume of $L$ is a limit, and can be written as the integral $$\Volg(L) = n!\int_{\mathsf{}P} gd\mu_\T.$$
\end{lemma}
\begin{proof}
    For any $m \in r\N$, it follows from \cref{def:moment_dolytope_and_torusDH} that $$n!\int g d\mu_{m, \T} = \frac{n!}{m^n} \sum_{\alpha \in M(\T)} g(\alpha/m) \dim R_{m, \alpha}.$$ Since $\mu_{m, \T}$ converge weakly to $\mu_\T$, we conclude from the above that $$
    \lim_{m \to \infty} \frac{n!}{m^n} \sum_{\alpha \in M(\T)} g(\alpha/m) \dim R_{m, \alpha} = n! \int_{\mathsf{}P} gd\mu_\T.$$ The left side of the above equality agrees with $\Volg(L)$ by definition, so the result follows. 
\end{proof}

\begin{definition}{ \cite[Definition 3.14]{XuBook}} \label{def:filtration_def}
    A \textit{filtration} $F$ of $R(X, L)$ consists of subspaces $F^\lambda R_m \subset R_m$ for each $\lambda \in \R$ and $m \in r\N$ so that the following hold. \begin{enumerate}
    \item (Monotonicity) $F^\lambda R_m \subseteq F^{\lambda'}R_m$ for all real numbers $\lambda \geq \lambda'$.
    \item (Left Continuity) $F^\lambda R_m = \bigcap_{\lambda' < \lambda} F^{\lambda'}R_m$ for any real number $\lambda$.
    \item (Multiplicativity) $F^\lambda R_m \cdot F^{\lambda'}R_{m'} \subseteq F^{\lambda + \lambda'} R_{m + m'}$ for all real numbers $\lambda, \lambda'$ and $m, m' \in r\Z_{> 0}$. 
    \item \label{item:lb} (Linear Boundedness)  There exist real numbers $e_-, e_+$ so that $F^{me_-}R_m = R_m$ and $F^{me_+}R_m = 0$ for all $m \in r\Z_{> 0}$. 
 \end{enumerate} A filtration $F$ is \textit{$\T$-invariant} if it additionally satisfies:  \begin{enumerate}
    \item[(5)] $\T\cdot F^\lambda R_m \subseteq F^\lambda R_m$ for all $\lambda \in \R$ and $m \in r\N$.
 \end{enumerate}
\end{definition}

\begin{example}
    Suppose $X$ is integral with function field $K$. If $v$ is a valuation of $K$, $\lambda \in \R$, and $m \in r\N$, there are associated subsets $F_v^{\lambda} R_m \subseteq R_m$ given by $$F^\lambda_v R_m = \{s \in R_m \;|\;v(s) \geq \lambda\}.$$ The conditions of \cref{def:filtration_def} clearly hold, except possibly linear boundedness. This will hold when $v$ is divisorial, or when $X$ is klt and $v$ has finite log discrepancy, by \cite[Lemma 3.1]{blum2020thresholdsvaluationskstability}. If $v$ is a $\T$-invariant valuation, in the sense that $v(f) = v(t_g^* f)$ for any rational function $f \in K$ and torus element $g \in \T$, then $F_v$ is a $\T$-invariant filtration.
\end{example}

\begin{definition}
    \label{def:DH_measure}
    Given a $\T$-invariant filtration $F$, write $F^\lambda R_{m, \alpha} = F^\lambda R_m \cap R_{m, \alpha}$ and $\operatorname{Gr}^\lambda_F R_{m, \alpha} = F^\lambda R_{m, \alpha}/\bigcup_{\lambda' > \lambda} F^{\lambda'} R_{m, \alpha}$. For $m \in r\Z_{> 0}$ with $R_m \neq 0$, we define the \textit{$m$th $g$-weighted Duistermaat-Heckman measure of $F$} on $\R$ to be $$\mu^g_{m, F} = \frac{1}{N^g_m} \sum_{\lambda \in \R} \sum_{\alpha \in M(\T)} g(\alpha/m) (\dim Gr_F^\lambda R_{m, \alpha}) \cdot \delta_{\lambda/m} $$ where $N_m^g = \sum_\alpha g(\alpha/m) \dim R_{m, \alpha}$ and the \textit{$g$-weighted $S_m$-invariant of $F$} to be $$S^g_m(F) = \int_\R t d\mu^g_{m, F}(t).$$ Similarly, we define the \textit{$g$-weighted Duistermaat-Heckman measure} $\mu^g_F$ on $\R$ to be $$\mu^g_F = - \frac{1}{\Volg(L)} d\Volg(V^t_{\bullet})$$ where $V^t_{\bullet}$ is the $\T$-invariant graded linear series given by $\{F^{tm}R_m\}$. Lastly, we define the \textit{$g$-weighted $S$-invariant of $F$} to be $S^g(F) = \int_\R t d\mu^g_F(t)$. Denote by $[\lambda_{\min}(F), \lambda_{\max}(F)]$ the support of $\mu^g_F$.
\end{definition}

\begin{remark}
    If $g \equiv 1$, we write the Duistermaat-Heckman measure associated to a $\T$-invariant filtration $F$ as $\mu_F$ and call it the \textit{unweighted Duistermaat-Heckman measure} associated to $F$. Note that this measure agrees with the Duistermaat-Heckman measure appearing in \cite[Definition 3.20]{XuBook}.
\end{remark}
\begin{remark}
    \label{rem:dh_conv}
    It follows from the proof of \cite[Lemma 3.25]{XuBook} that $\mu^g_F$ is the weak limit of the measures $\mu^g_{m, F}$. In particular, $S^g(F) = \lim_{m \to \infty} S^g_m(F)$.
\end{remark}
\begin{lemma}
    \label{lem:DH_absolute_continuity}
    Let $\mu_F$ be the unweighted Duistermaat-Heckman measure on $\R$ associated to $F$. If $g_{\min}$ and $g_{\max}$ are the minimum and maximum of $g$ on the moment polytope respectively, then $$\frac{g_{\min} \Vol(L)}{\Volg(L)} \mu_F(U) \leq \mu_F^g(U) \leq \frac{g_{\max} \Vol(L)}{\Volg(L)}  \mu_F(U)$$ for any measurable subset $U \subseteq \R$. In particular, $\mu_F^g(U) =0 $ if and only if $\mu_F(U) = 0$. 
\end{lemma}
\begin{proof}
Let $\Sigma(L)$ denote the Newton-Okounkov body of $L$ and $G^F: \Sigma(L) \to \R$ the concave transform associated to $F$: $$G^F(z) = \sup_{} \{t \in \R\;|\;z \in \Delta(V^t_{\bullet})\}.$$ (cf. \cite[Definition 3.23]{XuBook}) Then, $\mu_F = \frac{1}{\operatorname{Vol}(\Sigma(L))}G^F_* \lambda_{\Sigma(L)}$ where $\lambda_{\Sigma(L)}$ is the Lebesgue measure on $\Sigma(L)$, by \cite[Definition 3.24]{XuBook}. If $p: \Sigma(L) \to \mathsf{}P$ is the affine map of \cite[(2.23)]{XuBook}, so that $\mu_{\mathbf{T}} = p_* \lambda_{\Sigma(L)}$, we may write the weighted Duistermaat-Heckman measure as $$\mu^g_F = \frac{1}{\Volg(\Sigma(L))}G^F_* ((g \circ p) \cdot \lambda_{\Sigma(L)}).$$ Above, $(g \circ p) \cdot \lambda_{\Sigma(L)}$ is the measure $U \mapsto \int_U g(p(z)) d\lambda_{\Sigma(L)}(z)$ and $\Volg(\Sigma(L))$ is the volume of $\Sigma(L)$ with respect to this measure. The result follows from the inequalities $$ \int_U g_{\min} d\lambda_{\Sigma(L)}(z) \leq \int_U g(p(z)) d\lambda_{\Sigma(L)}(z) \leq \int_U g_{\max} d\lambda_{\Sigma(L)}(z).$$
\end{proof}

\begin{remark} By the above lemma, the bounds $\lambda_{\min}(F)$ and $\lambda_{\max}(F)$ defined in \cref{def:DH_measure} agree with the usual ones in \cite[Definition 3.20]{XuBook}. In particular, they don't depend on the weight function $g$. 
\end{remark}

\begin{remark}
    \label{rem:Sg_as_integralofg} In the proof of \cref{lem:DH_absolute_continuity} we observed $$\mu^g_F = \frac{1}{\Volg(\Sigma(L))}G^F_* ((g \circ p) \cdot \lambda_{\Sigma(L)})$$ where $G^F$ is the concave transform associated to $F$, regarded as a real-valued function. As a consequence, we may rewrite $S^g(F)$ as the integral $$S^g(F) = \frac{n!}{\Volg(L)}\int_{\Sigma(L)} G^F(z) g(p(z)) d\lambda_{\Sigma(L)}(z).$$
\end{remark}
\begin{lemma}
    Let $g_j: \mathsf{}P \to \mathbf{R}_{> 0}$ be a sequence of continuous functions on the moment polytope of a polarized $\T$-variety $(X, L)$. If $g_j$ converge uniformly on $\mathsf{}P$ to a weight function $g$, then $$\Volg(L) = \lim_{j \to \infty} \operatorname{vol}^{g_j}(L) \text{  and  }S^g(F) = \lim_{j \to \infty} S^{g_j}(F).$$
\end{lemma}
\begin{proof}
    Since $g_j$ converge uniformly to $g$ on $\mathsf{}P$, we may interchange the limit and the integral to write \begin{align*} \lim_{j \to \infty} \vol^{g_j}(L) &= \lim_{j \to \infty} n!\int_{\mathsf{}P} g_j d\mu_\T \\ &= n!\int_{\mathsf{}P} g d\mu_\T = \vol^g(L).\end{align*} Similarly, since the functions $G^F \cdot (g_j \circ p)$ converge uniformly to $G^F \cdot (g \circ p)$ on the Newton-Okounkov body $\Sigma(L)$, we may write  \begin{align*}
        \lim_{j \to \infty} S^{g_j}(F) &= \lim_{j \to \infty} \frac{n!}{\Vol^{g_j}(L)}\int_{\Sigma(L)} G^F(z) g_j(p(z)) d\lambda_{\Sigma(L)}(z)\\
        &= \frac{n!}{\Vol^{g}(L)}\int_{\Sigma(L)} G^F(z) g(p(z)) d\lambda_{\Sigma(L)}(z) = S^g(F)
    \end{align*} as required.
\end{proof}

\begin{lemma}
    \label{lem:wtdSTineq}
        Let $F$ be a $\T$-invariant filtration of a polarized $\T$-variety $(X, L)$ of dimension $n$ so that $\lambda_{\min}(F) \geq 0$. Then \[\frac{g_{\min} \Vol(L)}{(n + 1)\Volg(L)} \lambda_{\max}(F) \leq S^g(F) \leq \lambda_{\max}(F).\]
\end{lemma}
\begin{proof}
The second inequality is clear. The first inequality holds in the special case that $g \equiv 1$ by \cite[Lemma 3.31]{XuBook}. Combining this special case with \cref{lem:DH_absolute_continuity} completes the proof.
\end{proof}

\begin{definition}
    The \textit{$g$-weighted $\mathbf{J}$-norm} of a linearly bounded $\T$-invariant filtration $F$ is $\mathbf{J}^g(F) = \lambda_{\max}(F) - S^g(F).$ 
\end{definition}

\begin{lemma}
    \label{lem:norm_equiv}
If $F$ is a $\T$-invariant filtration of $R(X, L)$, then $$\frac{g_{\min} \Vol(L)}{\Volg(L)} \mathbf{J}(F) \leq \mathbf{J}^g(F) \leq \frac{g_{\max} \Vol(L)}{\Volg(L)} \mathbf{J}(F)$$ where $\mathbf{J} = \lambda_{\max} - S$ is the $\mathbf{J}$-norm for $g \equiv 1$. In particular, given a $\T$-invariant filtration $F$, $\mathbf{J}^g(F) = 0$ if and only if $\mathbf{J}(F) = 0$, in which case $$\lambda_{\max}(F) = \lambda_{\min}(F) = S(F) = S^g(F).$$
\end{lemma}
\begin{proof}
We may write $\mathbf{J}^g(F) $ as the integral $$\mathbf{J}^g(F) = \int_{-\infty}^\infty (\lambda_{\max} - t)d\mu_F^g.$$ Since $\lambda_{\max} - t$ is nonnegative on the support $[\lambda_{\min}, \lambda_{\max}]$ of both $\mu_F^g$ and $\mu_F$, the result follows from \cref{lem:DH_absolute_continuity}.
\end{proof}

\subsection{Weighted Ding Invariants and Stability} Here, we define $g$-weighted Ding stability of $(X, \Delta)$ via test configurations. For simplicity of presentation, this will be the main notion of weighted K-stability used in this paper. Many of the results and definitions below have unweighted versions in \cite[Chapter 3]{XuBook}. 
Throughout, fix a log Fano pair $(X, \Delta)$ with a $\T$-action and denote $L :=  -K_X - \Delta$. We view $(X, L)$ as a polarized $\T$-variety by endowing $L$ with its canonical linearization. 

\begin{definition}
A \textit{test configuration} $(\calX, \calL)$ of $(X, \Delta)$ consists of \begin{enumerate}
    \item a flat proper morphism $\pi: \calX \to \mathbf{A}^1$;
    \item a $\G_m$-action on $\calX$ extending the standard $\G_m$-action on $\A^1$;
    \item a $\G_m$-linearized $\pi$-ample $\Q$-line bundle $\calL$ on $\calX$;
    \item \label{item:eqisom_cond} a $\G_m$-equivariant isomorphism \begin{align} \label{eq:eqisom_equation}(\calX, \calL)|_{\A^1 \setminus \{0\}} \cong (X, L) \times \G_m\end{align} where the action on the right is the product of the trivial action on $(X, L)$ with the standard action of $\G_m$ on itself. 
\end{enumerate}
Given a test configuration $(\calX, \calL)$, we denote by $\Delta_{\calX}$ the closure of $\Delta \times (\A^1 \setminus \{0\})$ in $\calX$. We call $(\calX, \calL)$ \textit{special} if in addition to the above, it satisfies \begin{enumerate}
    \item[(5)] $\calX$ is normal and $(\calX, \Delta_{\calX} + \calX_0)$ is plt;
    \item[(6)] $\calL \sim_\Q -K_{\calX/\A^1} - \Delta_{\calX}$ and the $\G_m$-linearization of $\calL$ is the relative log  anticanonical linearization coming from the $\G_m$-action on $(\calX, \Delta_{\calX})$.
\end{enumerate}

A test configuration $(\calX, \calL)$ of $(X, \Delta)$ is \textit{$\T$-equivariant} if there is a linearized $\T$-action on $(\calX, \calL)$, commuting with the $\G_m$-action on $(\calX, \calL)$, which endows $\pi$ with a fiberwise $\T$-action and makes the isomorphism of \cref{item:eqisom_cond} $\T$-equivariant. In this case, the $\T$-action on the right side of equation \cref{eq:eqisom_equation} is the product of the $\T$-action on $(X, \Delta)$ with the trivial $\T$-action on $\A^1 \setminus \{0\}$.
 \end{definition}

\begin{remark}
    When $(\calX, \calL)$ is a $\T$-equivariant special test configuration of $(X, \Delta)$, we denote it by $(\calX, \Delta_{\calX})$ since $\calL$ and its induced $\T \times \G_m$-linearization are obtained from this data.
\end{remark}

\begin{definition}
    Suppose $(\calX, \calL)$ is a test configuration of $(X, \Delta)$. Let $r$ be a sufficiently divisible integer so that $r\calL$ and $rL$ are line bundles. The \textit{filtration associated to $(\calX, \calL)$}, denoted by $F_{(\calX, \calL)}$, is the filtration of $R(X, L) = \bigoplus_{m \in r\N} H^0(X, mL)$ given by $$F_{(\calX, \calL)}^\lambda R_m = \Im\big(H^0(\calX, m\calL)_{\lceil \lambda \rceil} \lre H^0(\calX_1, m\calL|_{\calX_1}) = H^0(X, mL)\big),$$ given $\lambda \in \R$ and $m \in r\N$.
\end{definition}

\begin{remark}
    If $(\calX, \calL)$ is $\T$-equivariant, then since $1 \in \A^1$ is a $\T$-fixed point, the above map of vector spaces is $\T$-equivariant. It follows that $F_{(\calX, \calL)}$ defines a $\T$-invariant filtration of $R(X, L)$, for some $r \in \Z_{> 0}$. By \cite[Proposition 2.15]{boucksom2016uniformkstabilityduistermaatheckmanmeasures}, this construction gives a correspondence between finitely generated $\T$-invariant filtrations and $\T$-equivariant test configurations of a polarized pair $(X, L)$.
\end{remark}

\begin{definition}
    \label{def:ding_definition}
Let $F$ be a $\T$-invariant filtration of $R = R(X, L)$ for some $r$ making $rL$ Cartier, and let $\delta \in \R_{> 0}$ be a positive real number. The \textit{$\delta$-lc slope} of $F$ is $$\mu(F, \delta) = \sup\{t \in \R\;|\;\operatorname{lct}(X, \Delta; I_{\bullet}^{(t)}) \geq \delta\}$$ where $I_{\bullet}^{(t)}$ is the graded system of base ideals of $V_{\bullet}^{(t)}$. (cf. \cite[Definition 3.42]{XuBook}) The \textit{$g$-weighted Ding Invariant of $F$} is $$\bfD^g(F, \delta) := \mu(F, \delta) - S^g(F).$$ If $\delta$ is omitted in the notation, it is assumed $\delta = 1$. The pair $(X, \Delta)$ is \begin{enumerate} \item \textit{$g$-weighted Ding semistable} if $\bfD^g(F) \geq 0$ for every filtration $F$ of $R(X, L)$ induced by a $\T$-equivariant test configuration $(\calX, \calL)$ of $(X, \Delta)$;
\item \textit{$g$-weighted Ding polystable} if it is $g$-weighted Ding semistable and $\bfD^g(F) > 0$ for all filtrations $F$ induced by $\T$-equivariant special test configurations which are not a product. 
\end{enumerate}
\end{definition}

\begin{example}
    \label{ex:Fut_vs_S}
Let $F_{\calX, \Delta_{\calX}}$ be the $\T$-invariant filtration associated to a $\T$-equivariant special test configuration $(\calX, \Delta_{\calX})$ of $(X, \Delta)$. Then, $\mathbf{D}^g(F) = -S^g(F)$ so $(X, \Delta)$ is $g$-weighted Ding semistable only if $S^g(F_{\calX, \Delta_{\calX}}) \leq 0$ for all $\T$-equivariant special test configurations  $(\calX, \Delta_{\calX})$ of $(X, \Delta)$.
\end{example}

\begin{proposition}
    \label{g-ding-stability}
    Let $(X, \Delta)$ be a $g$-weighted Ding semistable log Fano pair with a $\T$-action. Then, for any $\T$-invariant linearly bounded filtration $F$ of $R(X, -K_X - \Delta)$, $\bfD^g(F) \geq 0$.
\end{proposition}
\begin{proof}
    This can be proven by considering the test configurations constructed in \cite[Section 4.2]{fujita2015optimalboundsvolumeskahlereinstein}, as in the proof of \cite[Theorem 3.64]{XuBook}. We leave the details to the reader.
\end{proof}

\subsubsection{Shifting and Scaling Filtrations} We conclude this section by reviewing some useful operations on filtrations of the section ring $R(X, L)$ and noting that they don't affect the sign of the weighted Ding invariant. 

\begin{definition}
    Let $F$ be a filtration of $R(X, L)$ and $c$ be a real number. The \textit{$c$-shift of $F$} is the filtration defined by $$G^\lambda R_m = F^{\lambda - mc}R_m.$$ If $c >0$,  the \textit{$c$-scaling of $F$} is the filtration defined by $$G^\lambda R_m = F^{\lambda/c}R_m$$ for $\lambda \in \R$ and $m \in r\N$.
\end{definition}

\begin{lemma}
    \label{lem:ding_mult}
    Let $\delta > 0$ and $c \in \R$. If $G$ is the $c$-shift of a $\T$-invariant filtration $F$, then $\mathbf{D}^g(F, \delta) = \mathbf{D}^g(G, \delta)$. If $c > 0$ and $G$ is the $c$-scaling of a $\T$-invariant filtration $F$, then $\mathbf{D}^g(F, \delta) = c^{-1} \mathbf{D}^g(G, \delta)$. In particular, we may scale and shift a filtration $F$ without changing the sign of $\mathbf{D}^g(F)$.
\end{lemma}
\begin{proof}
    We only prove the second assertion as they are similar. We will show $S^g(F) = c^{-1}S^g(G)$ and $\mu(F, \delta) = c^{-1} \mu(G, \delta)$ to conclude. It follows from \cref{def:DH_measure} that for any $m \in r\N$, $$S^g_m(G) = \frac{1}{mN_m^g}\sum_{\lambda \in \R} \sum_{\alpha \in M(\T)} \lambda g(\alpha/m) (\dim \operatorname{Gr}_G^\lambda R_{m, \alpha}).$$ By hypothesis, we have $\operatorname{Gr}_G^\lambda R_{m, \alpha}= \operatorname{Gr}_F^{\lambda/c} R_{m, \alpha}$, so that $$c^{-1}S^g_m(G) = \frac{1}{mN_m^g}\sum_{\lambda \in \R} \sum_{\alpha \in M(\T)} (\lambda/c) g(\alpha/m) (\dim \operatorname{Gr}_F^{\lambda/c} R_{m, \alpha}) = S^g_m(F).$$ Taking a limit $m \to \infty$ yields $S^g(F) = c^{-1}S^g(G)$. On the other hand, we have the following equality of sets of real numbers: \begin{align*}  \{t \in \R\;|\;\operatorname{lct}(X, \Delta; I^{(t)}_{\bullet}(F)) \geq \delta\}  &= \{t \in \R\;|\;\operatorname{lct}(X, \Delta; I^{(ct)}_{\bullet}(G)) \geq \delta\} \\ &= c^{-1} \{t \in \R\;|\;\operatorname{lct}(X, \Delta; I^{(t)}_{\bullet}(G)) \geq \delta\}.\end{align*} Taking the supremum of both ends yields $\mu(F, \delta) = c^{-1} \mu(G, \delta)$.
\end{proof}

\subsection{Weighted K-Moduli} We recall the definition of the $g$-weighted K-moduli stack.

\begin{definition}[{\cite{blxz25}}]
    \label{def:family_def}
    A \textit{$\T$-equivariant family of log Fano pairs $f: (X, \Delta) \to S$ marked by $N$} is a family of log Fano pairs marked by $N$ as in \cite[Definition 7.22]{XuBook}, with a fiberwise $\T$-action. In particular, \begin{enumerate}
        \item each fiber $(X_t, \Delta_t)$ is a log Fano pair with a $\T$-action for $t \in S$.
        \item the divisor $N\Delta := D$ is a K-flat family of relative Mumford effective $\Z$-divisors.
        \item the reflexive power $\omega_{X/S}^{[m]}(m\Delta)$ is a flat divisorial sheaf over $S$ for any $m \in N\Z$, and for some negative $m$, $\omega_{X/S}^{[m]}(m\Delta)$ is ample and Cartier over $S$. 
    \end{enumerate}
    \end{definition}

\begin{definition}
Given a marking $N$, weight function $g: \mathsf{}P \to \R_{> 0}$, a volume $V$, and a dimension $n$, the \textit{$g$-weighted K-moduli stack} $\gKstack$ is the category over $\operatorname{Sch}_{/k}$ whose fiber over a scheme $S$ is the groupoid $$\left\{\ \parbox[c]{.8\linewidth}{%
\centering
$\T$-equivariant families of $n$-dimensional log Fano pairs $f:(X, \Delta) \to S$ marked by $N$, with $\T$ acting effectively on each fiber, moment polytope $\mathsf{}P$, volume $(-K_{X_t} - \Delta_t)^n = V$, and such that $(X_t, \Delta_t)$ is $g$-weighted Ding semistable for all $t \in S$.}\right\}$$
By \cref{rem:flat_family_polytope}, the weighted volume $\Volg(-(K_{X_t} + \Delta_t))$ is locally constant in $t \in S$.
\end{definition}
\begin{theorem}{\cite{blxz25}}\label{thm:blxz_moduli}
   For a marking $N$, a dimension $n$, moment polytope $\mathsf{}P \subset M(\T)_\R$, weight function $g: \mathsf{}P \to \R_{>0}$, and volume $V$, the $g$-weighted K-moduli stack $\gKstack$ defined above \begin{enumerate}
    \item \label{item:stack_quotient} is an algebraic stack of finite type over $k$ with affine diagonal;
    \item \label{item:good_moduli} admits a proper good moduli space $\gKstack \to \gKspace$ parameterizing $g$-weighted Ding polystable log Fano pairs.
   \end{enumerate}
\end{theorem}

\subsection{Harder-Narasimhan Filtrations} \label{subsec:HN_subsection} Throughout, we fix a flat projective morphism to a smooth projective curve $f: X \to C$ with integral fibers and a fiberwise $\T$-action. We also fix an $f$-ample $\Q$-line bundle $L$ on $X$, with $r \in \Z_{> 0}$ making $rL$ a line bundle. In this case, $f_*L^m := \mathcal{R}_m$ is torsion-free and hence a vector bundle on $C$ for $m \in r\N$. Each $\mathcal{R}_m$ thus has a  \textit{Harder-Narasimhan filtration} $$0 = E_0 \subseteq E_1 \subseteq \cdots \subseteq E_l = \mathcal{R}_m,$$ which is characterized by the fact that its graded pieces $E_i/E_{i - 1}$ are slope semistable vector bundles of slope $$\lambda_i := \mu(E_i/E_{i - 1}) = \deg(E_i/E_{i - 1})/\Rank(E_i/E_{i - 1})$$ where $\lambda_1 > \cdots > \lambda_l$.

\begin{definition}
    \label{def:HN_filtration_def}
    If $f: X \to C$ and $L$ are as above, we define $F_{\text{HN}}^\lambda \mathcal{R}_m = E_i$, where $i = \#\{j \;|\; \lambda_j \geq \lambda\}$ (so $F_{\text{HN}}^\lambda \mathcal{R}_m = E_0 = 0$ for $\lambda > \lambda_1$). By \cite[Lemma 9.17]{XuBook} given a fiber $(X_t, L_t)$ over a point $t \in C$, restriction then gives a filtration $$F^
    \lambda_{\text{HN}} R_m(X_t, L_t) = \operatorname{Image}(F_{\text{HN}}^\lambda \mathcal{R}_m \otimes k(t) \lre H^0(X_t, L_t^m))$$ on the section ring $R(X_t, L_t)$, in the sense of \cref{def:filtration_def}, provided that $r$ is chosen sufficiently divisible.
\end{definition}

\begin{remark}
    \label{rem:G_HN_filtration_remark}
    Suppose a linear algebraic group $G$ acts on $C$ via $\sigma: G \times C \to C$ and $E$ is a $G$-linearized vector bundle on $C$. If $E$ has Harder-Narasimhan filtration $$0 = E_0 \subseteq \cdots \subseteq E_l = E,$$ then by the uniqueness of Harder-Narasimhan filtrations, the isomorphisms $\sigma^*E \cong \operatorname{pr}_2^*E$ defining the linearization of $E$ restrict to isomorphisms $\sigma^*E_i \cong \operatorname{pr}_2^*E_i$ for all $i$. These then define $G$-linearizations of each $E_i$. In the case that the action on $C$ is trivial and $G = \T$, this implies that each $E_i$ admits a weight decomposition $E_i = \bigoplus_{\alpha \in M(\T)} E_{i, \alpha}$ so that $$0 = E_{0, \alpha} \subseteq E_{1, \alpha} \subseteq \cdots \subseteq E_{l, \alpha} = E_\alpha$$ are the Harder-Narasimhan filtrations for $E_{\alpha}$ for all $\alpha \in M(\T)$, with some possible equalities among the above inclusions. In particular, in the setting of \cref{def:HN_filtration_def}, $F_{\text{HN}}$ is a $\T$-invariant filtration of $R(X_t, L_t)$ for all $t \in C$. 
\end{remark}

\begin{proposition}
    \label{prop:gvol_is_S_drop}
    If $V = \Volg(X_t, L_t)$ is the weighted volume of the polarized fiber over any $t \in C$ and $F_{\text{HN}}$ is the induced Harder-Narasimhan filtration of $R(X_t, L_t)$, then $$\frac{1}{(n + 1) V} \Volg(L) = \int_0^\infty x d\mu^g_{F_{\text{HN}}}(x).$$
\end{proposition}
\begin{proof}
    We follow the proof of the analogous statement in  \cite[Theorem 9.20]{XuBook}. Denote by $p(C)$ the genus of $C$. We may assume $L$ is big, since otherwise both quantities above would be zero. First, consider $$0 = E_{0, \alpha } \subseteq \cdots \subseteq E_{l, \alpha} = F_{\text{HN}}^{2p(C)}\mathcal{R}_{m, \alpha}$$ the Harder-Narasimhan filtration of $F_{\text{HN}}^{2p(C)}\mathcal{R}_{m, \alpha}$ for some weight $\alpha \in M$. Then, each semistable quotient $E_{i, \alpha}/E_{i - 1, \alpha}$ has slope at least $2p(C)$, so that by \cite[Lemma 9.3]{XuBook}, $H^1(C, E_{i, \alpha}/E_{i - 1, \alpha}) = 0.$
    Hence, we may compute using Riemann-Roch for vector bundles \begin{align*}
        h^0(F_{\text{HN}}^{2p(C)}\mathcal{R}_{m, \alpha}) &= \sum_{i = 1}^l h^0(E_{i, \alpha}/E_{i - 1, \alpha})\\
        &= \sum_{i = 1}^l \Rank(E_{i, \alpha}/E_{i - 1, \alpha}) (\mu(E_{i, \alpha}/E_{i - 1, \alpha}) + 1 - p(C)).
    \end{align*} This then implies that \begin{align*}
       \frac{1}{mN^g_m} \sum_{\alpha \in M} g(\alpha/m) h^0(F^{2p(C)}\calR_{m, \alpha})  &=  \frac{1}{m N_m^g}  \sum_{\alpha \in M} g(\alpha/m) \sum_{i = 1}^l \Rank(E_{i, \alpha}/E_{i - 1, \alpha}) (\mu(E_{i, \alpha}/E_{i - 1, \alpha})) \\& + \frac{(1 - p(C))}{mN_m^g} \sum_{\alpha \in M} g(\alpha/m) \operatorname{Rank}(F^{2p(C)}\calR_{m, \alpha}).
    \end{align*} This first summand agrees with $\int_{2p(C)/m}^\infty t d\mu^g_{m, F_{\text{HN}}}$, and the second summand tends to zero as $m \to \infty$. Thus, we may take a limit to conclude that $$\lim_{m \to \infty }\frac{1}{mN^g_m} \sum_{\alpha \in M} g(\alpha/m) h^0(F^{2p(C)}\calR_{m, \alpha}) = \int_0^\infty t d\mu^g_{F_{\text{HN}}}.$$ Since the slopes appearing in the Harder-Narasimhan filtration of $\mathcal{R}_{m}/F^0_{\text{HN}}\mathcal{R}_m$ are all less than $0$, we have $H^0(\mathcal{R}_{m}/F^0_{\text{HN}}\mathcal{R}_m) = 0$ for all $m \in r\N$. Hence, it suffices to consider the asymptotic behavior of the intermediate pieces: $H^0(F^{0}_{\text{HN}}\mathcal{R}_{m, \alpha}/F^{2p(C)}_{\text{HN}}\mathcal{R}_{m, \alpha})$. Similarly, by taking a weight decomposition as above, we can argue as in the proof of \cite[Theorem 9.20]{XuBook} that $$\sum_{\alpha \in M(\T)} g(\alpha/m) h^0(F_{\text{HN}}^0\mathcal{R}_{m, \alpha}/F_{\text{HN}}^{2p(C)}\mathcal{R}_{m, \alpha}) \leq (3p(C) + 1) N_m^g$$ to conclude that $$\lim_{m \to \infty} \frac{1}{mN_m^g} \sum_{\alpha \in M} g(\alpha/m) h^0(\mathcal{R}_{m, \alpha}) = \lim_{m \to \infty} \frac{1}{mN_m^g} \sum_{\alpha \in M} g(\alpha/m) h^0(F^{2p(C)}_{\text{HN}}\mathcal{R}_{m, \alpha}) = \int_0^{\infty} t d\mu^g_{F_{\text{HN}}}.$$ Multiplying in the appropriate factorial coefficients gives the result. 
\end{proof}

\subsection{$\mathbf{R}$-Twisted Vector Bundles} \label{subsec:Rvb_subsection} Since the CM class defined in \cref{sec:CM_section} may not be a $\Q$-line bundle, or even proportional to one, we need to discuss the positivity of $\R$-twisted vector bundles. We refer to \cite[Section 6.2]{laz2} for $\Q$-twists, and make a slight generalization. 

\begin{definition}
    An \textit{$\R$-twisted vector bundle} on a normal projective variety $X$ is an expression of the form $E \langle \gamma \rangle$ where $E$ is a vector bundle on $X$ and $\gamma \in N^1(X)_\R$. They are subject to the following equivalence relation: $$E \langle \gamma + c_1(L) \rangle \sim (E \otimes L) \langle \gamma \rangle  \;\text{ for } \gamma \in N^1(X)_\R \text{ and } L \in \operatorname{Pic}(X).$$ An $\R$-twisted vector bundle $E \langle \gamma \rangle$ is \textit{nef} if $c_1(\mathcal{O}_{\P(E)}(1)) + \pi^* \gamma$ is nef, where $$\pi: \P(E) = \operatorname{Proj}_X \operatorname{Sym}^\bullet(E) \lre X$$ is the associated projective bundle of one-dimensional quotients.  
\end{definition}

\begin{remark} It's straightforward to verify that the condition of being nef is well defined up to this equivalence. We can define the following standard operations on $\R$-twisted vector bundles as follows. \begin{enumerate}
    \item $E \langle \gamma \rangle \oplus E' \langle \gamma \rangle := (E \oplus E')\langle \gamma \rangle.$
    \item $E \langle \gamma \rangle \otimes E' \langle \gamma' \rangle := (E \otimes E') \langle \gamma + \gamma' \rangle$.
    \item $\operatorname{Sym}^d(E \langle \gamma \rangle) := \operatorname{Sym}^d(E) \langle d\gamma \rangle$.
    \item $\bigwedge^d(E \langle \gamma \rangle) := \bigwedge^d(E) \langle d\gamma \rangle$.
    \end{enumerate}
\end{remark}

\begin{lemma}
        \label{lem:curve_nef}
    An $\R$-twisted vector bundle $E\langle \gamma \rangle$ on a normal projective variety $X$ is nef if and only if for every morphism from a smooth projective curve $f: C \to X$ and every quotient $f^*E \to L$ to a line bundle, $\deg L + \deg f^* \gamma \geq 0$. 
\end{lemma}
\begin{proof}
The data of such a quotient is the same as a lift $f'$ of $f$ $$\begin{tikzcd}
    C \arrow[rd, "f"'] \arrow[r, "f'"] & \P(E) \arrow[d, "\pi"] \\
                                 & X                     
    \end{tikzcd}$$ so that $f'^*\mathcal{O}_{\P(E)}(1) = L$. As such, the condition is evidently equivalent to the nefness of $c_1(\O_{\P(E)}(1)) + \pi^* \gamma$.
\end{proof}

\begin{lemma}
    \label{lem:ggg_criterion}
    Fix a smooth projective curve $C$, a vector bundle $E$ on $C$, and a $\Q$-line bundle $L$ on $C$ with $L^{\otimes r }$ a line bundle. If there exists a line bundle $M$ on $C$ so that for every $m \in r\N$, $E^{\otimes m} \otimes L^{\otimes m } \otimes M$ is generically globally generated, then $E \langle c_1(L)\rangle $ is a nef $\Q$-twisted vector bundle.
\end{lemma}
\begin{proof}
    To show $E \langle c_1(L) \rangle $ is nef using \cref{lem:curve_nef}, fix a morphism $f: C' \to C$ and a quotient $f^*E \to L'$. Taking tensor powers we get surjections $f^*(E^{\otimes m}) \to {L'}^{m} $ so that ${L'}^{m} \otimes f^*(L^{m} \otimes M)$ is effective and hence $$m \deg(L') + m \deg(f^*L) + \deg(f^*M) \geq 0$$ for any $m \in r\N$. Dividing by $m$ and taking a limit $m \to \infty$ gives the result.
\end{proof}
\begin{proposition}
    \label{prop:nef_dushforward_criterion}
    Let $f: (X, \Delta) \to C$ be a projective flat morphism with reduced fibers, where $\Delta$ is a flat $\Q$-divisor over $C$, and let $L$ be a line bundle on $X$. Fix also a nef class $\gamma \in N^1(C)_\R$. Suppose that \begin{enumerate}
        \item $K_X + \Delta$ is $\Q$-Cartier and $(X_t, \Delta_t)$ is klt for $t \in C$.
        \item $L - K_{X/C} - \Delta + f^*\gamma$ is nef and $f$-ample. 
    \end{enumerate} Then, $f_*(L) \langle \gamma \rangle$ is a nef $\R$-twisted vector bundle on $C$.
\end{proposition}

\begin{proof}
     By approximating $\gamma$ from above by rational classes, we may assume $\gamma \in N^1(C)_\Q$ and that $r\gamma = c_1(L')$ for some integer $r$ and $L' \in \operatorname{Pic}(C)$. Then, if $p \in C$ is a closed point, the proof of \cite[Theorem 9.25]{XuBook} gives that $ f_*(L)^{\otimes rm} \otimes {L'}^m \otimes \omega_C(2p)$ is generically globally generated for $m \in \N$, where $\omega_C$ is the canonical sheaf of $C$. The result then follows from \cref{lem:ggg_criterion}.
\end{proof}

\section{Weighted Uniform Stability} \label{sec:wtd_unif_stab}

As in \cite{XZ20a}, we will need several results about weighted K-stability to establish positivity of the CM line bundle. In this section, we introduce a weighted version of reduced uniform stability and prove a weighted analogue of the key result \cite[Theorem 3.50]{XuBook}, which is needed to translate uniform stability inequalities to positivity statements. 

\subsection{Weighted Reduced Stability}Throughout, $(X, \Delta)$ is a log Fano pair with a $\T$-action, and $\T' \subset \operatorname{Aut}^\T(X, \Delta)$ is a maximal torus inducing a $\T \times \T'$-action on $X$. We also fix an integer $r \in \Z_{>0}$ so that $rL := -r(K_X + \Delta)$ is a line bundle, and denote by $M'$ and $N'$ the weight and coweight lattices of $\T'$. There is then an action on the section ring $R(X, L)$, which induces a weight decomposition $$R = \bigoplus_{m \in r\N, \alpha \in M, \alpha' \in M'} R_{m, \alpha, \alpha'}.$$ We also fix a weight function $g: \mathsf{}P \to \R_{> 0}$ for this linearized $\T$-action. 

\begin{definition}
    \label{def:reduced_stab_defs}
     Given $\xi \in N'_\R$, we define $$S^g(\xi) := \lim_{m \to \infty} \frac{1}{N^g_m m} \sum_{(\alpha, \alpha') \in M \times M'} \dim(R_{m, \alpha, \alpha'})\cdot g(\alpha/m) \cdot \langle \alpha', \xi \rangle.$$ \end{definition}

\begin{lemma} \label{lem:vanishFut_gm} If $(\calX_\xi, \Delta_{\calX_\xi})$ denotes the product test configuration of $(X, \Delta)$ associated to $\xi \in N'$, then $S^g(F_{\calX_\xi, \Delta_{\calX_\xi}}) = S^g(\xi).$ In particular, the above limit exists and if $(X, \Delta)$ is $g$-weighted Ding semistable, then $
        S^g(\xi) = 0$ for all $\xi \in N'$. \end{lemma}

\begin{proof}
    This follows from the same argument as \cite[Lemmas 6.4 and 6.10]{XuBook}, but using \cref{def:DH_measure,def:reduced_stab_defs} and \cref{ex:Fut_vs_S}. 
\end{proof}

\begin{definition} \label{def:twist_filts_defs}
If $F$ is a $\T \times \T'$ invariant filtration of $R(X, L)$ and $\xi \in N'_\R$, we define the \textit{$\xi$-twist of $F$} to be the $\T \times \T'$ invariant filtration given by $$ F^\lambda_\xi R_{m, \alpha'} = F^{\lambda - \langle \xi, \alpha' \rangle} R_{m, \alpha'}$$ for $\alpha' \in M'$. Lastly, we define the \textit{reduced $g$-weighted $\mathbf{J}$-norm} to be $\mathbf{J}^g_{\T'}(F) = \inf_{\xi \in N'_\R} \mathbf{J}^g(F_\xi).$ We say $(X, \Delta)$ is \textit{reduced uniformly $g$-weighted Ding stable of slope $\eta \in (0,1]$} if for any $\T \times \T'$ invariant filtration $F$ of $R(X, L)$ induced by a normal test configuration, we have $\mathbf{D}^g(F) \geq \eta \mathbf{J}_{\T'}^g(F)$.
\end{definition}

\begin{lemma}
    \label{lem:ding_twist}
    If $F$ is a $\T \times \T'$-invariant filtration of $R(X, L)$ and $\xi \in N'_\R$, then $\mathbf{D}^g(F_\xi) = \mathbf{D}^g(F) - S^g(\xi)$. In particular, if $(X, 
    \Delta)$ is $g$-weighted Ding semistable, then $\mathbf{D}^g(F_\xi) = \mathbf{D}^g(F)$ for all $\xi \in N'_\R$.
\end{lemma}
\begin{proof}
For $\xi \in N'_\R$, we see from \cref{def:DH_measure,def:reduced_stab_defs} that $$S_m^g(F_\xi) = S_m^g(F) + \frac{1}{mN^g_m} \sum_{(\alpha , \alpha') \in M \times M'} \dim(R_{m, \alpha, \alpha'})g(\alpha/m)\langle \xi, \alpha' \rangle.$$ Taking a limit $m \to \infty$ gives $S^g(F_\xi) = S^g(F) + S^g(\xi)$. The result then follows from the fact that $\mu(F) = \mu(F_\xi)$, which holds by \cite[Lemma 6.24]{XuBook}. The last assertion is immediate from \cref{lem:vanishFut_gm}. 
\end{proof}

\begin{lemma}
    \label{lem:Jg_cont}
    For a fixed $\T \times \T'$ invariant, linearly bounded filtration $F$ on a $g$-weighted Ding semistable log Fano variety $(X, \Delta)$, the map $N'_\R \to \R_{\geq 0}$ given by $\xi \mapsto \mathbf{J}^g(F_{\xi})$ is continuous.
\end{lemma}
\begin{proof}
    By the proof of \cref{lem:ding_twist}, we know that $S^g(F_\xi) = S^g(F) + S^g(\xi)$. By \cref{lem:vanishFut_gm}, we conclude that the map $\xi \mapsto S^g(F_\xi)$ is constant. On the other hand, $\xi \mapsto \lambda_{\max}(F_\xi)$ is locally Lipschitz, and hence continuous, by \cite[Proposition 6.6]{XuBook}. Since $\mathbf{J}^g(F_\xi) = \lambda_{\max}(F_\xi) - S^g(F_{\xi})$, the result follows. 
\end{proof}

\begin{proposition}
\label{prop:redunifstab_chars}
    If $(X, \Delta)$ is $g$-weighted Ding semistable and $\eta \in (0,1]$, then the following are equivalent. 
    \begin{enumerate}
       \item \label{item:gwtdunifdingstabcase}  $(X, \Delta)$ is $g$-weighted reduced uniformly Ding stable of slope $\eta$;
       \item \label{item:specialtccase}  $(X, \Delta)$ is $g$-weighted reduced uniformly Ding stable of slope $\eta$, with respect to weakly special test configurations;
        \item \label{item:lc_place_case} $\bfD^g(F_v) \geq \eta \mathbf{J}_{\T'}^g(F_v)$ for all $\T \times \T'$-invariant valuations $v$ of $X$ which are lc places of $\Q$-complements;
        \item \label{item:unifstabviafiltcase} $\bfD^g(F) \geq \eta \mathbf{J}_{\T'}^g(F)$ for all $\T \times \T'$-invariant filtrations of $R(X, L)$.
    \end{enumerate}
\end{proposition}
\begin{proof}
   We can follow the proof of the analogous statement \cite[Lemma 4.12]{Blum_2023} verbatim to obtain the equivalence of \cref{item:gwtdunifdingstabcase}, \cref{item:specialtccase}, and \cref{item:lc_place_case}. It remains to show that these are equivalent to \cref{item:unifstabviafiltcase}. This can then be proven identically to \cite[Proposition 6.31]{XuBook}. An arbitrary filtration $F$ admits a minimal approximating sequence of filtrations $\{F_m\}$ so that each filtration $F_m$ comes from a $\T \times \T'$-equivariant test configuration, and the invariants of $F_m$ converge to the invariants of $F$. Thus, in checking the inequality $\mathbf{D}^g(F) \geq \eta \mathbf{J}_{\T'}^g(F)$, we are reduced to checking $\mathbf{D}^g(F_m) \geq \eta \mathbf{J}_{\T'}^g(F_m)$ for large $m$, which then follows from the hypotheses.

\end{proof}

\begin{theorem}
    Let $(X, \Delta)$ be a $g$-weighted Ding polystable log Fano pair with a $\T$-action, and let $\T' \subseteq \operatorname{Aut}^{\T}(X, \Delta)$ be a maximal torus. Then $(X, \Delta)$ is reduced uniformly $g$-weighted Ding stable with respect to $\T'$.
\end{theorem}
\begin{proof}
    This follows from the proof of \cite[Corollary 5.9]{Blum_2023}.
\end{proof}

\begin{remark}
     In the above two proofs, we rely on several statements in \cite{Blum_2023}. Note, however, that \cite{Blum_2023} only considers the special case that the weight function is a composition of a linear function $v_0: M_\R \to \R$ and a continuous function $\R \to \R_{> 0}$. The proofs above are unaffected by this restriction, and we can still follow them verbatim when indicated.
\end{remark}

\begin{remark}
 In particular, the proof of \cite[Corollary 5.9]{Blum_2023} requires the existence of a $\T \times \T'$-invariant dreamy quasimonomial minimizer $v$ of the $g$-weighted $\delta$-invariant $\delta^g(X, \Delta)=1$ (cf. \cite[Section 4.1]{Blum_2023}), not of the form $\operatorname{wt}_\xi$ for $\xi \in N'_\R$. This fact is obtained in our setting by following the proofs of \cite[Proposition 4.14 and Theorem 5.4]{Blum_2023} verbatim.
\end{remark}

\subsection{Uniform Weighted Stability in Families} We turn to the behavior of uniform weighted stability in families. Namely, we show that the slope $\eta$ in a family of reduced uniformly $g$-weighted Ding stable varieties can be chosen uniformly. This is a weighted analogue of \cite[Theorem 7.32]{XuBook}, and the proof follows the same strategy. 

Throughout this subsection, we fix a reduced $k$-scheme $S$ of finite type and a family $f: (X, \Delta) \to S$ of log Fano pairs with a $\T \times \T'$-action (see \cref{def:family_def}). We also fix the following notation.

\begin{notation}\label{notn:family_complements}
  \begin{enumerate}
    \item  We denote $L := -(K_{X/S} + \Delta)$;
     \item $N$ is a sufficiently divisible integer so that $N L$ is Cartier, $R^i f_* \O_X(NL) = 0$ for all $i > 0$, and, for geometric points $s \in S$, every lc place of a $\Q$-complement of $(X_s, \Delta_s)$ is an lc place of an $N$-complement of $(X_s, \Delta_s)$. (See \cite[Lemma 4.24]{XuBook} for this last condition.)
     \item  $\pi: G \to S$ is the $\T \times \T'$-invariant Grassmannian of subbundles of positive rank of $\mathcal{V} =  f_* \O_X(NL)$, and $\mathcal{U} \to \pi^* \mathcal{V}$ is the universal subbundle. 
     \item $f_G: (X_G, \Delta_G) \to G$ is the pullback family to $G$, and we compose with the counit $f^*f_* \to \mathrm{id}$ to define the universal linear system over $G$ on $X_G$ as $$W_{G} = \text{im}(f^*_G \mathcal{U} \lre \O_{X_G}(NL_{G})) \subset \O_{X_G}(NL_{G}).$$
     \item We denote by $\mathfrak{b}_{G}$ the universal base ideal, defined by $$\mathfrak{b}_{G} := \text{im}(f^*_G \mathcal{U} \otimes \O_{X_G}( -NL_{G})  \lre \O_{X_G}) \subset \O_{X_G}.$$
    \end{enumerate}
\end{notation}

\begin{lemma}\label{lem: res_stratification}
    In the setting above, there exists a finite, locally closed stratification $G = \sqcup_{j} G_j$, with $G_j$ affine and admitting finite surjective morphisms $ \tilde{G_j} \to G_j$ from smooth connected schemes $\tilde{G_j}$ so that the following hold for all $j$.  \begin{enumerate}
    \item \label{item:strat_resol} $f_j: (X_{\tilde{G_j}}, \Delta_{\tilde{G_j}} ; \mathfrak{b}_{\tilde{G_j}}) \to \tilde{G}_j$ admit fiberwise $\T \times \T'$-equivariant log resolutions $\mu_j: Y_j \to X_{\tilde{G_j}}$, in the sense of \cite[Definition 4.31]{XuBook}, such that $\mathfrak{b}_{\tilde{G}_j}\O_{Y_j} = \O_{Y_j}(-F_j)$ for effective, relatively snc divisors $F_j$ on $Y_j$;
    \item \label{item:strat_irred} The strata of $(Y_j, \operatorname{Ex}(\mu_j) + F_j + \mu_{j,*}^{-1}\Delta_{\tilde{G}_j})$ have integral geometric fibers over $\tilde{G}_j$;
    \item \label{item:strat_lct} $\operatorname{lct}(X_u, \Delta_u; \mathfrak{b}_u)$ is constant for $u \in \tilde{G_j}$. 
    \end{enumerate}
\end{lemma}

\begin{proof}
    \cref{item:strat_resol} and \cref{item:strat_irred} follow from the same argument as \cite[Definition--Lemma 2.8]{xu20}. Assertion \cref{item:strat_lct} follows from \cref{item:strat_resol} and \cref{item:strat_irred} by \cite[Lemma 1.40]{XuBook}.

\end{proof}
\begin{lemma} \label{lem: finitepoint_lcplace_reduction}
There exist finitely many closed points $s_1, \dots, s_l \in S$ so that the following holds. If $E_s$ is a $\T\times \T'$-invariant lc place of an $N$-complement of $(X_s, \Delta_s)$, then there exists a $\T \times \T'$-invariant lc place $E_j$ of an $N$-complement for some $(X_{s_j}, \Delta_{s_j})$ so that $$A_{(X_s, \Delta_s)}(E_s) = A_{(X_{s_j}, \Delta_{s_j})}(E_j)\;\;\;\;\text{ and }\;\;\;\;\dim_k F^\lambda_{E_s} H^0(X_s, mL_s)_\beta = \dim_k F^\lambda_{E_j} H^0(X_{s_j}, mL_{s_j})_\beta$$
for any $\beta \in M \times M'$, and $\lambda,m \in \N$ sufficiently divisible. 
\end{lemma}
\begin{proof}
Let $G = \sqcup_{j} G_j$ be a finite, locally closed stratification as in \cref{lem: res_stratification}, and choose closed points $u_j \in \tilde{G}_j(k)$ for each index $j$. We claim $s_j = \pi|_{\tilde{G_j}}(u_j)$ satisfy the conditions above.

Fix a geometric point $s \in S$ and a $\T \times \T'$-invariant lc place $E_s$ of an $N$-complement $D/N$ of $(X_s, \Delta_s)$, where $D = \Div(\sigma)$ for a section $\sigma \in H^0(X_s, NL_s)$. Then, we may consider the point $u \in G$ corresponding to $$W_u = \langle \T \times \T' \cdot \sigma \rangle \subseteq H^0(X_s, NL_s),$$ with base ideal $\mathfrak{b}_u$. Choose $j$ so that $u$ is in the image of $\tilde{G}_j$, and replace $u$ by a preimage in $\tilde{G}_j$.

Since $v_s := \ord_{E_s}$ is $\T \times \T'$-invariant, $\ord_{E_s}(\mathfrak{b}_u) = \ord_{E_s}(D) = NA_{X_s, \Delta_s}(E_s).$ Combining this equality with the inclusion $\O_{X_s}(-D) \subset \mathfrak{b}_u$ gives $$1/N = \lct(X_s, \Delta_s; D) \leq \lct(X_s, \Delta_s; \frb_u ) \leq 1/N,$$ and hence, that $E_s$ is an lc place of $(X_s, \Delta_s; \frb_u^{1/N}) = (X_u, \Delta_u; \frb_u^{1/N})$. By \cite[Lemma 1.40]{XuBook}, $v_s$ is monomial, and centered at a stratum $Z_u$ of $(Y_j, \operatorname{Ex}(\mu_j) + F_j + \mu_{j,*}^{-1}\Delta_{\tilde{G}_j})_u$. Using \cite[4.30]{XuBook}, we can choose an analogous stratum $Z_{u_j}$ of $(Y_j, \operatorname{Ex}(\mu_j) + F_j + \mu_{j,*}^{-1}\Delta_{\tilde{G}_j})_{u_j}$ and monomial valuation $v_j = \ord_{E_j}$, centered at $Z_{u_j}$ with the same weights. Since $\mu_j$ is $\T \times \T'$-equivariant, these strata are $\T \times \T'$-invariant, and hence so is $E_j$. Writing log discrepancies and orders of $\frb$ in terms of the weights and the coefficients of the boundary divisors containing $Z_u, Z_{u_j}$, it is clear that $$A_{(X_s, \Delta_s)}(E_s)= A_{(X_{s_j}, \Delta_{s_j})}(E_j)\;\;\;\text{ and }\;\;\;\ord_{E_s}(\frb_u) = \ord_{E_j}(\frb_{u_j}).$$ In particular, $A_{(X_{s_j}, \Delta_{s_j})}(E_j) = \frac{1}{N}\ord_{E_j}(\frb_{u_j})$, and $\lct(X_{u_j}, \Delta_{u_j}; \frb_{u_j}) = 1/N$ by \cref{item:strat_lct}, so $E_j$ is an lc place of $(X_{s_j}, \Delta_{s_j}; \frb_{u_j}^{1/N})$, and hence of the $N$-complement $D'/N$ for a general member $D' \in |W_{u_j}|$ by \cite[Lemma 1.41]{XuBook}. This gives the first assertion.

To prove the second assertion, we take a weighted blowup of the stratum in $Y_j$ to assume that, for every $u' \in \tilde{G}_j$, the transported valuation $v_{u'}$, constructed as above, is the divisorial valuation associated to the restriction $E_{u'}$ of a toroidal divisor $E$ to $(Y_j)_{u'}$; in particular, $v_u = v_s$ and $v_{u_j} = v_j$. In this case, it follows from \cite[Proof of Lemma 6.38]{XuBook} that there are surjections 
$$H^0(Y_j, m \mu_j^*L_{\tilde{G}_j} - \lambda E) \lre H^0((Y_j)_{u'}, m \mu_j^*L_{u'} - \lambda E_{u'}) = F^\lambda_{E_{u'}}H^0(X_{u'}, mL_{u'})$$
 for all $u' \in \tilde{G}_j$ and all sufficiently divisible $m$ and $\lambda$. These surjections are $\T \times \T'$-equivariant, so they give surjections on weight spaces for any $\beta$. Since $\tilde{G}_j$ is affine and connected, it then follows from cohomology and base change \cite[Theorem III.12.11]{Har77} that for $\lambda$ and $m$ sufficiently divisible, $\dim_k F^\lambda_{E_{u'}} H^0(X_{u'}, mL_{u'})_\beta$ is independent of $u' \in \tilde{G}_j$, for $\beta = (\alpha, \alpha') \in M \times M'$.
\end{proof}

\begin{proposition} \label{prop:uniform_slope}
 Let $f: (X, \Delta) \to S$ be as in \cref{notn:family_complements}, and let $g: \mathsf{P} \to \R_{> 0}$ be a positive weight function for the $\T$-action on the fibers $(X_s, \Delta_s)$. If the fibers $(X_s, \Delta_s)$ are $g$-weighted Ding semistable and reduced uniformly $g$-weighted Ding stable of slope $\eta_s$ for all geometric points $s \in S$, then there exists a single slope $\eta \in (0,1]$ so that $(X_s, \Delta_s)$ is reduced uniformly $g$-weighted Ding stable of slope $\eta$ for all geometric points $s \in S$.
\end{proposition}

\begin{proof}
Let $s_1, \dots, s_l$ be as in \cref{lem: finitepoint_lcplace_reduction}. Then, by hypothesis, there are real numbers $\eta_1, \dots, \eta_l \in (0,1]$ so that $(X_{s_j}, \Delta_{s_j})$ is reduced uniformly $g$-weighted Ding stable of slope $\eta_j$. We take $\eta = \min_j \eta_j$.

Now, let $s \in S$ be arbitrary. To show $(X_s, \Delta_s)$ is reduced uniformly $g$-weighted Ding stable of slope $\eta$, it suffices by \cref{prop:redunifstab_chars} to show that $\bfD^g(F_v) \geq \eta \mathbf{J}^g_{\T'}(F_v)$ for all $\T \times \T'$-invariant divisorial lc places $v$ of $\Q$-complements of $(X_s, \Delta_s).$ Fix one, $v_s$, and let $v_j = \ord_{E_j}$ be the $\T \times \T'$-invariant lc place of an $N$-complement of $(X_{s_j}, \Delta_{s_j})$ given by \cref{lem: finitepoint_lcplace_reduction}. Then, it follows from \cref{lem: finitepoint_lcplace_reduction}, as in \cite[Proof of Lemma 6.38]{XuBook}, that if $\xi \in N'_\R$, then $$S^g((F_{v_s})_{\xi}) = S^g((F_{v_j})_{\xi})\;\;\;\text{ and }\;\;\;\lambda_{\max}((F_{v_s})_{\xi}) = \lambda_{\max}((F_{v_j})_{\xi}).$$ Hence $\bfJ^g((F_{v_s})_\xi) = \bfJ^g((F_{v_j})_\xi)$ for all $\xi \in N'_\R$, and taking the infimum over $\xi$ gives $\bfJ^g_{\T'}(F_{v_s}) = \bfJ^g_{\T'}(F_{v_j})$. Moreover, for any lc place $v$ of a $\Q$-complement, $\mu(F_v) = A(v)$ by \cite[Exercise 4.18]{XuBook}, so $\mu(F_{v_s}) = A(v_s) = A(v_j) = \mu(F_{v_j})$, and therefore $\bfD^g(F_{v_s}) = \bfD^g(F_{v_j})$. Applying \cref{prop:redunifstab_chars} to $(X_{s_j}, \Delta_{s_j})$, we conclude $$\bfD^g(F_{v_s}) = \bfD^g(F_{v_j}) \geq \eta_j \bfJ^g_{\T'}(F_{v_j}) \geq \eta \bfJ^g_{\T'}(F_{v_j}) = \eta \bfJ^g_{\T'}(F_{v_s}).$$
\end{proof}

\subsection{lc Slopes and Uniform Stability} We now present an analogue of \cite[Theorem 3.50]{XuBook} (resp. \cite[Proposition 4.11]{XZ20a}) which relates certain uniform stability statements to the non-negativity of certain Ding invariants. Throughout, $(X, \Delta)$ is a log Fano pair with a $\T$-action, and $g$ is a weight function. We denote $L = -K_X - \Delta$ and fix a positive integer $r$ so that $rL$ is a line bundle. We also denote by $\gamma$ the ratio $$\gamma := \frac{\max_{x \in \mathsf{}P}g(x)}{\min_{x \in \mathsf{}P} g(x)},$$ which depends only on $g$. 

\begin{notation}
\label{notn:S_plus_minus}
    If $h$ is a weight function for the $\T$-action on $(X, \Delta)$ and $m$ is a positive integer, we define a decomposition $S^h_m(F)= S^h_{m, -}(F) + S^h_{m, +}(F)$ by $$S^h_{m, -}(F) = \int_{-\infty}^0 \lambda d\mu_m^h \;\;\;\; S^h_{m, +}(F) = \int_{0}^\infty \lambda d\mu_m^h$$ where $\mu^h_m := \mu^h_{m, F}$ is the $m$th $h$-weighted Duistermaat-Heckman measure associated to $F$ (\cref{def:DH_measure}). Since $\mu^h_{m} \to \mu_F^h$ weakly, we may take a limit to define $S_{\pm}^h(F) := \lim_{m \to \infty} S^h_{m, \pm}(F)$. When $h \equiv 1$, we write $S_{m, \pm} := S^h_{m, \pm}(F)$ (resp. $S_{\pm}(F) := S_{\pm}^h(F)$). 
\end{notation}

\begin{lemma}
    \label{lem:SboundfromSg}
    Let $F$ be a filtration of $R(X, L)$. If $S^g(F) = 0$ and $\lambda_{\max}(F) = 1$, then $$|S(F)| \leq 1 + \gamma.$$ 
\end{lemma}

\begin{proof}
  In the language of \cref{notn:S_plus_minus}, we know by hypothesis that $S^g_{+}(F) = - S_{-}^g(F)$, from which we conclude $$|S^g_{-}(F)| = |S^{g}_+(F)| = \int_0^{1} \lambda d\mu^g \leq \mu^g((0, 1]) \leq 1.$$    
Above, the first inequality comes from the monotonicity of the Lebesgue integral, and the other comes from the fact that $\mu^g(\R) = 1$. On the other hand, we can bound \begin{align*}
    |S^g_{m, -}(F)| &= \frac{1}{mN_m^g} \sum_{\lambda \leq 0, \alpha \in M} -\lambda g(\alpha/m) \dim \operatorname{Gr}^\lambda R_{m, \alpha}\\
    & \geq  \frac{1}{\gamma m N_m} \sum_{\lambda \leq 0} -\lambda \dim \operatorname{Gr}^\lambda R_{m} = \gamma^{-1} |S_{m, -}(F)|.
\end{align*}
 The result then follows from taking $m \to \infty$ and the triangle inequality, since $|S_{+}(F)| \leq \lambda_{\max} = 1$.
\end{proof}

\begin{lemma}
    \label{lem:one_minus_lemma}
    Let $F$ be a filtration of the section ring $R(X, L)$ with $\lambda_{\max}(F) > S(F)$. Then, $$\left( \frac{\Vol(V^{(-u)})}{\Vol(L)}\right)^{1/n} \geq 1 - \sqrt{\frac{\mathbf{J}(F)}{n(u + S(F))}} $$ for every real number $u > -S(F)$.
\end{lemma}
\begin{proof}
Denote $\lambda_{\max} := \lambda_{\max}(F)$ and $S := S(F)$. Let $F'$ be the shift of $F$ by $-S$, and denote by $V_\bullet^{(\lambda)} = \{{F}^{\lambda m} R_m\}$ and $W_\bullet^{(\lambda)} = \{{F'}^{\lambda m} R_m\}$ the $\R$-indexed family of linear series associated to these filtrations, where $\lambda$ is the real parameter, so that $W_\bullet^{(\lambda)} = V_\bullet^{(\lambda + S)}$ and $S(F') = 0$.  It follows from \cite[Lemma 3.49]{XuBook} that $$\left( \frac{\Vol(W_\bullet^{(-t\lambda_{\max}(F'))})}{\Vol(L)} \right)^{1/n} \geq 1 - \frac{1}{\sqrt{nt}}$$ for all $t > 0$. Since $\lambda_{\max}(F') = \lambda_{\max} - S = \mathbf{J} := \mathbf{J}(F)$ we see that $$\left( \frac{\Vol(V^{(S - t\mathbf{J})}_\bullet)}{\Vol(L)} \right)^{1/n} \geq 1 - \frac{1}{\sqrt{nt}}$$ for all $t > 0$ as well. Now, if we denote $u = -S + \mathbf{J}t$, we may write $$\left( \frac{\Vol(V_\bullet^{(-u)})}{\Vol(L)} \right)^{1/n} \geq 1 - \sqrt{\frac{\mathbf{J}}{n(u + S)}}$$ for real numbers $u > - S$. This then implies the result in question.
\end{proof}

\begin{definition} \label{def:alpha_def}
    Given a divisor $E$ on a projective birational model $\mu: Y \to X$ of $X$, we denote by $T(E)$ the pseudoeffective threshold of $E$ with respect to $\mu^*L$. The \textit{alpha invariant} of $(X, \Delta)$ is given by $$\alpha(X, \Delta) := \inf_E \frac{A_{X, \Delta}(E)}{T(E)}$$ where the infimum runs over all prime divisors $E$ over $X$.
\end{definition}

\begin{theorem}
    \label{thm:delta_from_consts}
Fix real constants $\alpha > 0$, $\gamma \geq 1$, and $\eta \in (0,1]$, and assume that $(X, \Delta)$ is a log Fano pair of dimension $n$ with a $\T$-action so that $\alpha(X, \Delta) \geq \alpha$ and $$\frac{\max_{x \in \mathsf{}P} g(x)}{\min_{x \in \mathsf{}P} g(x)} = \gamma.$$ Then, there exists a real number $\delta = \delta(\alpha, n, \eta, \gamma) > 1$ depending only on $\alpha, n, \eta$, and $\gamma$, so that for any $\T$-invariant filtration $F$ of the section ring of $(X, \Delta)$ with $\mathbf{D}^g(F) \geq \eta \mathbf{J}^g(F)$, we have $$\mathbf{D}^g(F, \delta) \geq 0.$$
\end{theorem}
\begin{proof}
    We will start by describing $\delta(\alpha, n, \eta, \gamma)$ explicitly and then show that it satisfies the condition of the theorem. To simplify, we introduce the following constants depending on $n$ and $\gamma$. 

    \begin{align*}
        C &= \sqrt{2 + 2\gamma} \\ t_{\min} &= \max \left\{ \left(1 + \gamma\right)\left(2 + 2\gamma^{-1}\right), nC^2 \right\} \\   \alpha_{\max} &=  2\left( \frac{nC^2 }{t_{\min}}\right)^{1/(2n)}\end{align*} 

    \noindent We then define $\alpha' = \min(\alpha, \alpha_{\max})$ to ensure that $\alpha' \leq \alpha_{\max}.$ Given $\eta$ as above, write $$t_0 = nC^2(2/\alpha')^{2n},\;\;\delta = 1 + \frac{\eta}{2t_0 + \eta}.$$ Notice that $t_0 \geq t_{\min}$, since $\alpha' \leq \alpha_{\max}$. If $F$ is a $\T$-invariant filtration with $\mathbf{D}^g(F) \geq \eta \mathbf{J}^g(F)$, we will show that $\mathbf{D}^g(F, \delta) \geq 0.$ If $\mathbf{J}^g(F) = 0$, this assertion is obvious, so we may assume $\mathbf{J}^g(F) \neq 0 $. In this case, by \cref{lem:ding_mult}, we can shift and scale $F$, without changing the sign of $\mathbf{D}^g(F, \delta)$, to assume that $\lambda_{\max}(F) = 1$ and $S^g(F) = 0$. For a real number $\lambda$, denote by $I_{\bullet}^{(\lambda)}$ the base ideal sequence of the linear series $V_{\bullet}^{(\lambda)}$ associated to $F$. By the proof of \cite[Theorem 3.50]{XuBook}, to show  $\mathbf{D}^g(F, \delta) = \mu(F, \delta) \geq 0$, it will be sufficient to prove that $$\operatorname{lct}(X, \Delta; I_{\bullet}^{(-t_0)}) \geq 2.$$

    \noindent Towards this end, it suffices to prove that for $t \geq t_{\min}$, we have $$\operatorname{lct}(X, \Delta ; I_{\bullet}^{(-t)}) \geq \alpha'  \left( \frac{t}{nC^2}\right)^{1/(2n)}.$$
    Given $t \geq t_{\min}$ and a divisor $E$ over $X$, we define $$\lambda_t(E) := \frac{A_{X, \Delta}(E)}{\alpha(X, \Delta)} \left(C \sqrt{ \frac{n}{t}} \right)^{1/n}.$$ 
    We claim that for all divisors $E$ over $X$ and $t \geq t_{\min}$, we have $\operatorname{ord}_E(I_{\bullet}^{(-t)}) < \lambda_t(E).$ If this claim holds, then we can estimate as below to prove the theorem. $$\operatorname{lct}(X, \Delta ; I_{\bullet}^{(-t)}) = \inf_E \frac{A_{X, \Delta}(E)}{\operatorname{ord}_E(I_{\bullet}^{(-t)})} \geq  \inf_E \frac{A_{X, \Delta}(E)}{\lambda_t(E)} = \alpha(X, \Delta)  \left( \frac{t}{nC^2}\right)^{1/(2n)} \geq \alpha'  \left( \frac{t}{nC^2}\right)^{1/(2n)}$$ To prove the claim by contradiction, suppose that for some $t \geq t_{\min}$ and $E$ over $X$, $\operatorname{ord}_E(I_{\bullet}^{(-t)}) \geq \lambda_t(E)$. Let $\mu: Y \to X$ be a projective birational morphism so that $E$ is a prime divisor on $Y$. It would then follow that \begin{align}\label{eq:comp_ineq} \frac{\Vol(V^{(-t)})}{\Vol(L)} \leq \frac{\Vol(\mu^*L - \lambda_t(E) E)}{\Vol(L)}. \end{align} Now, \cite[Exercise 1.6]{XuBook} says that for any $\lambda \in [0, T(E)]$ we have $$ \frac{\Vol(\mu^*L - \lambda E)}{\Vol(L)} \leq 1 - \left( \frac{\lambda}{T(E)} \right)^n.$$ Taking $\lambda = \lambda_t(E)$, we can combine the above with \cref{eq:comp_ineq} to write $$\frac{\Vol(V^{(-t)})}{\Vol(L)} \leq 1 - C \sqrt{\frac{n}{t}} \left( \frac{A_{X, \Delta}(E)}{T(E)\alpha(X, \Delta)}\right)^n \leq 1 - C \sqrt{\frac{n}{t}}$$ where this second inequality comes from \cref{def:alpha_def}. This contradicts the following lemma.

\end{proof}

\begin{lemma}
    If $F$ is a $\T$-invariant filtration of the section ring of $(X, \Delta)$ with $\lambda_{\max}(F) = 1$ and $S^g(F) = 0$, then $$\frac{\vol(V_{\bullet}^{(-t)})}{\vol(L)}  > 1 - C\sqrt{\frac{n}{t}}$$ for all $t \geq t_{\min}$, where $V_{\bullet}^
\lambda = \{F^{\lambda m} R_m\}_{m \in r\N}$ is the graded linear series associated to the filtration $F$ and $\lambda \in \R$. 
\end{lemma}
\begin{proof}
    Write $S := S(F)$. By \cref{lem:one_minus_lemma}, we have for $t \geq t_{\min} \geq 1$ that,
    $$\left( \frac{\Vol(V^{(-t)})}{\Vol(L)}\right)^{1/n} \geq 1 - \sqrt{\frac{1 - S}{n(t + S)}}.$$
    We claim that \begin{align}\label{eq:main_ineq} 1 - \sqrt{\frac{1 - S}{n(t + S)}} > 1 - C\sqrt{\frac{1}{nt}}\end{align} for all $t \geq t_{\min}$. Given that \cref{eq:main_ineq} holds, we could raise the composite inequality to the $n$th power to write $$ \frac{\Vol(V^{(-t )})}{\Vol(-K_X - \Delta)} >  \left( 1 - C\sqrt{\frac{1}{nt}} \right)^n \geq 1 - C\sqrt{\frac{n}{t}}$$ for $t \geq t_{\min}$. This last inequality above is due to Bernoulli's inequality, which applies since $t_{\min} \geq nC^2$, so for $t \geq t_{\min}$, $$0 < C \sqrt{\frac{n}{t}} \leq C \sqrt{\frac{n}{nC^2}} = 1.$$
    As such, we are reduced to proving \cref{eq:main_ineq} holds for $t \geq t_{\min}$. We can rearrange \cref{eq:main_ineq} to write it equivalently as $$t(C^2 - 1 + S) > -SC^2.$$ But now, by \cref{lem:SboundfromSg} \begin{align}\label{eq:denom_ineq} C^2 - 1 + S = 2\gamma + 1 + S \geq \gamma \geq 1 \end{align} which is in particular positive. Hence, proving \cref{eq:main_ineq} for all $t \geq t_{\min}$ is equivalent to showing $$\frac{-SC^2}{C^2 - 1 + S} < t_{\min}.$$ To this end, we use \cref{lem:norm_equiv} and \cref{eq:denom_ineq} to see that $$\frac{-SC^2}{C^2 - 1 + S} \leq \frac{(\gamma - 1)C^2}{\gamma} < C^2 \leq t_{\min},$$ as required.
\end{proof}

\begin{remark}
    The function $\lambda \mapsto \Volg(V^{(\lambda)})^{1/n}$ is not necessarily concave when $g$ is not constant, so we cannot prove weighted analogues of \cite[Lemma 3.49]{XuBook} and \cite[Exercise 1.6]{XuBook}, which would substantially simplify the proof of \cref{thm:delta_from_consts}. 
\end{remark}

\section{The CM Line Bundle for Monomial Weight}
\label{sec:monomial_construction_section}

In this section, we consider the case that the weight function $g$ is the restriction of a monomial function on the weight space of $\T$. In this setting, if $(X, L)$ is a polarized variety with a $\T$-action, we associate to $g$ a torus quotient in an algebraic construction analogous to the one considered in \cite{han2020yautiandonaldsonconjecturegeneralizedkahlerricci}. With this construction, we define the $g$-weighted CM line bundle for families of log Fano pairs with a $\T$-action using an appropriate Knudsen-Mumford expansion. 

\subsection{Quotient Construction} 

\begin{notation}\label{notn:absolute_setting} Let $f: X \to B$ be a flat projective morphism admitting a fiberwise $\T$-action, with $L$ an $f$-ample and $\T$-linearized line bundle. Fix a basis $z_1, \dots, z_d$ of $N := N(\T)$ and assume $g: M_\R \to \R$ is given by $g(z) = z^{\bfk} := \prod_{j = 1}^d z_j^{k_j}$, where $\bfk = (k_1, \dots, k_d)$ is a $d$-tuple of nonnegative integers. We also denote by $$\A^{\bfk + 1} \setminus \{0\} := \prod_{j = 1}^d (\A^{k_j + 1} \setminus \{0\})\;\;\;\;\P^{\bfk} := \P^{k_1} \times \cdots \times \P^{k_d}$$ so that $\T$ acts diagonally on $(X, L) \times (\A^{\bfk + 1} \setminus \{0\})$ via $$t\cdot(p; x_0^{(1)}, \dots, x^{(1)}_{k_1} ; \cdots ; x_0^{(d)}, \dots, x_{k_d}^{(d)}) = (t\cdot p; t_1x_0^{(1)}, \dots, t_1x^{(1)}_{k_1} ; \cdots ; t_dx_0^{(d)}, \dots, t_d x_{k_d}^{(d)})$$ for $t = (t_1, \cdots, t_d) \in \T$.  Note that there is a natural pullback linearization on $\operatorname{pr}_1^*(L)$ as the projection map $X \times \A^{\bfk + 1} \setminus \{0\} \to X$ is $\T$-equivariant.
\end{notation}

\begin{definition}
    \label{def:rel_quotient_def}
    In the setting of \cref{notn:absolute_setting}, we define $(X^{[\bfk]}, L^{[\bfk]})$ and the map $f^{[\bfk]}: X^{[\bfk]} \to B \times \P^{\bfk}$ to be \[\Proj_{B \times \P^{\bfk}} \bigoplus_{m \geq 0} \bigoplus_{\alpha \in M} (f_*L^m)_{\alpha} \boxtimes \O_{\P^{\bfk}}(\alpha) \lre B \times \P^{\bfk}\] where $L^{[\bfk]}$ is the relatively ample $\Q$-line bundle $\O(1)$ of this Proj. 
\end{definition}

\begin{proposition}
    \label{prop:rel_quotient_welldef}
    The scheme $f^{[\bfk]}: (X^{[\bfk]}, L^{[\bfk]}) \to B \times \P^{\bfk}$ appearing in \cref{def:rel_quotient_def} is well defined: the sheaf of rings $\bigoplus_{m \geq 0} \bigoplus_{\alpha \in M} (f_*L^m)_{\alpha} \boxtimes \O_{\P^{\bfk}}(\alpha)$ is finitely generated as an $\O_{B \times \P^{\bfk}}$-algebra.
\end{proposition}

\begin{proof}
    For an index $\mathbf{i} = (i_1, \cdots, i_d)$ where $0 \leq i_j \leq k_j$ denote by $$D(\mathbf{i}) = D(x^{(1)}_{i_1}) \times \cdots \times D(x^{(d)}_{i_d}) \subset \A^{\bfk + 1} \setminus \{0\}$$ the typical $\T$-invariant affine cover of $\A^{\bfk + 1} \setminus \{0\}$, which descends to the typical affine cover $\{D_+(\mathbf{i})\}$ of $\P^{\bfk}$. We can cover $B \times \P^{\bfk}$ by various $B \times D_+(\mathbf{i})$. Over this open subset, the above sheaf of rings restricts to $$\bigoplus_{m \geq 0} \bigoplus_{\alpha \in M} (f_*L^m)_{\alpha} \boxtimes \O_{D_+(\mathbf{i})} = R_B(X, L) \boxtimes \O_{D_+(\mathbf{i})}$$ where $R_B(X, L) = \bigoplus_{m \geq 0} f_*L^m$ is the relative section ring of $L$ on $B$.  Now, $R_B(X, L)$ is a finitely generated $\O_B$-algebra since $L$ is relatively ample over $B$, so its base change  $R_B(X, L) \boxtimes \O_{D_+(\mathbf{i})}$ is therefore a finitely generated $\O_{B \times D_+(\mathbf{i})}$-algebra. 
\end{proof}

\begin{example}
\label{ex:trivial_quotient} If the action of $\T$ on $(X, L) \to B$ is trivial, then $$X^{[\bfk]} = \Proj_{\P_B^{\bfk}} R_B(X,L) \otimes \O_{\P_B^{\bfk}} = X \times_B \P_B^{\bfk}$$ and $L^{[\bfk]} = p^*L$ where $p: X^{[\bfk]} \to X$ is the projection.
\end{example}

\subsubsection{Interpretation as Quotient} Here we show that one can alternatively construct $(X^{[\bfk]}, L^{[\bfk]})$ and the associated morphism $f^{[\bfk]}: X^{[\bfk]} \to \P^{\bfk}$ as quotients  $$(X^{[\bfk]}, L^{[\bfk]}) = (X \times (\A^{\bfk + 1} \setminus \{0\}), \operatorname{pr}_1^*(L))/\T$$ analogous to those considered in \cite[Section 5.3]{han2020yautiandonaldsonconjecturegeneralizedkahlerricci} when $B = \Spec k$ is a point. That way, we can justifiably view \cref{def:rel_quotient_def} as a generalization of this construction. 

    In what follows, it will be useful to describe the twisting sheaves $\O_{\P^{\bfk}}(\alpha)$ of $\P^{\bfk}$ explicitly as elements of the group of $\T$-linearized line bundles, $\Pic^{\T}(\A^{\bfk+1} \setminus \{0\})$. Recall that the $\T$-action on $\A^{\bfk + 1} \setminus \{0\}$ induces a natural $\T$-linearization of $\O_{\A^{\bfk + 1} \setminus \{0\}}$ which explicitly acts on rational functions via $t.x_j^{(i)} = t_i^{-1} x_j^{(i)}$. If $V_\alpha$ is a one-dimensional representation of $\T$, determined by a weight vector $\alpha \in M \cong \Z^d$, then we may view $V_\alpha \otimes  \O_{\A^{\bfk + 1} \setminus \{0\}}$ as a $\T$-linearized line bundle by letting $\T$ act on $V_\alpha$ via $t.v = \alpha(t)v$, where $v \in V_\alpha$ is nonzero. (cf. \cite[Example 5.18(2)]{githoskins}.)

    \begin{lemma}     \label{lem:sheaf_descent} The  $\T$-linearized line bundle $V_\alpha \otimes  \O_{\A^{\bfk + 1} \setminus \{0\}}$ described above descends to $\O_{\P^{\bfk}}(\alpha)$ along the quotient map $\A^{\bfk + 1} \setminus \{0\} \to \P^{\bfk}$.  \end{lemma}

    \begin{proof} We will prove the claim by explicit computation. Consider the usual open cover $\A^{\bfk + 1} \setminus \{0\} = \bigcup_{\mathbf{i}} D(\mathbf{i})$ as above, so that $$D(\mathbf{i}) = \Spec \bigl((S_1)_{x_{i_1}^{(1)}} \otimes \cdots \otimes (S_d)_{x_{i_d}^{(d)}}\bigr)$$ where $S_j = k[x^{(j)}_{0}, \dots, x^{(j)}_{k_j}]$. We now note that $\T$ acts on $D(\mathbf{i})$, inducing the canonical linearization of $\O_{D(\mathbf{i})}$ given by $t.x_j^{(i)} = t_i^{-1} x_j^{(i)}$. As such, $\O_{D(\mathbf{i})}(D(\mathbf{i}))$ admits a weight decomposition \begin{align*} \O_{D(\mathbf{i})}(D(\mathbf{i})) &= \bigoplus_{\gamma \in M(\T)} \O_{D(\mathbf{i})}(D(\mathbf{i}))_\gamma\\ &= \bigoplus_{\gamma \in M(\T)} (S_1)^{-\gamma_1}_{x^{(1)}_{i_1}} \otimes \cdots \otimes (S_d)^{-\gamma_d}_{x^{(d)}_{i_d}} \end{align*}
   from which we see that the torus invariant functions satisfy \[(V_\alpha \otimes (S_1)_{x^{(1)}_{i_1}} \otimes \cdots \otimes (S_d)_{x_{i_d}^{(d)}})^\T = V_\alpha \otimes (S_1)^{\alpha_1}_{x^{(1)}_{i_1}} \otimes \cdots \otimes (S_d)^{\alpha_d}_{x^{(d)}_{i_d}}.\] This is then an invertible $\O_{D(\mathbf{i})}^\T(D(\mathbf{i})) = (S_1)^{0}_{x^{(1)}_{i_1}} \otimes \cdots \otimes (S_d)^{0}_{x^{(d)}_{i_d}}$-module, freely generated by $$v \otimes (x^{(1)}_{i_1})^{\alpha_1} \otimes \cdots \otimes (x^{(d)}_{i_d})^{\alpha_d}$$ where $v$ is a nonzero element of $V_{\alpha}$. But then, on $D(\mathbf{i}) \cap D(\mathbf{j})$ these generators differ by $1 \otimes (x^{(1)}_{i_1})^{\alpha_1}/(x^{(1)}_{j_1})^{\alpha_1} \otimes \cdots \otimes  (x^{(d)}_{i_d})^{\alpha_d}/(x^{(d)}_{j_d})^{\alpha_d}$ with the appropriate parity, so that these invariant subspaces indeed descend to $\mathcal{O}_{\P^{\bfk}}(\alpha)$, as required. 
    \end{proof}

\begin{proposition}
    \label{prop:quotient_example}
    If $\T$ acts on a polarized pair $(X, L) \to B = \Spec k$, then there is a geometric quotient $$(X \times (\A^{\bfk + 1} \setminus \{0\}), \operatorname{pr}_1^*(L))/\T$$ along with an induced morphism to $\P^{\bfk}$. This morphism agrees, up to isomorphism of $(X^{[\bfk]}, L^{[\bfk]})$, with the morphism given in \cref{def:rel_quotient_def}.

\end{proposition}
\begin{proof}
    We may write $$(X, L) \times \A^{\bfk + 1} \setminus \{0\} = \Proj_{\A^{\bfk + 1}\setminus \{0\}} \bigoplus_{m \geq 0} R_m \otimes \O_{\A^{\bfk + 1} \setminus \{0\}}$$
    and notice that the linearized action is free, so to take the quotient, we will take the $\T$-fixed part of the above graded ring over the usual affine cover $\{D(\mathbf{i})\}$ of $\A^{\bfk + 1} \setminus \{0\}$ and glue. Over the affine open subset $D(\mathbf{i})$ we may take the quotient by considering the homogeneous ring of invariants $$(X \times D(\mathbf{i}))/\T = \Proj (R(X, L) \otimes \O_{D(\mathbf{i})}(D(\mathbf{i}))^\T) = \Proj \bigoplus_{m \geq 0} \bigoplus_{\alpha \in M} R_{m, \alpha} \otimes \O_{D(\mathbf{i})}(D(\mathbf{i}))_{-\alpha}.$$ Here $\O_{D(\mathbf{i})}(D(\mathbf{i}))_{-\alpha}$ denotes the $\T$-invariant subring of the coordinate ring $\O_{D(\mathbf{i})}(D(\mathbf{i}))$ with respect to the linearization $V_{\alpha} \otimes \O_{\A^{\bfk + 1} \setminus \{0\}}$ considered in \cref{lem:sheaf_descent}. By the computation of the same example, these local quotients then glue together to the desired global one \[ X^{[\bfk]} = \Proj_{\P^{\bfk}} \bigoplus_{m \geq 0} \bigoplus_{\alpha \in M} R_{m,\alpha} \otimes \O_{\P^{\bfk}}(\alpha) \] where $L^{[\bfk]}$ is the relatively ample $\Q$-line bundle $\O(1)$ of this Proj.
\end{proof}

\begin{example}
    \label{ex:product_tc_quotient}
    If $(X, L)$ is a polarized variety with a $\G_m$-action, one can form an associated product test configuration $(\calX, \calL) = (X \times \A^1, \operatorname{pr}_1^*(L))$ by letting $\G_m$ act diagonally on the product. Gluing this to the trivial test configuration along the canonical $\G_m$-equivariant isomorphism $$(\calX, \calL) \setminus (\calX_0, \calL_0) \cong (X \times \A^1, \operatorname{pr}_1^*(L)) \setminus  (X \times \{0\}, \operatorname{pr}_1^*(L))$$ gives a natural compactification of this test configuration $\overline{\calX} \to \P^1.$ This compactification of a product test configuration can alternatively be written as $$(X \times (\A^2 \setminus \{0\}), \operatorname{pr}_1^*(L))/\G_m$$ by \cite[Example 2.8]{boucksom2016uniformkstabilityduistermaatheckmanmeasures}. As such, the variety $(X^{[1]}, L^{[1]})$ considered in \cref{prop:quotient_example} and \cref{def:rel_quotient_def} when $\T = \G_m$, $g(z) = z$, and $B = \Spec k$ is exactly the compactified product test configuration. 
\end{example}

\subsubsection{Pushforwards of $L^{[\bfk]}$}
    \noindent Let $\overline{f}: X^{[\bfk]} \to B$ denote the composition below. 
$$X^{[\bfk]} \stackrel{f^{[\bfk]}}\lre B \times \P^{\bfk} \stackrel{\textrm{pr}_1}\lre B$$
    Note that $L^{[\bfk]}$ is not necessarily $\overline{f}$-ample. As such, when taking a Knudsen-Mumford expansion below, we must consider the \textit{complexes} $R\overline{f}_*(L^{[\bfk]})^m$. Recall that if $\cF \in D^b(\operatorname{Coh}(X))$ is a perfect complex on a projective variety we can define its \textit{determinant} $\det(\cF)$ as in \cite{Knudsen_Mumford_1976}. In particular, for a bounded complex $\cE$ of locally free sheaves we define (in additive notation) $$\det(\cE) = \sum_i (-1)^i\det(\cE^i) \in \Pic(X).$$ We define the \textit{degree} of a perfect complex on a smooth curve to be $\deg(\cF) := \deg(\det(\cF))$.

\begin{lemma}
    \label{lem:mon_dushforward}
    If $f: (X, L) \to B$ is a family of polarized varieties with a fiberwise $\T$-action, then $$R\overline{f}_*((L^{[\bfk]})^m) \cong \bigoplus_{\alpha \in M(\T)} R\Gamma(\P^{\bfk}, \O(\alpha)) \otimes (f_*L^m)_{\alpha}$$ for $m$ sufficiently large and divisible.
    In particular, $$\det(R\overline{f}_*(L^{[\bfk]})^m) =\sum_{\alpha \in M(\T)} \chi(\P^{\bfk}, \O(\alpha)) \det((f_*L^m)_{\alpha}),$$ written additively in $\operatorname{Pic}(B)$.
\end{lemma}
\begin{proof}
    By \cref{def:rel_quotient_def}, since $L^{[\bfk]}$ is relatively ample over $B \times \P^\bfk$, we have for large and divisible $m$ that $$f^{[\bfk]}_* ((L^{[\bfk]})^m) \cong \bigoplus_{\alpha \in M(\T)} (f_* L^m)_{\alpha} \boxtimes \O_{\P^{\bfk}}(\alpha)$$ and $R^if^{[\bfk]}_*((L^{[\bfk]})^m) = 0$ for $i > 0$. We may then take $R(\operatorname{pr}_1)_*$ of both sides to conclude.
\end{proof}

\begin{remark}
    We note that the above results can be used in conjunction with the Leray spectral sequence to give intersection formulas for various important quantities, similar to \cite[Theorem 2.4]{li2022weightedkstabilitymathbbqfano}. See also the $g$-weighted non-Archimedean functionals defined in \cite[Section 5.3]{han2020yautiandonaldsonconjecturegeneralizedkahlerricci} for similar quantities defined using similar intersection numbers. For example, given a polarized $\T$-variety $(X, L)$ of dimension $n$, and if $g = z^{\bfk}$ is a monomial on the weight space, we may write $$(L^{[\bfk]})^{n + |\bfk|} = \frac{(|\bfk| + n)!}{\bfk!} \int_{\mathsf{}P(\T)} g(z) d\mu_{\T}(z)$$ where $|\bfk| = k_1 + \cdots + k_d$ and $\bfk! = k_1! \cdots k_d!$. Analogously, if $(\calX, \calL) \to \A^1$ is a $\T$-equivariant test configuration of $(X, L)$, denote by $(\overline{\calX}, \overline{\calL}) \to \P^1$ its natural compactification. If $g$ is positive on $P$, then $$(\bar{\calL}^{[\bfk]})^{n + |\bfk| + 1} = \frac{ V (n + |\bfk| + 1)! }{n! \bfk !} S^g(F),$$ where $V = \Volg(L)$ and $F = F_{\calX, \calL}$. This can be seen as an algebraic analogue of the intersection formula for $\E_g(\calX, \calL)$ appearing in \cite[(5.11)]{han2020yautiandonaldsonconjecturegeneralizedkahlerricci}. Since we will not use these formulas, we leave the details of the above to the reader.
\end{remark}

\subsection{The CM Line Bundle for Monomial Weight} Given a family $f: X \to S$ of $n$-dimensional normal varieties with a fiberwise $\T$-action, \cref{def:rel_quotient_def} gives the relative quotient construction $f^{[\bfk]}: X^{[\bfk]} \to S \times \P^{\bfk}$. As above, let $\bar{f}: X^{[\bfk]} \to S$ be the composite map. Recall that if $L$ is a line bundle on $X^{[\bfk]}$, then \cite{Knudsen_Mumford_1976} implies that there is a canonically defined and functorial \textit{Knudsen-Mumford expansion}, written additively as $$\operatorname{det} R\bar{f}_* ((L^{[\bfk]})^m) \cong \sum_{i = 0}^{n + |\bfk| + 1} \lambda_i(L^{[\bfk]}) {m \choose i} .$$

    \begin{definition}
        \label{def:cm_monomial_family}
   Let $g = z^{\bfk}: P(\T) \to \R$ be a monomial as in \cref{notn:absolute_setting}. If $f: (X, \Delta) \to S$ is a $\T$-equivariant family of log Fano pairs (cf. \cref{def:family_def}), and $r$ is chosen so that $L = \omega^{[-r]}_{X/S}(-r\Delta)$ is a line bundle, we define the \textit{$g$-weighted CM Line Bundle} to be $$\lambda^g_{f} := -\frac{\bfk! (n + 1)!}{ (n + |\bfk| + 1)!r^{n + |\bfk| + 1}} \lambda_{n + |\bfk| + 1}(L^{[\bfk]})$$ where $\lambda_{n + |\bfk| + 1}(L^{[\bfk]})$ is the top coefficient of the Knudsen-Mumford expansion of $\det R\bar{f}_*((L^{[\bfk]})^m)$.
    \end{definition}

    \noindent Note that $\lambda^g_f$ is defined independently of the $r$ chosen in the definition. As such, it depends only on the family. 

    \begin{proposition}
    \label{prop:mon_CMbasechange}
    If $g$ is a monomial and $f: (X, \Delta) \to S$ is a $\T$-equivariant family of log Fano pairs, the $g$-weighted CM line bundle $\lambda_f^g$ is functorial. That is, given a morphism $\mu: S' \to S$ and a cartesian diagram,

    $$\begin{tikzcd}
        (X', \Delta') = (X, \Delta) \times_S S' \arrow[d, "\mu'"] \arrow[r, "f'"] & S' \arrow[d, "\mu"] \\
        (X, \Delta) \arrow[r, "f"]                                     & S                  
        \end{tikzcd}$$

    then $f'$ is also a $\T$-equivariant family of log Fano pairs, and there is a canonical isomorphism $\mu^* \lambda_f^g \cong \lambda_{f'}^g$.
    \end{proposition}

    \begin{proof}
    The first assertion follows from the definition of the pullback of a family of pairs \cite[Definition 4.6]{Kollár_2023}. In the above situation, if $r$ is chosen so that $L = \omega^{[-r]}_{X/S}(-r\Delta)$ and $L' = \omega^{[-r]}_{X'/S'}(-r\Delta')$ are line bundles, then, as in the proof of \cite[Proposition 9.30]{XuBook}, there are canonical isomorphisms $L' \cong (\mu')^* L$ so that flat base change gives $$f'_* ((L')^m) \cong f'_* (\mu')^* (L^m) \cong \mu^* f_* (L^m)$$ for $m$ sufficiently large. This implies that upon taking a weight decomposition of the above we can calculate using \cref{lem:mon_dushforward} that \begin{align*}
     \det R \overline{f'}_* (({L'}^{[\bfk]})^m) &= \sum_{\alpha \in M} \chi(\P^{\bfk}, \O(\alpha)) \det((f'_*(L')^m)_{\alpha})\\
     &= \sum_{\alpha \in M} \chi(\P^{\bfk}, \O(\alpha)) \mu^*\det((f_*(L^m))_{\alpha})\\
     &= \mu^* \det R \overline{f}_* (L^{[\bfk]})^m.
    \end{align*} Thus, by the uniqueness and functoriality of the Knudsen-Mumford expansion, there is a canonical isomorphism $\mu^*\lambda_{n + |\bfk| + 1}(L^{[\bfk]}) \cong \lambda_{n + |\bfk| + 1}({L'}^{[\bfk]})$.
\end{proof}

    \begin{corollary}
        \label{cor:cm_stack_def_monomial}
        Let $z^{\bfk}$ be a monomial function on the weight space $M_\R$, and $g$ an arbitrary weight function on a fixed moment polytope $\mathsf{}P(\T)$. Then $\lambda^{z^{\bfk}}$, defined on families in \cref{def:cm_monomial_family}, defines a $\Q$-line bundle on the moduli stack $\gKstack$.
    \end{corollary}
    \begin{proof}
        For any scheme $B$ and family of log Fano varieties $(X, \Delta) \to B$, \cref{def:cm_monomial_family} gives a $\Q$-line bundle $\lambda^{z^{\bfk}}_B$ on $B$. By \cref{prop:mon_CMbasechange} this $\Q$-line bundle is compatible with base change, so it defines a $\Q$-line bundle on the moduli stack $\gKstack$.
    \end{proof}

    \begin{proposition}
        \label{prop:monomial_CM_degree}
            Let $g$ be a monomial on $M(\T)_\R$ and $f: (X, \Delta)\to C$ be a $\T$-equivariant family of log Fano pairs over a smooth projective curve $C$, and denote $L := -(K_{X/C} + \Delta)$. Then,
\[
\deg(\lambda^g_f) = -\lim_{m \to \infty} \frac{(n + 1)!}{m^{n + 1}} \sum_{\alpha \in M} g(\alpha/m) \deg((f_*L^m)_\alpha),
\]
where $m \in r\N$, for $r$ sufficiently divisible. In particular, if $g$ is positive on the moment polytope $P(\T)$ and $f$ has $g$-weighted volume $V$, then $$\deg(\lambda^g_f) = -(n + 1) V S^g(F_{\text{HN}}).$$
    \end{proposition}
    \begin{proof}
       Consider the $\Q$-line bundle $L = \frac{1}{r}\omega_{X/C}^{[-r]}(-r\Delta)$, where $r$ is chosen divisible so that $\omega_{X/C}^{[-r]}(-r\Delta)$ is an invertible sheaf. For $m \in r\N$, denote $f_*L^m := \calR_m$. Fix a point $t \in C$ and consider $R = R(X_t, L_t)$. We then have a Harder-Narasimhan filtration $$E_0 \subseteq E_1 \subseteq \cdots \subseteq E_s = \calR_m$$ which induces a $\T$-invariant filtration $F_{\text{HN}}$ of $R$ (cf. \cref{subsec:HN_subsection}). For $m \in r\N$ we compute using \cref{def:HN_filtration_def,rem:G_HN_filtration_remark} \begin{equation}\label{eq:HN_wt_deg} \begin{aligned} \sum_{\lambda, \alpha \in \R \times M(\T)} \lambda g(\alpha/m) \dim_k Gr_{F_{\text{HN}}}^\lambda R_{m, \alpha} &=  \sum_{i, \alpha} \mu((E_i/E_{i - 1})_\alpha) g(\alpha/m) \text{rank}((E_i/E_{i - 1})_{\alpha})\\ &= \sum_{\alpha \in M(\T)} g(\alpha/m) \deg((f_*L^m)_\alpha). \end{aligned} \end{equation}
         Now, using \cref{def:cm_monomial_family}, we see that $$\deg(\lambda^g_f) = -\lim_{m \to \infty} \frac{\bfk!(n + 1)!}{m^{n + |\bfk| + 1}} \deg R\overline{f}_*((L^{[\bfk]})^m).$$ By \cref{lem:mon_dushforward} we compute \begin{align*}\deg(\lambda^g_f) &= -  \lim_{m \to \infty} \frac{(n + 1)!\bfk!}{ m^{n + |\bfk| + 1}} \sum_{\alpha \in M} \chi(\P^\bfk, \O(\alpha)) \deg((f_*L^m)_{\alpha}) \\ &= -  \lim_{m \to \infty} \frac{(n + 1)!}{m^{n + 1}} \sum_{\alpha \in M} g(\alpha/m)\deg((f_*L^m)_{\alpha}), \end{align*} where in the above limits, $m \in r\N$ as before. For the second equality, we use that $\bfk!\,\chi(\P^{\bfk}, \O(\alpha)) = \alpha^{\bfk} + q(\alpha)$, where $q$ is a polynomial of degree less than $|\bfk|$. This gives the first assertion.

For the second, we divide \cref{eq:HN_wt_deg} by $m N_m^g$ and use \cref{def:DH_measure} to obtain $$S_m^g(F_{\text{HN}}) = \frac{1}{m N_m^g} \sum_{\alpha \in M(\T)} g(\alpha/m) \deg((f_*L^m)_\alpha).$$ Since $V = \lim_{m \to \infty} \frac{N_m^g}{m^n/n!}$, we then compute \begin{align*}\frac{1}{V} \deg(\lambda^g_f) &= -  \lim_{m \to \infty} \frac{(n + 1)}{m N^g_m } \sum_{\alpha \in M} g(\alpha/m)\deg((f_*L^m)_{\alpha}) \\&= -(n + 1) S^g(F_{\text{HN}}) \end{align*} to obtain the second assertion.
    \end{proof}

    \subsection{CM Line Bundle for Polynomial Weight} We conclude this section by extending the above to the polynomial case by taking linear combinations. If $g$ is a polynomial, and $z^\bfk$ is a monomial on the same weight space, recall that we can consider $\lambda^{z^\bfk}_{\text{CM}}$ as a $\Q$-line bundle on $\gKstack$ as in \cref{cor:cm_stack_def_monomial}. 

    \begin{definition}
        \label{def:CM_def_dolynomial}
        Let $g: \mathsf{}P(\T) \to \R_{> 0}$ be a polynomial and $g = \sum_{\bfk} C_{\bfk} z^\bfk$ be the decomposition of $g$ into monomials with $C_{\bfk} \in \R$. Given a $\T$-equivariant family of log Fano pairs $f: (X, \Delta) \to B$ we define the \textit{$g$-weighted CM line bundle} $\lambda^g_f$ to be  
            $$\lambda^g_f = \sum_\bfk C_\bfk \lambda^{z^{\bfk}}_f \in \operatorname{Pic}(B)_{\R}.$$
    \end{definition}

\begin{proposition}
    \label{prop:pol_CMbasechange}
    Let $f: X \to S$ be a $\T$-equivariant family of log Fano pairs, and $\mu: S' \to S$ a morphism, giving the following base change diagram. 

    $$\begin{tikzcd}
        X' = X \times_S S' \arrow[d, "\mu'"] \arrow[r, "f'"] & S' \arrow[d, "\mu"] \\
        X \arrow[r, "f"]                                     & S                  
        \end{tikzcd}$$

    Then, $f'$ is also a $\T$-equivariant family of log Fano pairs, and $\mu^* \lambda_f^g = \lambda_{f'}^g$ in $\Pic(S')_\R$.
    \end{proposition}

\begin{proof}
    By \cref{prop:mon_CMbasechange}, there are canonical isomorphisms $\mu^* \lambda_f^{z^\bfk} \cong \lambda_{f'}^{z^{\bfk}}$ for all monomials $z^\bfk$. By linearity of $\mu^*$ on $\Pic(\cdot)_\R$ and \cref{def:CM_def_dolynomial}, we obtain $\mu^* \lambda_f^g = \lambda_{f'}^g$ in $\Pic(S')_\R$.
\end{proof}

\begin{definition}
    If $g = \sum_{\bfk} C_{\bfk} z^{\bfk}$ is a polynomial, we define the \textit{$g$-weighted CM Line Bundle} on $\gKstack$ to be $$\lambda_{\text{CM}}^g := \sum_{\bfk} C_{\bfk} \lambda^{z^{\bfk}} \in \Pic(\gKstack)_\R,$$ where $\lambda^{z^{\bfk}}$ is as in \cref{cor:cm_stack_def_monomial}.
\end{definition}

\begin{corollary}
    \label{cor:pol_g_deg} Let $f: (X, \Delta) \to C$ be a $\T$-equivariant family of log Fano pairs of $g$-weighted volume $V$ over a smooth projective curve $C$. If $g = \sum_{\bfk} C_{\bfk} z^\bfk$ is a polynomial on $M(\T)_\R$ which is positive on the moment polytope $P(\T)$, then $$ \deg(\lambda^g_f) = -(n + 1) V S^{g}(F_{\text{\normalfont HN}, f}).$$
\end{corollary}
\begin{proof}
    By \cref{def:CM_def_dolynomial} and \cref{prop:monomial_CM_degree}, we have
\[
\deg(\lambda^g_f) = \sum_{\bfk} C_{\bfk} \deg(\lambda^{z^{\bfk}}_f) = -\lim_{m \to \infty} \frac{(n + 1)!}{m^{n + 1}} \sum_{\alpha \in M} g(\alpha/m) \deg((f_*L^m)_\alpha),
\]
where $L := -(K_{X/C} + \Delta)$ as in \cref{prop:monomial_CM_degree}.
Since $g$ is positive on the moment polytope by hypothesis, the proof of the second assertion of \cref{prop:monomial_CM_degree} shows that the right side of the above equality is $-(n + 1) V S^g(F_{\text{HN}})$.
\end{proof}

\section{The CM Line Bundle For Arbitrary Weight}
\label{sec:CM_section}
In this section, we define the $g$-weighted CM class for any weight function $g$ and prove that it descends to a class on the moduli space. We have already defined the $g$-weighted CM class as an $\R$-line bundle when $g$ is a polynomial in \cref{def:CM_def_dolynomial}. If $g$ is not a polynomial, we define $\lambda_{\text{CM}}^g$ numerically by approximating $g$ by polynomials $g_j$ and taking an appropriate limit $\lambda_{\text{CM}}^g = \lim_{j \to \infty} \lambda_{\text{CM}}^{g_j}$.

\subsection{Defining the CM Class} Throughout this section, we fix an algebraic torus $\T$ and a weight function $g: \mathsf{}P \to \R_{> 0}$, where $\mathsf{}P$ is understood to be some moment polytope of a linearized $\T$-action. For simplicity, we also write $\calM = \gKstack$ and $M = \gKspace$. 

\begin{lemma}
    \label{lem:thm_of_base_weightedKStabcase}
    The N\'eron-Severi space $N^1(\calM)_\R$, as defined in \cref{def:num_trivial_NS_def}, is finite dimensional. In particular, $N^1(\calM)_\R \cong (N_1(\calM)_\R)^\vee$.
\end{lemma}
\begin{proof}
    The stack $\calM$ is of finite type over $k$ with affine diagonal by \cref{thm:blxz_moduli}\cref{item:stack_quotient}. Hence, it is quasiseparated, so this follows from \cref{thm:stack_quot_thm_of_base}.
\end{proof}

Recall that if $f: C \to \calM$ is a morphism from a smooth projective curve, and $(X, \Delta) \to C$ is the associated family, with $0 \in C$ some point, then there is an associated $\T$-equivariant Harder-Narasimhan filtration $F_{\text{HN}}$ of $R(X_0, -K_{X_0} - \Delta_0)$ (cf. \cref{subsec:HN_subsection}).

\begin{definition}
    \label{def:CM_class_defn}
    Given a $\T$-equivariant family $f\colon (X, \Delta) \to C$ of log Fano pairs of $g$-weighted volume $V$ over a smooth projective curve $C$, we define the \textit{$g$-weighted CM degree} to be $$\deg \lambda_f^g := \lim_{j \to \infty} \deg \lambda_f^{g_j} = - (n + 1) V S^g(F_{\text{HN}, f}).$$ For a morphism $C \to \calM$ from a smooth projective curve, we use the associated family and extend linearly to define a map $(-) \cdot \lambda^g_{\text{CM}}: Z_1(\calM)_\R  \to \R$.
\end{definition}

\begin{proposition}
    \label{prop:CM_well_def}
    The CM degree defined above comes from a well-defined class $\lambda_{\text{CM}}^g \in N^1(\calM)_\R$.
\end{proposition}
\begin{proof}
    By the Stone-Weierstrass theorem, there is a sequence of polynomials $g_j$ converging to $g$ uniformly on the moment polytope $\mathsf{}P$ associated to $\calM$. Since the CM line bundles $\lambda^{g_j}_{\text{CM}}$ are $\R$-line bundles on $\calM$ by \cref{prop:pol_CMbasechange}, they define classes $[\lambda^{g_j}_{\text{CM}}] \in N^1(\calM)_\R.$ Moreover, if $f: C \to \calM$ is a morphism from a smooth projective curve, then \begin{align*} \lim_{j \to \infty} [f, C] \cdot [\lambda^{g_j}] &= \lim_{j \to \infty} -(n + 1) \vol^{g_j}(-K_{X_0} - \Delta_0) S^{g_j}(F_{\text{HN}}) \\&= -(n + 1) \Volg(-K_{X_0} - \Delta_0) S^{g}(F_{\text{HN}}) = [f, C] \cdot \lambda^g_{\text{CM}}.\end{align*} The first equality is \cref{cor:pol_g_deg} and the second one is by interchanging the limit and an integral using \cref{rem:Sg_as_integralofg}: \begin{align*} \lim_{j \to \infty} \vol^{g_j}(-K_{X_0} - \Delta_0) S^{g_j} &= \lim_{j \to \infty}  n! \int_{\Sigma} g_j(p(z))G^F(z) d\lambda(z) \\&=  n! \int_{\Sigma} g(p(z))G^F(z) d\lambda(z)  = V S^g(F_{\text{HN}}). \end{align*} Hence, if $(-) \cdot \lambda^g_{\text{CM}}: Z_1(\calM)_\R \to \R$ is the linear extension of the CM degree and $\gamma \in Z_1(\calM)_\R$ is numerically trivial, then $$\gamma \cdot \lambda^g_{\text{CM}} = \lim_{j \to \infty } \gamma \cdot [\lambda^{g_j}_{\text{CM}}] = 0.$$ Hence, $(-) \cdot \lambda^g_{\text{CM}}$ defines a linear map $N_1(\calM)_\R \to \R$ which, by \cref{lem:thm_of_base_weightedKStabcase}, comes from a class $\lambda^g_{\text{CM}}$ in $N^1(\calM)_\R$.
\end{proof}

\begin{definition}
    We call the class $\lambda^g_{\text{CM}} \in N^1(\calM)_\R$ appearing above the \textit{$g$-weighted CM Line Bundle} or the \textit{$g$-weighted CM class} for $\calM$.
\end{definition}
\begin{remark}
While we needed an approximating sequence $\{g_j\}$ for $g$ to prove \cref{prop:CM_well_def}, the CM degree of \cref{def:CM_class_defn} is defined independently. As such, the corresponding class in $N^1(\calM)_\R$ is independent of this approximating sequence. 
\end{remark}

\begin{proposition}
    The $g$-weighted CM class $\lambda_{\text{CM}}^g$ is nef on $\calM$. More generally, if $f: (X, \Delta) \to C$ is a $\T$-equivariant family of log Fano pairs over a smooth projective curve $C$, where the general fiber is $g$-weighted Ding semistable, then $\deg{\lambda_f^g} \geq 0.$
\end{proposition}
\begin{proof}
    Let $F_{\text{HN}}$ be the Harder-Narasimhan filtration of the section ring of a general fiber, which is $g$-weighted Ding semistable. Note that $\mu(F_{\text{HN}}) \leq 0$ by \cite[Lemma 9.36]{XuBook}. Therefore, by \cref{g-ding-stability} and \cref{def:CM_class_defn} we see $$0 \leq \mathbf{D}^g(F_{\text{HN}}) \leq  -S^g(F_{\text{HN}, f}) = \frac{\deg(\lambda^g_f)}{(n + 1) V}$$ so that in particular $0 \leq \deg(\lambda^g_f)$.
\end{proof}
\subsection{CM Degree for Test Configurations} In what follows, recall that if $V$ is a finite-dimensional $k$-vector space with a $\G_m$-action, there is a weight decomposition $V = \bigoplus_{\lambda \in \Z} V_\lambda$. The \textit{weight} of this action on $V$ is defined to be $$\operatorname{wt}(V) = \sum_{\lambda} \lambda \dim_k V_\lambda.$$ Given a $\T$-equivariant special test configuration $(\calX, \Delta_{\calX})$ of a log Fano pair $(X, \Delta)$, there is an associated  $\T$-invariant filtration $F_{\calX, \Delta_{\calX}}$ of $R(X, -K_X - \Delta)$. Since $\operatorname{Gr}^\lambda_{F_{\calX, \Delta_{\calX}}} R_m \cong H^0(\calX_0, m\calL_0)_\lambda$, we may rewrite
\begin{align}\label{eq:fut_wt_eq}
S^g(F_{\calX, \Delta_{\calX}}) = \lim_{m \to \infty} \frac{1}{mN_m^g} \sum_{\alpha \in M} g(\alpha/m) \operatorname{wt}\bigl(H^0(\calX_0, m\calL_0)_\alpha\bigr).
\end{align}

\begin{lemma}
    \label{lem:CM_deg_TC}
    If $f: (\overline{\calX}, \Delta_{\overline{\calX}}) \to \P^1$ is the compactification of a $\T$-equivariant special test configuration of a log Fano pair $(X, \Delta)$, then $$\deg \lambda^g_f = -(n + 1) V S^g(F_{\calX, \Delta_{\calX}}).$$
\end{lemma}
\begin{proof}
Let $L = -K_{\overline{\calX}/\P^1} - \Delta_{\overline{\calX}}$ and assume that $rL$ is a line bundle. Endow $rL$ with the relative log anticanonical linearization. By the proof of \cref{prop:monomial_CM_degree}, we have an equality for $m \in r\N$:
\[
S^g_m(F_{\text{HN}}) = \frac{1}{mN_m^g} \sum_{\alpha \in M} g(\alpha/m) \deg\bigl((f_*L^m)_\alpha\bigr).
\]
On the other hand, $(f_*L^m)_\alpha$ is a $\G_m$-linearized vector bundle on $\P^1$ so it follows (e.g., from \cite[Example 2.15]{XuBook}) that $$\deg((f_*L^m)_\alpha) = \operatorname{wt}((f_*L^m)_\alpha|_0) - \operatorname{wt}((f_*L^m)_\alpha|_\infty).$$ Now, $(f_*L^m)_\alpha|_0 \cong H^0(\calX_0, mL_0)_\alpha$ by cohomology and base change, and $\G_m$ acts trivially on $(f_*L^m)_\alpha|_\infty \cong H^0(X, mL_1)_\alpha$ by the definition of the compactified test configuration. Hence,
\[
S^g_m(F_{\text{HN}}) = \frac{1}{mN_m^g} \sum_{\alpha \in M} g(\alpha/m) \operatorname{wt}\bigl(H^0(\calX_0, mL_0)_\alpha\bigr).
\]
Letting $m \to \infty$ and using \cref{eq:fut_wt_eq}, we obtain $S^g(F_{\text{HN}}) = S^g(F_{\calX, \Delta_{\calX}})$. The result then follows from \cref{def:CM_class_defn}.
\end{proof}

\subsection{CM Degree and Top Intersections} If $(X, \Delta) \to C$ is a family of $n$-dimensional log Fano pairs over a smooth projective curve, then by \cite[Lemma 9.35]{XuBook} there is an equality $$\deg(\lambda_f) = -(-K_{X/C} - \Delta)^{n + 1}$$ where $\lambda_f$ is the usual CM line bundle of this family. To assist in the proof of ampleness (particularly \cref{lem:ineq2}), we need a generalization of this result to the $g$-weighted setting. To do so, we introduce the following weighted intersection number and relate it to the $g$-weighted CM degree.

\begin{definition}
    \label{def:topg_def}
    Let $f: X \to B$ be a projective flat family of $n$-dimensional varieties with a fiberwise $\T$-action, and let $L$ be a $\T$-linearized $f$-ample line bundle. Assume that $B$ is projective and that $g$ is a weight function for each $(X_b, L_b)$ for $b \in B$. The \textit{$g$-weighted top intersection} $\Topg{L}{n + \dim B}$ is given by $$\Topg{L}{n + \dim B} = 
    \limsup_{m \to \infty} \frac{(n + \dim B)!}{m^{n + \dim B}} \sum_{\alpha \in M(\T)} \chi((f_*L^m)_\alpha)g(\alpha/m).$$ If $L$ is a $\Q$-line bundle with $rL$ a line bundle, we set $\Topg{L}{n + \dim B} = (rL)^{n + \dim B}_{g_r}/r^{n + \dim B}$, where $g_r(u) := g(u/r)$ is the corresponding weight function for $rL$.
\end{definition}

\begin{remark}
    A definition of $g$-weighted intersection numbers for compactified test configurations also appears in \cite[Definition 5.10]{han2020yautiandonaldsonconjecturegeneralizedkahlerricci}. We suspect that their notion agrees with ours in that setting, although theirs goes farther by allowing the presence of multiple line bundles in the product. They define this product by approximating using analogues of the quotients appearing in \cref{sec:monomial_construction_section}. 
\end{remark}

\begin{lemma}
    \label{lem:topg_nef}
    If $L$ is a nef $\Q$-line bundle as above, then $\Topg{L}{n + \dim B} = \Volg(L)$.
\end{lemma}
\begin{proof}
    Since $L$ is nef, $\dim H^i(X, L^m) = O(m^{\dim X - i})$ by \cite[Theorem 1.4.40]{laz1}, so \begin{align*} \Topg{L}{n + \dim B} &= 
    \limsup_{m \to \infty} \frac{(n + \dim B)!}{m^{n + \dim B}} \sum_{\alpha \in M(\T)} \chi((f_*L^m)_\alpha)g(\alpha/m) \\&= \limsup_{m \to \infty} \frac{(n + \dim B)!}{m^{n + \dim B}} \sum_{\alpha \in M(\T)} \dim H^0(X, L^m)_{\alpha} g(\alpha/m) = \Volg(L). \end{align*} 
\end{proof}

\begin{lemma}
    \label{lem:fiber_top}
    Let $f: X \to C$ be as in \cref{def:topg_def}, and suppose in addition that $C$ is a smooth projective curve. If $E = f^{-1}(p)$ denotes the class of a fiber and $c \in \Q$, then $$\Topg{L + cE}{n + 1} = \Topg{L}{n + 1} + (n + 1) c \Topg{L_p}{n}$$ where $\Topg{L_p}{n}$ is the $g$-weighted top intersection of $L_p$ on a fiber $X_p$ of $f$. 
\end{lemma}
\begin{proof}
    Note that for $m$ sufficiently divisible, \begin{align*} \chi((f_*\mathcal{O}(m(L + cE)))_\alpha) &= \chi((f_* \mathcal{O}(mL))_\alpha \otimes \O(mcp)) \\&= \Rank(f_*\mathcal{O}(mL)_{\alpha}) mc + \chi(f_*\O(mL)_\alpha) \end{align*} by the projection formula and Riemann-Roch. By cohomology and base change, $$\Rank((f_*L^m)_{\alpha}) = \dim H^0(X_p, L_p^m)_\alpha$$ so that the result follows.
\end{proof}

\begin{proposition}
    \label{prop:CMdeg_is_topg_drop}
    Let $f: (X, \Delta) \to C$ be a $\T$-equivariant family of log Fano pairs over a smooth projective curve $C$. Then the $g$-weighted CM degree satisfies $$\deg(\lambda_f^g) = -\Topg{-K_{X/C} - \Delta}{n + 1}.$$
\end{proposition}
\begin{proof}
    We follow the proof of \cite[Lemma 9.35]{XuBook}. Let $p \in C$ be a general point with fiber $E = X_p$, and denote $L = -K_{X/C} - \Delta$, viewed as a $\Q$-line bundle on $X$. We denote by $F_{\text{HN}, L}$ the Harder-Narasimhan filtration (\cref{def:HN_filtration_def}) of $R(X_p, L_p)$, with $g$-weighted Duistermaat-Heckman measure $\mu^g_{\text{HN}, L}$ (\cref{def:DH_measure}). Write also $c = \lambda_{\text{min}}(F_{\text{HN}})$, and $V = \Volg(L_p)$. By \cite[Lemma 9.22]{XuBook}, $c \in \Q$ and $L - cE$ is nef, so that $\Topg{L - cE}{n + 1} = \Volg(L - cE)$ by \cref{lem:topg_nef}. We can then compute using \cref{prop:gvol_is_S_drop} that \begin{align*} \Volg(L - cE) &= (n + 1) V \int_0^\infty t d\mu^g_{\text{HN}, L - cE}\\ &= (n + 1) V \int_{-\infty}^\infty (t - c) d\mu^g_{\text{HN}, L} \\ &= (n + 1) V S^g(F_{\text{HN}, L}) - (n + 1)c V = - \deg(\lambda^g_f) - (n + 1)c V.\end{align*} On the other hand, using \cref{lem:fiber_top} we have $$\Topg{L - cE}{n + 1} = \Topg{L}{n + 1} - (n + 1) c V.$$ Combining these equalities gives the result.
\end{proof}

\subsection{Descending to the Moduli Space} Here, we show that the $g$-weighted CM class $\lambda_{\text{CM}}^g \in N^1(\calM)_\R$, as defined in \cref{def:CM_class_defn}, descends to the good moduli space $M$ of $\calM$. To do so, we reinterpret the proof of \cite[Proposition 9.33]{XuBook} in the context of N\'eron-Severi groups. 

\begin{lemma}
    \label{lem:autzero_cor}
    A line bundle $L$ on $\calM$ descends to a $\Q$-line bundle on $M$ if and only if for every closed point $x \in \calM(k)$ and one-parameter subgroup $\xi: \G_m \to \operatorname{Aut}^0(x)$, the induced $\G_m$-action on the fiber $L|_x$ of $L$ at $x$ is trivial. 
\end{lemma}
\begin{proof}
    Since $\calM$ admits a good moduli space by \cref{thm:blxz_moduli}\cref{item:good_moduli}, \cite[Proposition 12.14]{alper2013goodmodulispacesartin} implies that for every closed point $x \in \calM(k)$, the stabilizer group $\operatorname{Aut}(x)$ is reductive. As such, the action of $\operatorname{Aut}^0(x)$ on $L|_x$ is trivial if and only if the action of $\G_m$ on $L|_x$ is trivial for every one-parameter subgroup $\xi: \G_m \to \operatorname{Aut}^0(x)$.

    Since $\calM$ is finite type over $\Spec k$, the inertia stack $\operatorname{Isom}(\calM)$ of $\calM$ is finite type. Thus the canonical map $$\operatorname{Isom}(\calM)/\operatorname{Isom}^0(\calM) \lre \calM$$ is quasi-finite. We may then choose $N$ divisible by the orders of the finite groups $\operatorname{Aut}(x)/\operatorname{Aut}^0(x)$ for closed points $x \in \calM(k)$. In this case, if $\operatorname{Aut}^0(x)$ acts trivially on $L|_x$ for all closed points $x \in \calM(k)$, then $\operatorname{Aut}(x)$ acts trivially on $L^N|_x$ for all closed points $x \in \calM(k)$, so $L^N$ descends to $M$ by \cite[Theorem 10.3]{alper2013goodmodulispacesartin}.

\end{proof}

\begin{remark}
    The above is a step in the proof of \cite[Proposition 9.33]{XuBook} (resp. \cite[Lemma 10.2]{codogni2020positivitycmlinebundle}). We separate this part from the following for clarity, because from here the proof differs. 
\end{remark}

\begin{theorem}
    \label{thm:CM_descent}
    There is a unique element in the real N\'eron-Severi space $\Lambda_{\text{CM}}^g \in N^1(M)_\R$ so that $\pi^* \Lambda_{\text{CM}}^g = \lambda_{\text{CM}}^g$.
\end{theorem}
\begin{proof}
 Given a closed point $x = [(X, \Delta)] \in \calM(k)$ and a one-parameter subgroup $\xi: \G_m \to \operatorname{Aut}^0(x)$, there is an associated product test configuration whose compactification gives a map $f_\xi: \P^1_{k} \to \calM$. This induces a pullback map on N\'eron-Severi spaces $$f_\xi^*: N^1(\calM)_\Q \lre N^1(\P^1_k)_\Q.$$ Similarly, we denote by $\pi^*: N^1(M)_\Q \to N^1(\calM)_\Q$ the pullback along the good moduli space morphism. We claim that \begin{align} \Im(\pi^*) = \bigcap_{x \in \calM(k) } \bigcap_{\xi: \G_m \to \operatorname{Aut}^0(x) } \ker(f_\xi^*)\label{eq:image_int}\end{align} where the first intersection is over closed points $x \in \calM(k)$. 

 Suppose $\lambda = \pi^*\Lambda$ for some $\Lambda \in N^1(M)_\Q$. By clearing denominators, we may assume that $\Lambda$ is represented by a line bundle, so that $\lambda$ is represented by $\pi^*\Lambda$. Then, if $x = [(X, \Delta)]\in \calM(k)$ is a closed point and $\xi: \G_m \to \operatorname{Aut}^0(x)$ is a one-parameter subgroup, we may form the associated product test configuration of $(X, \Delta)$: $f_\xi: \P^1 \to \calM$. This then satisfies $$f_\xi^* \pi^* \Lambda \cong (\pi \circ f_\xi)^*\Lambda.$$ Since $\pi \circ f_\xi: \P^1 \to M$ is a constant map to an algebraic space, it follows that $f_\xi^* \pi^*\Lambda \cong \O_{\P^1}$, so $\deg_{\P^1}(f_\xi^*\lambda) = 0$. 

 Conversely, suppose $\lambda$ is in the above intersection. Again, by clearing denominators, we may assume $\lambda$ is a line bundle. We will prove that $\lambda$ is pulled back from $M$ using \cref{lem:autzero_cor}. Fix a closed point $x = [(X, \Delta)] \in \calM(k)$ and a one-parameter subgroup $\xi$ of $\operatorname{Aut}^0(x)$. If $f_\xi: \P^1 \to \calM$ is the associated map as above, $\xi$ induces a $\G_m$ linearization of $f_\xi^*\lambda$. The induced action on the fiber over $\infty$ is trivial, and the induced action over $0$ is exactly the action on the fiber $\xi: \G_m \actson (\lambda)|_{x}$. We can then compute $$0 = \deg(f_\xi^* \lambda) = \operatorname{wt}( (f_\xi^*\lambda)|_{0}) - \operatorname{wt}((f_\xi^*\lambda)|_{\infty}) = \operatorname{wt}(\lambda|_{x})$$ where the second equality is due to the classification of $\G_m$-linearized line bundles on $\P^1$. Hence, for every closed point $x \in \calM(k)$ and one-parameter subgroup $\xi$ of $\operatorname{Aut}^0(x)$, the associated $\G_m$ action on $\lambda|_{x}$ is trivial. Equality \cref{eq:image_int} then follows from \cref{lem:autzero_cor}.

 Since \cref{eq:image_int} is the equality of two subspaces of a finite-dimensional $\Q$-vector space, we may tensor with $\R$ to write the following. 

 \begin{align*} \Im(\pi^*)_\R = \bigcap_{x \in \calM(k) } \bigcap_{\xi: \G_m \to \operatorname{Aut}^0(x) } \ker(f_\xi^*)_\R \end{align*}

Now, since $\pi^*$ and $f_\xi^*$ are both defined over $\Q$, it follows that $\Im(\pi^*)_\R$ is the image of $\pi_{\R}^*: N^1(M)_\R \to N^1(\calM)_\R$ and that $\ker(f_\xi^*)_\R$ is the kernel of $f_{\xi, \R}^*: N^1(\calM)_\R \to N^1(\P^1_k)_\R$, so that in fact 

\begin{align*} \Im(\pi^*_\R) = \bigcap_{x \in \calM(k) } \bigcap_{\xi: \G_m \to \operatorname{Aut}^0(x) } \ker(f_{\xi, \R}^*).\end{align*}

 Let's now return to $\lambda^g_{\text{CM}}$. If $f_{\xi}: \P^1 \to \calM$ is associated to a compactified product test configuration, then $\deg(f_{\xi, \R}^* \lambda^g_{\text{CM}}) = -(n+1)V S^g(\xi)$ by \cref{lem:CM_deg_TC,lem:vanishFut_gm}, and $S^g(\xi) = 0$ by \cref{lem:vanishFut_gm} since $x$ is $g$-weighted Ding semistable. Thus $\lambda_{\text{CM}}^g \in  \ker(f_{\xi, \R}^*)$ for every closed point $x \in \calM(k)$ and one-parameter subgroup $\xi: \G_m \to \operatorname{Aut}^0(x)$. Hence, $\lambda_{\text{CM}}^g \in  \Im(\pi^*)_\R$. Therefore, we can find some $\Lambda_{\text{CM}}^g \in N^1(M)_\R$ so that $\pi^* \Lambda_{\text{CM}}^g = \lambda_{\text{CM}}^g$. Uniqueness follows from \cref{cor:unique_n1_lift}.
\end{proof}

Using this theorem, we can then define the CM line bundle on the moduli space. 

\begin{definition}
    Given any weight function $g: \mathsf{}P \to \R_{> 0}$, the \textit{CM line bundle} on the moduli space $\gKspace$ is the unique class $\Lambda^g_{\text{CM}} \in N^1(\gKspace)_\R$ which pulls back to $\lambda^g_{\text{CM}} \in N^1(\gKstack)_\R$.
\end{definition}

\subsection{Twisted Families} To make the necessary reductions in \cref{sec:ampleness_section}, we confirm here that the analogous statements to \cite[Section 9.3]{XuBook} continue to hold in this weighted setting. Throughout, we'll fix another torus $\T'$, along with its weight and coweight lattices $M'$ and $N'$ respectively. 

\begin{definition} Let $f:(X, \Delta) \to B$ be a family of pairs with a fiberwise $\T \times \T'$ action, and $H$ an $f$-ample and $\T \times \T'$-linearized $\Q$-line bundle. Then, $$X = \Proj_B(\bigoplus_{m \in r\N} f_*\mathcal{O}_X(mH)) = \Proj_B \bigoplus_{m \in r \N}\mathcal{R}_m$$ for some sufficiently divisible $r$.  Each $\mathcal{R}_m$ admits a double weight decomposition $$\mathcal{R}_m = \bigoplus_{(\alpha, \beta) \in M \times M'} \mathcal{R}_{m, \alpha, \beta}.$$ Given some $\xi \in N'$ and $A$ a Cartier divisor on $B$, one may define the \textit{twisted family along $A$} to be $f_\xi: (X_\xi, \Delta_\xi) \to B$, where $$X_\xi = \Proj_B \bigoplus_{m \in r \N} \bigoplus_{\alpha' \in M'} \mathcal{R}_{m, \alpha'} \otimes \O_B(\langle \alpha', \xi \rangle A)$$ (cf. \cite[Definition 9.40]{XuBook}). If $\Delta = \sum a_i \Delta_i$ is its decomposition into prime divisors, the $\T \times \T'$-invariance of each $\Delta_i$ implies that they define relative divisors $(\Delta_i)_\xi$ of $X_\xi$. We set $\Delta_\xi = \sum a_i (\Delta_i)_\xi$. There is also a naturally defined $\Q$-line bundle $H_\xi = \O_{X_\xi}(1)$, and since there is still an $M \times M'$-grading on the above sheaf of algebras, there is an induced $\T \times \T'$ action on $X_\xi$ making $f_\xi$ equivariant.
\end{definition}

\begin{lemma}
    \label{lem:cm_twist}
    Let $f: (X, \Delta) \to B$ be a morphism of log Fano pairs with a fiberwise $\T \times \T'$ action, and denote $H = -K_{X/B}-\Delta$, endowed with its natural relative linearization. \begin{enumerate}
        \item If $\xi \in N'$ and $A$ is a Cartier divisor on $B$, then in the notation above, $f_\xi$ is also a family of log Fano pairs with a fiberwise $\T \times \T'$ action and $H_\xi = -K_{X_{\xi}/B} - \Delta_{\xi}$.
        \item If $B$ is a smooth projective curve and $S^g_{(X_b, \Delta_b)}(\xi) = 0$ for all $\xi \in N'$ and for general $b \in B$, then for any Cartier divisor $A$ on $B$, $\lambda^g_f \equiv \lambda^g_{f_\xi}$, where $f_\xi$ is the $\xi$-twist of $f$ along $A$.
    \end{enumerate}
\end{lemma}
\begin{proof}
 The first statement is \cite[Lemma 9.41]{XuBook}. If $g = \sum_{\bfk} C_{\bfk} z^{\bfk}$ is a polynomial, we may argue as in the proof of \cref{prop:monomial_CM_degree} and \cite[Corollary 9.42]{XuBook} to write $$\lambda_{f_\xi}^g \sim_{\R} \lambda_f^g - (n + 1) V S^g( \xi)A.$$ Lastly, if $g$ is arbitrary, we fix a sequence of polynomials $g_j$, positive on the moment polytope, which uniformly approximate $g$. We may pass to the limit to obtain $$\lambda_{f_\xi}^g \equiv \lambda_f^g - (n + 1) V S^g( \xi)A$$ where $\equiv$ denotes numerical equivalence. The result then follows from the assumption that $S^g( \xi) = 0$.
\end{proof}

\begin{remark}
    \label{rem:twisted_HN}
If $f: (X, \Delta) \to C$ is a family of log Fano pairs with a fiberwise $\T \times \T'$-action over a smooth projective curve $C$, and $A = t \in C$ is the divisor associated to a point on $C$, then the twist $f_\xi: (X_\xi, \Delta_\xi) \to C$ is another such family over $C$. By \cite[Lemma 9.43]{XuBook}, the fibers of $f$ and $f_\xi$ are the same, and under this identification, $$F_{\text{HN}, f_\xi} = (F_{\text{HN}, f})_\xi$$ where $(F_{\text{HN}, f})_\xi$ is the twist of the filtration by $\xi$, as in \cref{def:twist_filts_defs}. 
\end{remark}
\begin{proposition}
    Let $f: (X, \Delta) \to C$ be a family of log Fano pairs with a $\T \times \T'$-action over a smooth projective curve $C$, of relative dimension $n$. Assume that for some $t \in C$, $\T' \subset \operatorname{Aut}^\T(X_t, \Delta_t)$ is a maximal torus and $(X_t, \Delta_t)$ is reduced uniformly $g$-weighted Ding stable of slope $\eta$ with respect to $\T'$. If $\alpha(X_t, \Delta_t) \geq \alpha$ for some positive real number $\alpha$, then there is some $\delta = \delta(g, \alpha, n, \eta) > 1$, depending only on the weight function $g$, $n$, $\alpha$, and $\eta$, so that for some $\xi \in N'_\Q$, $$\mathbf{D}^g(F_{\text{HN}, \xi}, \delta) \geq 0.$$
\end{proposition}

\begin{proof}
    By \cref{lem:ding_twist} and the assumption on $(X_t, \Delta_t)$, there is some $\xi_0 \in N'_\R$ so that $$\mathbf{D}^g(F_{\text{HN}, \xi_0}) \geq \eta \mathbf{J}^g(F_{\text{HN}, \xi_0}).$$ We aim to show that for some $\xi \in N'_\Q$, $$\mathbf{D}^g(F_{\text{HN}, \xi}) \geq \eta/2 \mathbf{J}^g(F_{\text{HN}, \xi}).$$ If $ \mathbf{J}^g(F_{\text{HN}, \xi_0}) > 0$, then this follows from \cref{lem:Jg_cont}, which says that $\xi \mapsto  \mathbf{J}^g(F_{\text{HN}, \xi})$ is continuous. Otherwise, if $ \mathbf{J}^g(F_{\text{HN}, \xi_0}) = 0$, then $$\lambda_{\min}(F_{\text{HN}, \xi_0}) = \lambda_{\max}(F_{\text{HN}, \xi_0}) = S^g(F_{\text{HN}, \xi_0}) = S(F_{\text{HN}, \xi_0}) \in \Q$$ where this last inclusion is due to \cite[Lemma 9.44]{XuBook}. (cf. \cref{lem:norm_equiv}.) The rationality of $S(F_{\text{HN}, \xi_0})$ forces $\xi_0$ to be rational by the proof of \cite[Proposition 9.45]{XuBook}. We are then reduced to \cref{thm:delta_from_consts}.
\end{proof}

\begin{corollary}
    \label{cor:integral_twist}
    In the notation and with the assumptions of the previous proposition, there exists a $\delta > 1$, depending only on $g$, $\alpha$, $n$, and $\eta$, so that if $C' \to C$ is a cover of sufficiently divisible degree, then we can find $\xi \in N'$ so that $\mathbf{D}^g(F_{\text{HN}, f}, \delta) \geq 0$ where $f: X'_\xi \to C'$ is the $\xi$-twist of the pullback family along a smooth point of $C$.
\end{corollary}
\begin{proof}
In light of \cref{lem:ding_mult}, this is proven identically to \cite[Corollary 9.46]{XuBook}.
\end{proof}

\section{Ampleness of the Weighted CM Class}
\label{sec:ampleness_section}

In this section, we establish the positivity of the CM class on the moduli space. 
Given the properties established in the previous section, we are able to adapt the proof of the $g \equiv 1$ version appearing in \cite{XZ20a} to our situation with some minor adjustments. We will follow the presentation of \cite[Chapter 9]{XuBook} whenever possible. 

\subsection{Plan for Proof} We aim to prove the following.
\begin{theorem}
    \label{thm:main_ample}
The class $\Lambda_{\text{CM}}^g \in N^1(\gKspace)_\R$ is ample, so the moduli space  $\gKspace$ is projective. 
\end{theorem}
To do so, we will use the following version of the Nakai-Moeshezon criterion for ampleness. 

\begin{theorem}{\cite[Theorem 1.6]{fujino2021nakaimoishezonamplenesscriterionreal}}
    \label{thm:NMcriterion}
    Let $M$ be a proper algebraic space over $k$. A class $\Lambda \in N^1(M)_\R$ is ample if and only if the following holds: for every morphism $f: S \to M$ from an integral proper algebraic space $S$ which is generically finite onto its image, the pullback $f^*\Lambda \in N^1(S)_\R$ is big.
\end{theorem}

To establish the bigness of $f^*\Lambda^g_{\text{CM}} \in N^1(S)_\R$, we will reduce to the case that $S$ is a projective variety over $k$ in order to use the following criterion for bigness. Recall that a \textit{Covering Family of Curves} is a pair of morphisms $$\begin{tikzcd}
    U \arrow[r, "p"] \arrow[d, "u"] & S \\
    V                               &  
    \end{tikzcd}$$ where $u$ is a smooth projective family of curves, and $p$ is a dominant morphism which doesn't contract a general fiber of $u$. The image of a general fiber $C$ of $u$ in $S$ is called a \textit{movable curve}.

\begin{theorem}(\cite[0.2 Theorem]{boucksom2004pseudoeffectiveconecompactkahler}) \label{thm:bdppthm}
        If $S$ is a projective variety over $k$, then $\Lambda \in N^1(S)_\R$ is pseudoeffective if and only if $C \cdot \Lambda \geq 0$ for all movable curves $C \subset S$. In particular, if $H \in N^1(S)_\R$ is ample, then $\Lambda$ is big if and only if there is a uniform constant $a = a(H) > 0$ so that $$C \cdot \Lambda \geq a C \cdot H$$ for all movable curves $C$. 
\end{theorem}

    Establishing \cref{thm:main_ample}, once the necessary reductions have been made, is a matter of proving an inequality like the one above. In our presentation, this appears below as \cref{thm:curve_bound_below}.

\subsection{Semipositivity} Fix a family of log Fano pairs with a $\T$-action $f: (X, \Delta) \to C$, where $C$ is a smooth projective curve of genus $p(C)$. In what follows, we need to associate to $f$ a nef class on $(X, \Delta)$ to induce a nef vector bundle on the base $C$. 

\begin{proposition}
    \label{prop:nef_subtract_class}
Assume that for a general fiber $(X_t, \Delta_t)$, with Harder-Narasimhan filtration $F_{\text{HN}}$ of $R(X_t, -(K_{X_t} + \Delta_t))$ (\cref{def:HN_filtration_def}), $\mathbf{D}_{(X_t, \Delta_t)}^g(F_{\text{HN}}, \delta) \geq 0$ for some $\delta > 1$. Then, $$-(K_{X/C} + \Delta) + \frac{\delta}{(n + 1) V (\delta - 1)} f^* \lambda_f^g \in N^1(X)_\R$$ is nef.
\end{proposition}
\begin{proof}
The version for $g = 1$, appearing in \cite[Proposition 9.38]{XuBook}, carries over with purely superficial changes. This is because our definition of the lc slope (\cref{def:ding_definition}) agrees with theirs, the definition of the CM degree (\cref{def:CM_class_defn}) relates the degree to $S^g(F_{\text{HN}})$, and the proof therein does not use the rationality of $\lambda^g_f$. As the argument is lengthy, we omit it here.
\end{proof}

\begin{corollary}
    \label{cor:nef_bundle_dushforward}
Under the hypotheses of \cref{prop:nef_subtract_class}, let $r \geq \frac{\delta}{(n + 1) V (\delta - 1)}$ and let $m \geq 1$ be an integer so that $m(K_{X/C} + \Delta)$ is Cartier. Then, $f_*(-m(K_{X/C} + \Delta))\langle 2mr\lambda_f^g \rangle$ is a nef $\R$-twisted vector bundle on $C$.
\end{corollary}
\begin{proof}
By \cref{prop:nef_dushforward_criterion} it suffices to show that $-(m + 1)(K_{X/C} + \Delta) + 2mr f^*\lambda_f^g$ is nef and $f$-ample. Since $\deg\lambda_f^g \geq 0$, we have
\begin{align*}
&-(m + 1)(K_{X/C} + \Delta) + 2mr f^*\lambda_f^g \\
&\quad= (m + 1)\bigl(-(K_{X/C} + \Delta) + r f^*\lambda_f^g\bigr)
       + (m - 1)r f^*\lambda_f^g.
\end{align*}
Since $-(K_{X/C} + \Delta)$ is $f$-ample, the result then follows from \cref{prop:nef_subtract_class}.
\end{proof}

\subsection{Preliminary Reductions} Before proceeding to the main proof of ampleness, we fix some notation and make the necessary reductions. 

\begin{definition}
    \label{def:univ_constants}
    Following \cite[Section 9.4.1]{XuBook} we define the \textit{universal constants} to be the following numbers associated to the stack $\gKstack$.
    \begin{enumerate}
        \item $n$ and $N$ are the dimension and marking, respectively. (\cref{def:family_def})
        \item $M = M(n, N)$ is a large integer so that \begin{enumerate}
            \item $L = -M(K_X + \Delta)$ is very ample and Cartier for any $[(X, \Delta)] \in \gKstack$.
            \item For any integers $m,j  > 0$ and $D = \operatorname{Supp}(\Delta)$, we have $H^j(D, mL) = H^j(X, mL)= 0$ and $H^0(X, mL) \to H^0(D, mL|_D)$ is surjective. \end{enumerate} 
        \item Since there is a finite decomposition $\gKstack = \bigsqcup \calM^{g, \T}_{h}$, where $h$ ranges over the Hilbert polynomials of this embedding, we also fix a Hilbert polynomial $h$. 
        \item  $d = d(M, h) > 0$ is an integer so that $\operatorname{Sym}^d H^0(X, L) \to H^0(X, dL)$ is surjective, and the ideal sheaves of $X$ and $D$ are globally generated in degree $d$ for any $[(X, \Delta)] \in \calM^{g, \T}_{h}$.
        \item Since the moment polytope is fixed on components of $\calM^{g, \T}_{h}$ (\cref{rem:flat_family_polytope}), we fix a component and moment polytope $\mathsf{}P(\T)$ for this component. The constants $g_{\text{min}} = \min\{g(\alpha)\;|\;\alpha \in \mathsf{}P(\T)\}$ and $g_{\text{max}}= \max\{g(\alpha)\;|\;\alpha \in \mathsf{}P(\T)\}$ are universal.
        \item $V_{\text{min}} = \min\{(-K_X - \Delta)^n, \min_i (-K_X - \Delta)^{ n -1}.\Delta_i \}$ and $V_{\text{max}} = \max\{(-K_X - \Delta)^n, \max_i (-K_X - \Delta)^{ n -1}.\Delta_i \}$, where these minimums and maximums run over all $[(X, \Delta)] \in \calM^{g, \T}_{h}$ and components $\Delta_i$ of $\Delta$. 
    \end{enumerate}
\end{definition}

Along with these universal constants, we fix some notation throughout this section. 

\begin{notation}
    \label{notn:family_notation}
   \hfill
\begin{enumerate}
    \item Using the notation of \cref{def:univ_constants}, we write $\P = \P(H^0(X, L))$ with projective automorphism group $PGL$ and $\operatorname{Hilb}(\P)^2$ is the Hilbert scheme containing the embeddings of $X$ and $D$ defined by $|L|$.
    \item $S^\circ$ is an open subset so that $S^\circ \to \gKspace$ lifts to $S^\circ \to \gKstack$ and $f^\circ: (X^\circ, \Delta^\circ) \to S^\circ$ is the associated family.
    \item $\alpha > 0$ is a real number so that $\alpha(X^\circ_s, \Delta^\circ_s) \geq \alpha$ for all $s \in S^\circ$, which exists by \cite{blx19}, and $\delta = \delta(g, \alpha, \eta, n)$ is the constant appearing in \cref{cor:integral_twist}. After decreasing $\delta$ if necessary, we take $\delta \in \Q$ with $\delta > 1$.
    \item Write $A = L + r{f^\circ}^*\lambda_{f^\circ}^g$ where $r = \frac{2M\delta}{(n + 1) V (\delta - 1)}$ and $\delta$ is as above.
    \item \label{item:weil_guy} $c \in \Q$ satisfies $0 < c < \min\{\frac{1}{\delta - 1}, \frac{1}{Md}\}$, so that for any $t \in S^\circ$, $-K_{X_t} - (1 + c)\Delta_t$ is a big $\Q$-Weil divisor on $X_t$.
    \item $W = f^\circ_*(L)$ is a vector bundle of rank $w$ on $S^\circ$ and $Q = Q_1 \oplus Q_2 = f^\circ_* \mathcal{O}_X(dL) \oplus f^\circ_* \mathcal{O}_D(dL)$ is of rank $q = q_1 + q_2$.
    \item If $\nu: S' \dashrightarrow S$ defines a birational pullback of families $f': (X', \Delta') \to S'$, we define $A'$, $W'$, and $Q'$ similarly.
\end{enumerate}
\end{notation}

\begin{remark}
    In \cref{item:weil_guy} above, as in the usual case, $-K_X - (1 + c)\Delta$ is essentially never $\Q$-Cartier. As in \cite{chiecchio2015ampleweildivisors,fkl16}, we call a $\Q$-Weil divisor $D$ on $X$ \textit{big} if $$h^0(X, \O(\lfloor mD \rfloor)) = C \frac{k^n}{n!} + O(k^{n - 1})$$ for some real number $C > 0$.
    In the above notation, we purposely avoid mentioning the CM intersection class, as opposed to the setup in \cite{XuBook,XZ20a}, to only introduce $\R$-twists as needed, as pushforwards and morphisms are not defined for these objects. 
\end{remark}

To apply the Nakai-Moeshezon criterion, we will consider generically finite morphisms $f: S \to \gKspace$ and aim to show that $f^*\Lambda_{\text{CM}}^g$ is big. We first make some restrictions on the morphisms $f$ we will consider. 

\begin{assumption}
    \label{assum:family_assumption} \hfill
    \begin{enumerate}
        \item $S$ is a normal projective variety with ample line bundle $H$, with a map $S \to \gKspace$ which is generically finite onto its image.
        \item There is an open subset $S^\circ \subset S$ so that $S^\circ \to \gKspace$ lifts to $\gKstack$, so that the resulting family $f^\circ: (X^\circ, \Delta^\circ) \to S^\circ$ has a fiberwise $\T\times\T'$-action with $\T' \subseteq \operatorname{Aut}^{\T}(X_s, \Delta_s)$ a maximal torus for all $s\in S^\circ$, making the fibers reduced uniformly $g$-weighted Ding stable of slope $\eta$.
        \item  The family $f^\circ$ has maximal variation: the flat family of pairs $(X^\circ, \Delta^\circ) \to S^\circ$ induces a map $S^\circ(k) \to \operatorname{Hilb}(\P)^2/PGL(k)$ which is finite-to-one. 
    \end{enumerate}
\end{assumption}

\begin{lemma}
    \label{lem:reduce_to_family}
    To prove \cref{thm:main_ample} using \cref{thm:NMcriterion}, it suffices to consider $f: S \to \gKspace$ satisfying \cref{assum:family_assumption}.
 \end{lemma}
 \begin{proof}
    As the proof is identical to the one found in \cite[Section 9.56]{XuBook} (resp. the proof of \cite[Theorem 7.8]{XZ20a}), we omit it here. 
 \end{proof}

To show $f^* \Lambda_{\text{CM}}^g$ is big, we will intersect with movable curves. Next, we make some reductions on the curves we will consider. 

\begin{assumption}
    \label{assum:covering_assumption}
    Let $f: S \to \gKspace$ be as in \cref{assum:family_assumption}, and assume $u: U \to V$, $p: U \to S$ define a covering family of curves, with general fiber $C$. We also assume the following. 
    \begin{enumerate}
    \item $U \to S$ is generically finite.
    \item $U$ lifts to a map $U \to \gKstack$ and the resulting family $ (X', \Delta_{X'}) \to U$ is a birational pullback of $f^\circ$. 
    \item $C$ lifts to a map $C \to \gKstack$ whose associated family $h: (Y, \Delta_Y) \to C$ is a birational pullback of $f^\circ$. If $F_{\text{HN}}$ is the associated Harder-Narasimhan filtration, then $\bfD^g(F_{\text{HN}}, \delta) \geq 0$, where $\delta$ is as in \cref{notn:family_notation}.
    \end{enumerate}
\end{assumption}

\begin{lemma}
    \label{lem:reduce_to_curve}
    To show that $f^*\Lambda^g_{\text{CM}}$ is big, it suffices to consider covering families as in \cref{assum:covering_assumption}.
\end{lemma}
\begin{proof}
    This is proven identically to \cite[Lemma 7.3]{XZ20a}, but we sketch the argument in order to show the necessity of certain results in \cref{sec:CM_section}. One reduces to (1) by cutting by hyperplanes. To show $f^*\Lambda^g_{\text{CM}}$ is big, by \cref{thm:bdppthm}, we must show there is some uniform constant $c_0 = c_0(f, H) > 0$ so that for every covering family $U \to V$, with general curve $C$, of $S$, we have that \begin{align} \label{eq:fundamental_inequality}C \cdot \Lambda^g_{\text{CM}} \geq c_0 C \cdot H.\end{align} Suppose such a $c_0$ exists for covering families satisfying \cref{assum:covering_assumption}, and fix an arbitrary covering family $U \to V$, along with its morphism $U \to S$. Arguing similarly to the proof of \cref{lem:reduce_to_family}, we may take a finite cover of $U$ and restrict to an open subset of $V$ to assume (2) holds. Now, by the argument of \cite[Exercise 8.10]{XuBook} we may assume the generic fiberwise $\T'$-action over $C \cap S^\circ$ extends to all of $C$. Thus, if $C \to \gKstack$ is the composite map and $h: (Y, \Delta_Y) \to C$ is the corresponding family over $C$, then by \cref{cor:integral_twist}, there is a finite cover $C' \to C$ and $\xi \in N(\T')$ so that if $h': (Y', \Delta_Y) \to C'$ is the corresponding pullback, then $\bfD^g(F_{\text{HN}, h'_\xi}, \delta) \geq 0$. Moreover, $h'_{\xi}$ is still a birational pullback of $f^\circ$ since it agrees with $h'$ away from a fiber. The inequality \cref{eq:fundamental_inequality} is respected by this operation, thanks to \cref{lem:cm_twist}, so we may assume (3) as well.

\end{proof}

\subsection{Bounding Intersections with Curves} To complete the proof of ampleness, we prove the following. 

\begin{theorem}
    \label{thm:curve_bound_below}
In the setting of \cref{notn:family_notation}, there exists a constant $c_0 > 0$ depending only on $H$, $f$, and the universal constants of \cref{def:univ_constants} so that $$C \cdot \lambda_{\text{CM}}^g \geq c_0 C \cdot H$$ for all movable curves $C$ satisfying \cref{assum:covering_assumption}.
\end{theorem}
\begin{proof}
    This is immediate from \cref{lem:ineq1} and \cref{lem:ineq2} proven below.
\end{proof}

The following lemmas are the $g$-weighted versions of \cite[Lemmas 9.63 and 9.66]{XuBook} and the proofs below are adaptations of their proofs to this setting. Since most parts of the proofs adapt with no change at all, we sketch the proofs with some references. In the statements of the following lemmas, we are always in the setting above.

\begin{lemma}
    \label{lem:ineq1}
There exists a constant $a_0 > 0$, depending only on $f$, $H$, and the universal constants of \cref{def:univ_constants} so that $$A_Y^{n + 1} + A_Y^n \cdot \Delta_Y \geq a_0 C \cdot H.$$
\end{lemma}
\begin{proof}
Let $H$ be the ample divisor on $S$ as in \cref{assum:family_assumption}, and denote by $H_C$ the restriction of $H$ to $C$. Recall the family $(Y, \Delta_Y) \to C$, as in \cref{assum:covering_assumption}. Write $D = \operatorname{Supp}(\Delta_Y)$ and \[Z = \overbrace{Y \times_C \cdots \times_C Y}^{q_1} \times_C \overbrace{D \times_C \cdots \times_C D}^{q_2}.\] Denote by $h: Z \to C$ the structure map, by $p_i, p_i'$ the projections to $Y$, $D$ respectively, and set $$L_Z = \bigotimes_{i = 1}^{q_1} p_i^*(L_Y) \otimes \bigotimes_{i = 1}^{q_2} {p'}_i^{*}(L_Y|_D) , \qquad A_Z = \bigotimes_{i = 1}^{q_1} p_i^*(A_Y) \otimes \bigotimes_{i = 1}^{q_2} {p'}_i^{*}(A_Y|_D).$$ Then, $Z$ is reduced and $h: Z  \to C$ is flat. As in \cite[(9.38)]{XuBook} there is then a naturally defined injection $h^* \det Q \hookrightarrow \O_Z(dL_Z).$ Since $(Y, \Delta_Y) \to C$ is a birational pullback of $f^\circ$ by \cref{assum:covering_assumption}(3), it follows from the ampleness lemma \cite[Theorem 6.6]{XZ20a} that there is then an $m$, which doesn't depend on the covering family, so that there is a composite nonzero map \[h^* \operatorname{Sym}^{dqm}(W_C^{\oplus w}) \lre \O_Z(dmL_Z - h^*H_C).\]

It is hence nonzero on a component $Z'$ of $Z$, which is of the form $Z_1 \times_C \cdots \times_C Z_q$ where the $Z_i$ are components of $Y$ or $D$. Denote by $L_{Z'}, A_{Z'}$ the appropriate restrictions. By \cref{prop:nef_subtract_class} and \cref{notn:family_notation}, $A_Y$ is nef. Applying \cref{cor:nef_bundle_dushforward} with $m = M$ and parameter $r/(2M)$, we see that $W_C\langle r\lambda_{\text{CM}}^g \rangle$ is a nef $\R$-twisted vector bundle on $C$, so that
\[
h^*\operatorname{Sym}^{mdq}(W_C^{\oplus w})\langle mdqr\lambda^g_{\text{CM}} \rangle
\]
is also nef on $Z$ (cf. \cref{subsec:Rvb_subsection}). Moreover, $A_Z = L_Z + qr h^*\lambda^g_{\text{CM}}$ is nef, and its restrictions to fibers agree with those of $L_Z$.

If $C'$ is a movable curve on $Z'$, then we may assume that the above map restricted to $C'$ is nonzero. Then, there is an exact sequence \[h^* \operatorname{Sym}^{dqm}(W_C^{\oplus w})|_{C'} \lre \O_{C'}(dmL_Z - h^*H_C) \lre \mathcal{O}_{D'} \lre 0\] where $D'$ is an effective divisor on $C'$. Hence there is a surjection \[h^* \operatorname{Sym}^{dqm}(W_C^{\oplus w})|_{C'} \lre \O_{C'}(dmL_Z - h^*H_C - D') \lre 0.\] We may then compute \begin{align*} \deg_{C'}(md A_{Z'} - h^* H_C) &= \deg_{C'}(md L_{Z'} - h^* H_C) + mdqr \deg_{C'}(\lambda_{\text{CM}}^g|_{Z'}) \\ & \geq \deg_{C'}(md L_{Z'} - h^* H_C - D') + mdqr \deg_{C'}(\lambda_{\text{CM}}^g|_{Z'}) \geq 0. \end{align*} The last inequality is due to \cref{lem:curve_nef}. It then follows from \cref{thm:bdppthm} that $dmA_{Z'} - h^*H_C$ is a pseudoeffective $\R$-divisor on $Z'$. Once this is established, the proof of \cite[Lemma 9.63]{XuBook} carries over identically, and we conclude.  
\end{proof}

\begin{lemma}
    \label{lem:peff_lemm_for_ineq2}
If $c$ is as in \cref{notn:family_notation}, then $A_Y - c\Delta_Y$ is a pseudoeffective $\R$-Weil divisor on $Y$.
\end{lemma}
\begin{proof}
The argument of the analogous statement \cite[Lemma 9.65]{XuBook} carries over with little change, so we sketch the argument and refer the reader there for details. If $F_{\text{HN}}$ is the Harder-Narasimhan filtration of the section ring $R$ of a general fiber of $h: (Y, \Delta_Y) \to C$, then by the choice of $\delta$ and \cref{def:CM_class_defn} we have
\[
\mu(F_{\text{HN}}, \delta) \geq S^g(F_{\text{HN}}) = -\frac{\deg_C(\lambda_h^g)}{(n + 1)V}.
\]
Consider $q \in C$ as a divisor. We claim that for all rational $\lambda > \frac{\deg_C(\lambda_h^g)}{(n + 1)V}$, there exists an effective $\Q$-divisor
\[
D \sim_\Q -(K_{Y/C} + \Delta_Y) + \lambda h^*q
\]
so that $(Y, \Delta_Y + \delta D)$ is klt along the general fibers of $h$.

Indeed, pick $\lambda'$ rational with $\frac{\deg_C(\lambda_h^g)}{(n + 1)V} < \lambda' < \lambda$. By the definition of the lc slope, for large and divisible $m$ there is an effective divisor $G \in |F^{-m\lambda'}R_m|$ so that $(Y_t, \Delta_{Y,t} + \frac{\delta}{m}G)$ is klt. If $p(C)$ denotes the genus of $C$, we may assume $m$ is large enough that $m(\lambda - \lambda') > 2p(C) + 2$, so that by \cite[Lemma 9.7]{XuBook}, $G$ lifts to a section of
\begin{align*}
&H^0\bigl(C, F_{\text{HN}}^{2p(C)}(\mathcal{R}_m(\lceil m\lambda' + 2p(C)\rceil q))\bigr) \\
&\qquad\subseteq H^0\bigl(Y, \O_Y(-m(K_{Y/C} + \Delta_Y) + \lfloor m\lambda \rfloor h^*q)\bigr).
\end{align*}
Thus, there is an effective divisor $D \sim_\Q -(K_{Y/C} + \Delta_Y) + \lambda h^*q$ as in the claim.

Now, since $(Y, \Delta_Y)$ is klt, \cite{bchm10} implies the existence of a small $\Q$-factorial modification $\nu: (Z, \Delta_Z) \to (Y, \Delta_Y)$. Denote by $\phi: Z \to C$ the composite map. If
\[
\Gamma = (1 - c(\delta - 1))\Delta_Z + \delta\nu^*D,
\]
then $K_{Z/C} + \Gamma$ is big over $C$ by the choice of $c$, and the general fiber of $(Z, \Gamma)$ along $\phi$ is klt. It then follows that $\mathcal E_m = \phi_*\O_Z(m(K_{Z/C} + \Gamma))$ are nef \cite[Theorem 9.26]{XuBook}, which then implies, using that symmetric powers of nef vector bundles on $C$ are globally generated after twisting by $\O_C(2p(C)q)$ \cite[Lemma 9.7]{XuBook}, that $K_{Z/C} + \Gamma$ is pseudoeffective. Since
\[
K_{Z/C} + \Gamma \sim_\Q
-(\delta - 1)(K_{Z/C} + (1 + c)\Delta_Z) + \delta\lambda\phi^*q,
\]
dividing by $\delta - 1$ and letting $\lambda \downarrow \frac{\deg_C(\lambda_h^g)}{(n + 1)V}$ shows that $E_Z := -(K_{Z/C} + (1 + c)\Delta_Z) + \frac{r}{2M}\phi^*\lambda_h^g$ is pseudoeffective. Since $\deg_C(\lambda_h^g) \geq 0$, so is
\[
\nu^*A_Y - c\Delta_Z
= ME_Z + c(M - 1)\Delta_Z + \frac r2\phi^*\lambda_h^g,
\]
and the result follows by pushing forward to $Y$.
\end{proof}

\begin{lemma}
    \label{lem:ineq2}
There exists a constant $b_0 > 0$, depending only on $f$, so that
\[
A_Y^{n + 1} + A_Y^n \cdot \Delta_Y \leq b_0 C \cdot \lambda_{\text{CM}}^g.
\]
\end{lemma}

\begin{proof}
$A_Y$ is nef by \cref{prop:nef_subtract_class} and \cref{notn:family_notation}. If $\nu: Z \to Y$ is as in the proof of \cref{lem:peff_lemm_for_ineq2}, then $\nu^*A_Y - c\Delta_Z$ is pseudoeffective and $\nu^*A_Y$ is nef. Thus, $A_Y^n\cdot(A_Y - c\Delta_Y) \geq 0$, so that
\[
A_Y^{n + 1} + A_Y^n\cdot\Delta_Y
\leq \frac{c + 1}{c} A_Y^{n + 1}
= \frac{c + 1}{c}\operatorname{vol}(A_Y).
\]
Denote $h: Y \to C$ and $E = h^{-1}(p)$ for a point $p \in C$. Choose rational numbers $t_j$ approaching $(r/M)\deg_C \lambda^g_h$ from above. Then $-(K_{Y/C} + \Delta_Y) + t_jE$ is nef, so
\begin{align*}
\operatorname{vol}(A_Y)
&= M^{n + 1}\operatorname{vol}\bigl(-(K_{Y/C} + \Delta_Y) + (r/M)\deg_C(\lambda^g_h) E\bigr) \\
&\leq M^{n + 1}\operatorname{vol}\bigl(-(K_{Y/C} + \Delta_Y) + t_jE\bigr) \\
&\leq \frac{M^{n + 1}}{g_{\text{min}}}
\bigl(\Topg{-K_{Y/C} - \Delta_Y}{n + 1} + (n + 1)Vt_j\bigr) && \text{(\cref{lem:topg_nef,lem:fiber_top})} \\
&= \frac{M^{n + 1}}{g_{\text{min}}}\bigl(-\deg_C(\lambda^g_h) + (n + 1)Vt_j\bigr). && \text{(\cref{prop:CMdeg_is_topg_drop})}
\end{align*}
Letting $j \to \infty$ gives
\[
\operatorname{vol}(A_Y)
\leq \frac{M^{n + 1}(\delta + 1)}{g_{\text{min}}(\delta - 1)}\deg_C(\lambda^g_h).
\]
Combining these inequalities gives the result.
\end{proof}

\begin{proof}[Proof of \cref{thm:main_ample}]
    By \cref{thm:NMcriterion} we must show that for every integral proper algebraic space $S$ with a map $S \to \gKspace$ which is generically finite onto its image, the restriction $\Lambda_{\text{CM}}^g|_S$ is big. By \cref{lem:reduce_to_family} we may assume $f: S \to \gKspace$ satisfies \cref{assum:family_assumption}. We will show that $f^*\Lambda^g_{\text{CM}}$ is big using the criterion of \cref{thm:bdppthm}. Fix a covering family of curves $u: U \to V$, $p: U \to S$, and denote by $C$ the general fiber of $u$. By \cref{lem:reduce_to_curve} we may assume it satisfies \cref{assum:covering_assumption}. In particular, the map $C \to \gKspace$ lifts to a map $C \to \gKstack$, so in fact $$C \cdot \Lambda^g_{CM} = C \cdot \lambda^g_{\text{CM}}.$$ We are thus reduced to \cref{thm:curve_bound_below}.
\end{proof}

\appendix
\section{N\'eron-Severi Groups} \label{sec:NS_Section} In this appendix, we define a notion of the N\'eron-Severi Group for algebraic stacks of finite type over $k$, and prove finite generation in the quasiseparated setting. In \cref{sec:CM_section}, given a weight function $g$, this finiteness is used to define the $g$-weighted CM class as an element of the dual of the space of curves using a limit. The finiteness is required to identify this dual with the N\'eron-Severi space, and hence to see that this class comes from an $\R$-line bundle. 

\begin{remark}
The results below hold for any algebraically closed field $k$ of arbitrary characteristic. 
\end{remark}

\subsection{Preliminaries} Throughout, we follow the definition of an \textit{algebraic stack} found in \cite[\href{https://stacks.math.columbia.edu/tag/02BK}{Section 02BK}]{stacks-project}. In particular, if $\calM$ is an algebraic stack, then we assume its diagonal is representable by algebraic spaces and that there is a surjective, smooth morphism from a scheme. 

\begin{definition}
        \label{def:num_trivial_NS_def}
        Let $\calM$ be an algebraic stack of finite type over $k$, and denote by $\operatorname{Pic}(\calM)$ the \textit{Picard group} of $\calM$. (cf. \cite[Section 6.1.4]{alpernotes}) A line bundle $L \in \Pic(\calM)$ is \textit{numerically trivial} if for every smooth projective curve $C$ over $k$ and morphism $f: C \to \calM$, we have that $C \cdot L := \deg f^*L = 0$. Two line bundles $L, M \in \Pic(\calM)$ are \textit{numerically equivalent} if $L \otimes M^\vee$ is numerically trivial. The \textit{N\'eron-Severi group of $\calM$}, written $N^1(\calM)$, is the quotient of $\Pic(\calM)$ by the subgroup of numerically trivial line bundles. Dually, we define the group of one-cycles $Z_1(\calM)$ to be the free abelian group $$Z_1(\calM) = \bigoplus_{f: C \to \calM} \Z [(f, C)]$$ on all smooth projective curves $C$ over $k$ and morphisms $f: C \to \calM$. Numerical equivalence of one-cycles is defined analogously and we define $N_1(\calM)$ to be the quotient of $Z_1(\calM)$ by the subgroup of numerically trivial cycles. 
\end{definition}

\begin{remark} \label{rem:ppairing} By definition, there is a non-degenerate pairing $N^1(\calM) \times N_1(\calM) \to \Z$, which gives natural embeddings $N^1(\calM) \hookrightarrow N_1(\calM)^\vee$ and $N_1(\calM) \hookrightarrow N^1(\calM)^\vee$. As such, $N^1(\calM)$ is finitely generated if and only if $N_1(\calM)$ is. 
\end{remark}

\begin{example}\hfill
\begin{enumerate}
\item If $\calM$ is the stack associated to a normal projective variety $X$, $N^1(\calM) = N^1(X)$ and $N_1(\calM) = N_1(X)$ agree with the usual N\'eron-Severi groups defined in \cite{laz1}, via the map $(f, C) \mapsto f_*[C] := \deg(f)[f(C)]$.
\item If $f: \calM \to \mathcal{N}$ is a morphism of algebraic stacks, there is an induced map $f^*: N^1(\mathcal{N}) \to N^1(\mathcal{M}).$ Indeed, it suffices to show that the composite map $\Pic(\mathcal{N}) \to N^1(\calM)$ is zero for all numerically trivial line bundles $L \in \Pic(\mathcal{N})$. Indeed, if $p: C \to \calM$ is a morphism from a smooth projective curve, and if $f_*C$ denotes the curve on $\mathcal{N}$ defined by $f \circ p$, then $C \cdot f^*L = f_*C \cdot  L = 0$. 
\item Unlike the case of schemes, there can be topologically constant maps $f: C \to \calM$ for which $C \cdot L \neq 0$. Let $X$ be a K-unstable Fano variety, which is destabilized by a product test configuration $\calX$, and $[X] \in \calM$ the corresponding point of a moduli stack $\calM$ of Fano varieties. If $\gamma: \P^1 \to \calM$ is the morphism associated to the compactification of this test configuration, then $\gamma(t) = [X]$ for all $t \in \P^1$. However, if $\lambda_{\text{CM}} \in \Pic(\calM)_\Q$ is the CM line bundle of $\calM$, then $(\gamma, \P^1) \cdot \lambda_{\text{CM}} \neq 0$, since this quantity is a positive multiple of the Futaki invariant of $\calX$. 
\end{enumerate}
\end{example}

\begin{lemma}
    \label{lem:N1_surj_proper}
    Let $\calM$ be a quasiseparated algebraic stack of finite type over $k$. Assume $\calM$ has affine stabilizers, separated diagonal, and that $\pi: \calM \to M$ is a good moduli space. If $M$ is proper, then $\pi_*: N_1(\calM)_\Q \to N_1(M)_\Q$ is surjective. 
\end{lemma}

\begin{proof}
    Let $f: C \to M$ be a morphism from a smooth projective curve $C$ over $k$ to the good moduli space. Denote by $K(C)$ the function field of $C$ and $\overline{K(C)}$ its algebraic closure. By \cite[Theorem 4.16]{alper2013goodmodulispacesartin}, $f|_{\Spec \overline{K(C)}}: \Spec \overline{K(C)} \to M$ lifts to a map $\Spec \overline{K(C)} \to \calM$. We can then pick a finite field extension $K$ of $K(C)$ so that $f|_{\Spec K}: \Spec K \to M$ lifts to a map $\Spec K \to \calM$. Let $\mu: \tilde{C} \to C$ be the normalization of $C$ in $K$. Then, $\tilde{C}$ is a smooth projective curve over $k$ with function field $K$, and $\mu$ is a finite cover of $C$. 

    Since $M$ is proper, \cite[Theorem A]{ahlh23} implies that $\calM$ satisfies the existence part of the valuative criterion for properness. Hence, on passing to another finite cover, there is a morphism $\tilde{f}: \tilde{C} \to \calM$ fitting in a commutative diagram as below. 

    $$\begin{tikzcd}
        \tilde{C} \arrow[d, "\mu"'] \arrow[r, "\tilde{f}"] & \calM \arrow[d, "\pi"'] \\
        C \arrow[r, "f"]                                   & M                      
        \end{tikzcd}$$

    \noindent By intersecting with any line bundle on $M$, we see that $$\pi_*\left(\frac{1}{\deg \mu} [\tilde{f}, \tilde{C}] \right)\equiv [f, C].$$ Since any element of $N_1(M)_\Q$ is a $\Q$-linear combination of classes of the form $[f, C]$, the surjectivity of $\pi_*: N_1(\calM)_\Q \to N_1(M)_\Q$ follows. 
\end{proof}
\subsection{Finite Generation} In the rest of the section, we prove finite generation of the rational N\'eron-Severi space for finite type and quasi-separated algebraic stacks over $k$. This is done by comparing the N\'eron-Severi space to certain $\ell$-adic cohomology groups, and proving the finiteness of these cohomology groups. 

\begin{notation} \label{not: etale_site_notation}
To a finite type algebraic stack $\mathcal{M}$, we associate the following data. \begin{enumerate}
    \item $\mathcal{M}_{\text{\'et}}$ denotes the \'etale site on $\mathcal{M}$ inherited from $(\Spec k)_{\text{\'et}}$ (cf. \cite[Definition 96.4.1(2)]{stacks-project}).
    \item For any prime $\ell \neq \operatorname{char}(k)$\footnote{We include this condition, and denote the prime by $\ell$ to emphasize that the characteristic of $k$ need not be zero in this section.}, we denote by $\mu_{\ell^n}$ the constructible sheaf of $\ell^n$-th roots of unity on $\mathcal{M}_{\text{\'et}}$.
    \item We consider the following integral $\ell$-adic cohomology groups $$H^q_{\text{\'et}}(\mathcal{M}; \Z_\ell(1)) := \varprojlim \{ H^q_{\text{\'et}}(\mathcal{M}; \mu_{\ell^n}) \}_{n \geq 1}$$ and  $\Q_\ell$-vector spaces $H^q_{\text{\'et}}(\mathcal{M}; \Q_\ell(1)) := H^q_{\text{\'et}}(\mathcal{M}; \Z_\ell(1)) \otimes_{\Z_\ell} \Q_\ell$.
\end{enumerate}
\end{notation}

\begin{lemma}
    \label{lem:as_thm_of_base}
    Fix two integers $n \geq 1$ and $q \geq 0$. If $X$ is a finite type, quasiseparated algebraic space over $k$, then $H^q(X_{\text{\'et}}; \mu_{\ell^n})$ is a finite abelian group. 
\end{lemma}

\begin{proof}
  Let $U \to X$ be an \'etale cover by a finite type affine $k$-scheme and let $U_\bullet \to X$ be the associated \v{C}ech nerve: \[
  \begin{tikzcd}[column sep=1.4em]
    \cdots \arrow[r] &
    {U_p = \underbrace{U \times_X \cdots \times_X U}_{p+1\text{ factors}}} \arrow[r] &
    \cdots \arrow[r] &
    U \times_X U \arrow[r, shift left] \arrow[r, shift right] &
    U \arrow[r] & X
  \end{tikzcd}
\] This simplicial object defines a hypercovering of $X$; see \cite[\href{https://stacks.math.columbia.edu/tag/01G6}{Example 01G6}]{stacks-project}. It therefore follows from  \cite[\href{https://stacks.math.columbia.edu/tag/01GY}{Tag 01GY}]{stacks-project} that for any positive integer $n$, there is a spectral sequence \begin{equation}\label{eq:as_cech_sequence} E_{1, n}^{p, q} = H^q_{\text{\'et}}(U_p; \mu_{\ell^n}) \implies H^{p + q}_{\text{\'et}}(X; \mu_{\ell^n}).\end{equation} Since $U \to X$ is representable and $X$ is quasiseparated, $f_p: U_p \to \Spec k$ is a finite type morphism of schemes for each $p \geq 0$. Therefore, it follows from \cite[Th\'eor\`eme 1.1, p. 233]{deligneSGA4.5} that $R^qf_{p, *}\mu_{\ell^n}$ is constructible on $\Spec k$. There is an isomorphism \begin{equation}\label{eq:as_leray_iso} H^q_{\text{\'et}}(U_p; \mu_{\ell^n}) \cong \Gamma(\Spec k, R^qf_{p, *}\mu_{\ell^n})\end{equation} since $k$ is algebraically closed (see \cite[\href{https://stacks.math.columbia.edu/tag/03QQ}{Section 03QQ}]{stacks-project}). By constructibility, the right side of \cref{eq:as_leray_iso} is a finite abelian group. This implies that the $E_1$ page of \cref{eq:as_cech_sequence} consists of finite abelian groups. The same is then true for all the other pages. Thus, the spectral sequence \cref{eq:as_cech_sequence} filters $H^{p + q}_{\text{\'et}}(X; \mu_{\ell^n})$ by finitely many finite abelian groups, implying that $H^{p + q}_{\text{\'et}}(X; \mu_{\ell^n})$ is itself finite.  
  \end{proof}

\begin{proposition}
    \label{lem:stacky_thm_of_base}
    If $\calM$ is a finite type, quasiseparated algebraic stack over $k$, then $H^q(\calM_{\text{\'et}}; \Z_\ell(1))$ is a finitely generated $\Z_\ell$-module for any nonnegative integer $q$ and any prime $\ell \neq \operatorname{char}(k)$. In particular, $H^q(\calM_{\text{\'et}}; \Q_\ell(1))$ is finite dimensional over $\Q_\ell$.
\end{proposition}
\begin{proof}
Fix a smooth surjective atlas $U \to \calM$, where $U$ is a finite type affine $k$-scheme, and let $U_\bullet$ be the associated \v{C}ech nerve. By \cite[\href{https://stacks.math.columbia.edu/tag/06XJ}{Proposition 06XJ}]{stacks-project}, for each $n \geq 1$ there is a spectral sequence $$E_{1, n}^{p, q} = H^q_{\text{\'et}}(U_p; \mu_{\ell^n}) \implies H^{p + q}_{\text{\'et}}(\calM ; \mu_{\ell^n}).$$ Since $\calM$ is quasiseparated and finite-type over $k$, $U_p$ is a quasiseparated and finite-type algebraic space over $k$. It therefore follows from \cref{lem:as_thm_of_base} that the $E_{1, n}$ pages consist of finite abelian groups for all $n \geq 1$. The same then holds for all subsequent pages. The finite filtration in each total degree therefore shows that $H^i_{\text{\'et}}(\calM ; \mu_{\ell^n})$ is finite for all $i \geq 0$ and $n \geq 1$.

Fix $q$ and denote $$H := H^q_{\text{\'et}}(\calM; \Z_\ell(1)) = \varprojlim \, \{ H^q_{\text{\'et}}(\calM, \mu_{\ell^n})\}_{n \geq 1}.$$ It follows from the preceding paragraph that $H$ is a profinite $\Z_\ell$-module. Moreover, the groups $H^j_{\text{\'et}}(\calM, \mu_{\ell^n})$ are all finite, so they in particular satisfy the Mittag-Leffler condition. Thus, as in the proof of \cite[Theorem 19.2]{milneLEC}, there is a long exact sequence in \'etale cohomology associated to the short exact sequence of $\ell$-adic sheaves $$0 \lre \Z_{\ell}(1) \xrightarrow{\ell} \Z_{\ell}(1) \lre \mu_\ell \lre 0.$$ This gives an injection $H/\ell H \hookrightarrow H^q_{\text{\'et}}(\calM, \mu_\ell),$ implying that $H/\ell H$ is finite and hence a finite-dimensional $\F_\ell$-vector space. Since $H$ is profinite, it follows from the proof of \cite[Theorem 19.2]{milneLEC} that this finite basis of $H/\ell H$ lifts to a finite generating set of $H$ as a $\Z_\ell$-module. Tensoring with $\Q_\ell$ proves the last assertion.
\end{proof}

\begin{definition}
Let $\calM$ be a finite type, quasi-separated algebraic stack over $k$. As in the proof of \cref{lem:stacky_thm_of_base}, we may take the inverse limit of the \'etale cohomology connecting map induced by the Kummer sequences $$0 \lre \mu_{\ell^n} \lre \G_m \lre \G_m \lre 0$$ to define the \textit{first Chern class map in $\ell$-adic cohomology}:  $$c_{1, \ell}: \Pic(\calM) = H^1_{\text{\'et}}(\calM, \G_m) \to H^2_{\text{\'et}}(\calM, \Z_\ell(1)).$$
\end{definition}

\begin{example} \label{eg: c1_ell_deg}
If $C$ is a smooth projective curve over $k$, then $$H^2_{\text{\'et}}(C, \mu_{\ell^n}) \cong \Z/\ell^n\Z$$ by \cite[\href{https://stacks.math.columbia.edu/tag/03RQ}{Lemma 03RQ}]{stacks-project}. Moreover, it follows from the proof of this lemma that under this isomorphism, the connecting map $H^1_{\text{\'et}}(C, \G_m) \to H^2_{\text{\'et}}(C, \mu_{\ell^n})$ sends a line bundle $L$ to its degree modulo $\ell^n$. Thus, the first Chern class map in $\ell$-adic cohomology $$c_{1, \ell}: H^1_{\text{\'et}}(C, \G_m) \to H^2_{\text{\'et}}(C, \Z_\ell(1)) \cong \Z_\ell$$ is given by $L \mapsto \{\deg(L) \mod \ell^n\}_{n \geq 1}$. In particular, if $\deg L \neq 0$, then $c_{1, \ell}(L) \neq 0$.
\end{example}

\begin{theorem} \label{thm:stack_quot_thm_of_base}
If $\calM$ is a finite type, quasi-separated algebraic stack over $k$, then $$\dim N^1(\calM)_\Q \leq \dim_{\Q_\ell} H^2_{\text{\normalfont \'et}}(\calM; \Q_\ell(1))$$ for any prime $\ell \neq \operatorname{char}(k)$. In particular, $N^1(\calM)_\Q$ is finite dimensional over $\Q$.
\end{theorem}
\begin{proof}
 If $L_1, \dots, L_r$ are line bundles on $\calM$ whose classes in $N^1(\calM)_\Q$ are $\Q$-linearly independent, we will show that $$c_{1, \ell}(L_1), \dots, c_{1, \ell}(L_r) \in H^2_{\text{\'et}}(\calM; \Q_\ell(1))$$ are $\Q_\ell$-linearly independent. Let $V$ be the span of $L_1, \dots, L_r$ in $N^1(\calM)_\Q$ and let $W = N_1(\calM)_\Q/V^\perp$. Here $V^\perp$ is the orthogonal subspace to $V$ with respect to the intersection pairing. Then, $V$ and $W$ are dual to each other under this pairing. 

 Fix $r$ morphisms $f_i: C_i \to \calM$ from smooth projective curves such that the classes $[f_i, C_i]$ form a basis of $W$. Then, the matrix $M = (C_i \cdot L_j)_{1 \leq i, j \leq r}$ is invertible over $\Q$, so it is also invertible over $\Q_\ell$. By \cref{eg: c1_ell_deg} and the naturality of the Kummer sequences, we have that $\{C_i \cdot L_j \mod \ell^n \}_{n \geq 1} = c_{1, \ell}(L_j|_{C_i})$. Hence, the matrix $M_\ell = (c_{1, \ell}(L_j|_{C_i}))_{1 \leq i, j \leq r}$ is also invertible over $\Q_\ell$. It then follows that $c_{1, \ell}(L_j)$ are $\Q_\ell$-linearly independent in $H^2_{\text{\'et}}(\calM; \Q_\ell(1))$, as required. The last assertion follows from \cref{lem:stacky_thm_of_base}.
\end{proof}

\begin{corollary}
    \label{cor:unique_n1_lift}
    Let $\pi: \calM \to M$ be the good moduli space of a quasiseparated algebraic stack $\calM$ of finite type over $k$ with affine stabilizers and separated diagonal. If $M$ is proper, then $\pi^*: N^1(M)_\Q \to N^1(\calM)_{\Q}$ is injective. 
\end{corollary}
\begin{proof}
This is immediate from \cref{thm:stack_quot_thm_of_base}, given \cref{lem:N1_surj_proper} and the fact that $\pi^*$ is dual to $\pi_*$ with respect to the perfect pairings of \cref{rem:ppairing}.
\end{proof}

\subsection{An infinite-dimensional N\'eron-Severi Space} We conclude with an example illustrating that $N^1(\calM)_\Q$, and therefore $H^2_{\text{\'et}}(\calM, \Q_\ell(1))$, need not be finitely generated when $\calM$ is not quasiseparated.

\begin{example}
Write $\P^1 = \P^1_k$, with coordinate $t$. Consider a free abelian group with countably many generators $G = \bigoplus_{j \in \N} \Z e_j$, and let $G_{\P^1} = \bigsqcup_{g \in G} (\P^1)_g$ be the constant group scheme of $G$ over $\P^1$. Then, $$H = (\P^1)_0 \sqcup\bigsqcup_{g \in G \setminus \{0\}} (\G_m)_g \subseteq G_{\P^1}$$ is an open subgroup scheme. 

If $\calM = [\P^1/H]$ is its classifying stack, then the trivial $H$-bundle defines an \'etale atlas $\P^1 \to \calM$ and $\calM$ is a Deligne-Mumford stack, locally of finite type over $k$. Since $\calM$ is quasi-compact, it is of finite type. 

We will show $N^1(\calM)_\Q$ is not finitely generated by producing an infinite sequence of line bundles on $\calM$ which are linearly independent in $N^1(\calM)_\Q$. For $g \in G$ we denote by $g_j$ the coefficient of $e_j$ in $g$. For each $j \in \N$, let $\chi_j: H \to \G_{m, \P^1}$ be the character which is given explicitly by $$\chi_j|_{(\P^1)_0} = 1, \quad \chi_j|_{(\G_m)_{g}} = t^{g_j} \text{ for } g \neq 0 \in G.$$ Let $L_j$ be the line bundle on $\calM$ defined by descending $\O_{\P^1}$ to the quotient $\calM = [\P^1/H]$ via the $H$-linearization induced by $\chi_j$. 

On the other hand, we can define $H$-torsors over $\P^1$ by gluing $H|_{\P^1 \setminus \{0\}}$ to $H|_{\P^1 \setminus \{\infty\}}$ along $H|_{\P^1 \setminus \{0, \infty\}}$ via the automorphism $h \mapsto h + e_j$. Denote the resulting $H$-torsor by $P_j$. The $H$-equivariant projections to $\P^1$ then define morphisms $f_j: \P^1 \to \calM$, and by construction, $$ \deg f_j^* L_i = \delta_{ij}$$ where $\delta_{ij}$ is the Kronecker delta. This proves that $[L_j]$ are linearly independent in $N^1(\calM)_\Q$, as required. 
\end{example}

\bibliographystyle{alpha}
\bibliography{arxiv}
\end{document}